\documentclass[11pt]{article}
\usepackage[a4paper,top=1.05in,bottom=1.05in,left=1in,right=1in]{geometry}
\usepackage{amsmath,amssymb,amsthm,mathtools}
\allowdisplaybreaks[4]
\usepackage[T1]{fontenc}\usepackage{newtxtext,newtxmath,microtype}
\usepackage{titlesec}
\titleformat{\section}{\normalfont\Large\bfseries}{\thesection}{0.75em}{}
\titleformat{\subsection}{\normalfont\large\bfseries}{\thesubsection}{0.75em}{}
\titlespacing*{\section}{0pt}{2.6ex plus 0.8ex minus 0.2ex}{1.2ex plus 0.2ex}
\titlespacing*{\subsection}{0pt}{2.0ex plus 0.6ex minus 0.2ex}{0.9ex plus 0.2ex}
\usepackage{fancyhdr}
\fancypagestyle{plain}{\fancyhf{}\fancyfoot[C]{\thepage}}
\usepackage[dvipsnames]{xcolor}
\definecolor{linkblue}{RGB}{20,67,128}
\definecolor{citegreen}{RGB}{25,105,80}
\definecolor{urlpurple}{RGB}{100,55,125}
\usepackage[colorlinks=true,linkcolor=linkblue,citecolor=citegreen,urlcolor=urlpurple,plainpages=false,hypertexnames=false]{hyperref}
\usepackage{bookmark}
\numberwithin{equation}{section}
\newcommand{\ind}{\mathbf{1}}
\newcommand{\HH}{\mathbf H}
\newcommand{\Zp}{\mathbb Z_2}
\newtheorem{theorem}{Theorem}[section]
\newtheorem{lemma}[theorem]{Lemma}
\newtheorem{proposition}[theorem]{Proposition}
\newtheorem*{problem}{Problem}
\theoremstyle{remark}
\newtheorem*{remark}{Remark}
\DeclareMathOperator{\diver}{div}
\DeclareMathOperator{\Ric}{Ric}
\DeclareMathOperator{\Area}{Area}
\DeclareMathOperator{\vol}{vol}
\DeclareMathOperator{\osc}{osc}
\DeclareMathOperator{\dist}{dist}
\newcommand{\R}{\mathbb R}
\newcommand{\RP}{\mathbb{RP}}

\newcommand{\spt}{\operatorname{spt}}

\title{On Yau's 89th Problem}
\author{Yongheng Han}
\date{}
\hypersetup{pdftitle={On Yau's 89th Problem},pdfauthor={Yongheng Han}}

\begin{document}
	\maketitle
	\begin{abstract}
		We propose a proof by mean curvature flow that every Riemannian three-sphere
		contains at least four geometrically distinct embedded minimal two-spheres.
		We adapt the height-difference method of Li and Wang~\cite{LWext,LW}
		to prove multiplicity one for tangent flows at finite-time singularities and
		for unstable minimal spheres in the long-time limit.
		
	\end{abstract}
	
	\begingroup\small\tableofcontents\endgroup
	
	\section{Introduction}

	In 1982, Yau posed the following problem \cite{Yau}.
	
	\begin{problem}
		Given a smooth Riemannian metric \(g\) on \(S^3\), prove that \((S^3,g)\)
		contains at least four geometrically distinct embedded minimal two-spheres.
	\end{problem}
	
	Our proof uses mean curvature flow. To choose the initial surfaces, we consider the
	height functions \(f_v(x)=\langle x,v\rangle\) for \(x,v\in S^3\subset\R^4\).
	Their zero sets are the great spheres of the round metric, parametrized
	by \(\RP^3\). For a given smooth metric on \(S^3\), we select a level of
	each \(f_v\) whose flow remains nonempty at every finite time. The
	parameters \(v\) and \(-v\) give the same initial sphere with opposite
	choices of side. To follow these flows through singularities, we need
	to control the multiplicity of their tangent flows.
	
	Simon and Smith obtained one embedded minimal two-sphere for every
	metric by a one-parameter min-max construction \cite{Smith}.
	White used degree theory to obtain two such spheres under positive
	Ricci curvature and four for metrics sufficiently close to the round
	metric \cite{WhiteMetrics}. Haslhofer and Ketover \cite{HK} combined
	mean curvature flow with the Simon--Smith construction to obtain two
	spheres for every bumpy metric. They also proved that any Riemannian
	three-sphere containing no stable minimal two-sphere admits an optimal
	foliation by two-spheres.
	
	Wang and Zhou proved the existence of four embedded minimal
	two-spheres when the metric is bumpy or has positive Ricci curvature
	\cite{WZ}. In their construction, every two-sided
	unstable component of the min-max surface has multiplicity one.
	For metrics with positive Ricci curvature, Talipov also bounded the
	areas of four such spheres in terms of a positive lower bound for
	the scalar curvature \cite{Talipov}.
	
	The free boundary analogue concerns embedded minimal disks in a Riemannian
	three-ball that meet its boundary orthogonally. Haslhofer and Ketover
	\cite{HKdisks} used free boundary mean curvature flow with surgery
	\cite{HasFB} to obtain at least two such disks when the boundary is strictly
	convex and the Ricci curvature is nonnegative, and at least three for a
	generic metric. Sarnataro, Stryker, Wang, and Zhou
	\cite{SSWZ} proved the three-disk bound for every
	metric satisfying these curvature assumptions. They also proved that every
	Riemannian three-ball with strictly mean convex boundary contains at least
	one embedded free boundary minimal disk.
	
	For a general metric on \(S^3\), distinct widths need not yield distinct
	minimal spheres. Wang and Zhou constructed metrics of nonnegative
	Ricci curvature on \(S^3\) for which the second width is realized
	only by a degenerate minimal sphere of multiplicity two \cite{WZmult}.
	They subsequently obtained two distinct embedded minimal spheres
	for every metric by iterating a relative min-max construction
	\cite{WZtwo}. Our main result concerns arbitrary smooth metrics.
	
	\begin{theorem}\label{thm:four}
		For every smooth Riemannian metric \(g\) on \(S^3\), the manifold
		\((S^3,g)\) contains at least four geometrically distinct smooth
		embedded minimal two-spheres.
	\end{theorem}
	
	\begingroup
	\setlength{\parskip}{0pt}
	\titlespacing*{\paragraph}{0pt}{0.75ex}{1em}
	\subsection*{Outline of the proof}
	We write \(M=(S^3,g)\) and denote the area of a surface \(P\) by
	\(|P|\). Suppose that \(M\) contains at most three embedded minimal
	two-spheres.
	
	\paragraph{Selection of a level.}
	Mramor and Sun find a sphere in a sweepout whose flow survives for
	all time \cite{MS}. Here the initial sphere
	must depend continuously on a parameter. Fix a smooth identification
	of \(M\) with the unit sphere in \(\R^4\). For \(v\in S^3\), let
	\(u_v\) be the level set solution with initial value
	\(u_v(x,0)=\langle x,v\rangle\). By comparison, the compact intervals
	\(u_v(M,t)\) decrease with \(t\). Their intersection has a midpoint
	\(c(v)\). Proposition~\ref{prop:selection} shows that \(c\) is odd
	and \(1\)-Lipschitz. The level \(u_v=c(v)\) is nonempty at every
	finite time, and changing \(v\) to \(-v\) interchanges its phases.
	
	For embedded spheres in \(M\),
	we prove multiplicity one at finite singular times in
	Proposition~\ref{prop:sphere} and Appendix~\ref{app:finite}.
	We stop at the first possible failure
	of a density bound or agreement of the two phases. Earlier spherical
	and cylindrical singularities are allowed. At this stopping time,
	genus zero fixes the list of possible shrinkers up to rotation and
	multiplicity. Local comparison of the separation of sheets with
	a growing solution of the linearized equation forces multiplicity
	one. Low-entropy classification and the nonfattening criterion then
	allow continuation \cite{CHH,HWphase}.
	
	At regular times along which the integral of
	the squared mean curvature tends to zero, the compactness theorem
	of Mramor and Sun gives a subsequential varifold limit
	\cite{MS}. Its components are disjoint minimal spheres.
	The area identity \eqref{eq:flow-identity} gives the same possible
	limits for the area measures along an arbitrary sequence of times
	tending to infinity. Since the list of spheres is finite and the
	initial area bounds the multiplicities, there are only finitely many
	possible limiting measures. By weak continuity, the set of limits
	is connected and therefore consists of a single measure
	\(\mu_\infty=\sum_P m_P\,d\mu_P\). We must compare these multiplicities
	as the initial sphere varies.
	
	\paragraph{Multiplicity at an unstable sphere.}
	Li and Wang \cite{LWext,LW} studied the normalized height difference
	between the top and bottom sheets of a rescaled mean curvature flow.
	Under a type-I bound on the mean curvature, they used the linearized
	equation for this difference to rule out higher multiplicity at the
	first singular time. Bamler and Kleiner \cite{BK} proved the multiplicity-one
	conjecture for mean curvature flow of embedded surfaces in \(\R^3\).
	Our proof of Theorem~\ref{thm:four} is independent of their multiplicity-one
	theorem. Sun, Wang, and Xue \cite{SWX26}
	gave another proof of multiplicity one at the first singular time
	for closed embedded surfaces in \(\R^3\), using a monotonicity formula.
	In \cite[Remark~6.1]{SWX26} they state a related
	observation for smooth immortal flows of closed embedded surfaces
	in a closed three-manifold with positive Ricci curvature.
	If the time slices converge as varifolds along a sequence
	\(t_j\to\infty\) to \(m|\Sigma|\), where \(\Sigma\) is a nonempty smooth
	closed embedded minimal surface and \(m\) is a positive integer, then \(m=1\).

	We adapt the height-difference argument of Li and Wang to the
	long-time limit of a level set flow starting from an embedded sphere.
	Let \(g\) be any smooth metric on \(S^3\), and suppose that the area
	measures converge locally near a minimal sphere \(P\) to
	\(m_P\,d\mu_P\) as \(t\to\infty\), where \(m_P\) is a positive
	integer. By Proposition~\ref{thm:main}, \(m_P=1\) whenever
	\(P\) is unstable, with no sign assumption on the
	ambient Ricci curvature. More precisely, the geometric condition is
	\(\lambda_1(-L_P)<0\), where
	\(L_P=\Delta_P+|A_P|^2+\Ric_M(\nu,\nu)\).
	Thus only a stable limiting sphere can carry higher multiplicity in
	this setting, as conjectured by Chen and Sun \cite{CS}.
	
	Suppose \(m_P\ge2\). On the region where the sheets are graphs, the
	difference between the largest and smallest selected heights satisfies
	\eqref{eq:sep}. The coefficient estimates \eqref{eq:coeff} allow us
	to compare this difference, after normalization and truncation,
	with the heat equation generated by \(L_P\). The cutoffs in
	Section~\ref{sec:capacity} and Section~\ref{sec:angle-cutoff} control
	the projected singular set and the fibers with large tilt.
	Among regular times at which \(\int_{M_t}|\mathbf H|^2\le1\), we
	choose a time when the median separation is greater than half its
	supremum over the remaining such times. The positive first eigenfunction
	of \(L_P\) then gives a lower bound for the heat evolution that
	contradicts this choice by Lemma~\ref{lem:cs-heat}.
	
	\paragraph{Escape from a collar.}
	Chen and Sun constructed an immortal flow converging with multiplicity
	two to a stable minimal sphere \cite{CS}. For the counting
	argument, we consider an isolated minimal sphere \(P\) with
	\(\lambda_1(-L_P)=0\) for which the nearby leaves of a constant mean
	curvature foliation have mean curvature vectors pointing away from
	\(P\) on both sides. If a flow of bounded initial area starts in a
	sufficiently small collar of \(P\), Lemma~\ref{lem:escape} excludes
	every distinct minimal sphere intersecting \(P\) from its limiting
	measure.
	
	Indeed, the signed mean curvature \(b(z)\) of the leaf with parameter
	\(z\) satisfies \(b(0)=b'(0)=0\) and \(zb(z)>0\) for small
	\(z\ne0\). Taylor's formula gives \(b''(0)=0\) and
	\(|b(z)|\le C|z|^3\). A flow starting in \(\{|z|<h/4\}\) therefore
	takes at least \(ch^{-2}\) time to leave \(\{|z|<h\}\).
	The area and curvature estimates in Lemmas~\ref{lem:tilt}
	and~\ref{lem:osc} give a regular time during this interval at which
	one whole component lies outside the inner collar and has area at
	least \(|P|-Ch\). By avoidance, its subsequent flow cannot contribute
	to a limiting sphere meeting \(P\). If a distinct sphere meeting
	\(P\) occurred in the limit, the same argument at successive scales
	would give more area than the initial surface has.
	
	\paragraph{The count.}
	Lemma~\ref{lem:list} gives a nonempty collection \(\mathcal P\) of
	pairwise intersecting minimal spheres with expanding collars on both
	sides. At most one of them occurs in any given limiting measure.
	We record its identity and multiplicity as \((P,m)\), and assign
	the label \(0\) when none occurs. On a fixed ball disjoint from all
	the minimal spheres we also record the eventual sign of the level
	set function. Proposition~\ref{prop:labels} describes how the label
	and sign vary with the initial surface.
	
	If every member of \(\mathcal P\) is unstable, each occurs with
	multiplicity one. An immortal flow with label \(0\) has a limiting
	sphere outside \(\mathcal P\), so the family has at most three labels.
	For each label the sign is locally constant on the set of parameters
	with that label and changes under \(v\mapsto-v\). The differences
	of the distances to the two sign classes yield an odd map from
	\(S^3\) to \(\R^3\) without a zero, contrary to the Borsuk--Ulam theorem.
	
	Otherwise, choose \(P\in\mathcal P\) of least area among the members
	with \(\lambda_1(-L_P)=0\). Adapting the simplex construction of
	Wang and Zhou \cite{WZtwo}, we join \(K\) ordered leaves in its collar
	to obtain a continuous family of spheres of area strictly less than
	\(K|P|\). We assign weight \(m\) to each label \((Q,m)\) with
	\(\lambda_1(-L_Q)=0\), assign weight zero to the label \(0\), and
	assign fixed integer weights below \(K\) to the unstable labels.
	Formula~\eqref{eq:weight-usc} shows that the weight is upper
	semicontinuous and the sign is locally constant on every set of
	constant weight. The choice of \(P\) and the area bound give
	\(w\le K-1\) throughout the parameter simplex \(\Delta_K\).
	
	To estimate the weight on its faces, we separate the flow near
	\(P\) from the components near the end leaves at a small regular
	time. On the two end faces of each successive \((r+1)\)-simplex,
	the signs at weight \(r\) are opposite. On every other face two
	adjacent coordinates agree, and the area estimate for the joined
	leaves gives \(w\le r-1\). Induction on the dimension of a simplicial
	chain with coefficients in \(\Zp\) gives a point of weight at least
	\(K\), contradicting the upper bound.
	
	\endgroup
	
	\paragraph*{Organization.}	In Section~\ref{sec:levels} we select the immortal levels and study
	their limiting area measures. In Section~\ref{sec:heat} we study
	multiplicity at unstable minimal spheres. In Section~\ref{sec:restart}
	we prove the estimates for flows starting near a sphere with an
	expanding collar. In Section~\ref{sec:list} we classify the possible
	configurations of at most three spheres and treat the unstable case.
	In Section~\ref{sec:simplex} we construct the family of spheres used
	in the degenerate case and give the counting argument.
	In Appendix~\ref{app:finite} we prove multiplicity one for backward
	tangent flows at finite-time singularities, a key step in the
	continuation argument in Section~\ref{sec:levels}.
	
	\paragraph*{Use of AI.}
	The author was informed that, in September 2026, Haozhao Li obtained
	an AI-assisted proof of finite-time multiplicity one for mean curvature flow.
	In November 2026, the author
	obtained the multiplicity-one argument presented in this paper through
	discussions with GPT-6 Astra.
	The author takes full responsibility for its mathematical
	claims, arguments, and conclusions.
	
	\paragraph*{Acknowledgments.}
	The author thanks Haozhao Li and Bing Wang for helpful discussions.
	The author is supported by the Project of Stable Support for Youth
	Team in Basic Research Field, Chinese Academy of Sciences (YSBR-001).

	\section{Immortal levels and limiting area measures}\label{sec:levels}\label{sec:weight}
	In this section, we select an immortal level in each foliation and prove convergence
	of its area measures when there are only finitely many embedded minimal spheres.
	
	For a smooth metric \(g\) on \(S^3\), we fix a smooth identification of
	\((S^3,g)\) with the unit sphere in \(\R^4\). For \(v\in S^3\), let
	\(u_v\) solve the level set equation with initial data
	\(f_v(x)=\langle x,v\rangle\). We write \(\mathcal F_t(K)\) for the
	level set flow of a closed set \(K\). The comparison principle, invariance
	under addition of constants, and the level set formulation
	\cite{HW,Ilm} will be used below. If \(u_0\) is continuous and \(u\)
	is its evolution, then
	\[
	\mathcal F_t(\{u_0=c\})=\{u(\cdot,t)=c\},\qquad
	\mathcal F_{s+t}(K)=\mathcal F_s(\mathcal F_t(K)).
	\]
	
	\begin{proposition}\label{prop:selection}
		There is a function \(c:S^3\to(-1,1)\) satisfying
		\[
		c(-v)=-c(v),\qquad |c(v)-c(z)|\le |v-z|.
		\]
		The level set flow of \(\{f_v=c(v)\}\) is nonempty at every finite
		time. Its initial surface depends continuously in \(C^\infty\) on the
		unoriented parameter \([v]\in\RP^3\). If \(\Ric_g>0\), this is the
		unique leaf of its foliation whose flow survives for all time.
	\end{proposition}
	
	\begin{proof}
		We set \(a_v(t)=\min_{S^3}u_v(\cdot,t)\) and
		\(b_v(t)=\max_{S^3}u_v(\cdot,t)\). By connectedness and comparison
		with constants, for \(0\le t\le s\),
		\[
		u_v(S^3,s)=[a_v(s),b_v(s)]\subset[a_v(t),b_v(t)].
		\]
		Hence \(a_v^\infty=\sup_t a_v(t)\le \inf_t b_v(t)=b_v^\infty\).
		The level \(c(v)=(a_v^\infty+b_v^\infty)/2\) survives at every
		finite time. Comparison also gives
		\[
		\|u_v(\cdot,t)-u_z(\cdot,t)\|_\infty
		\le \|f_v-f_z\|_\infty=|v-z|.
		\]
		In particular, both endpoints of the limiting interval are
		\(1\)-Lipschitz functions of \(v\), and so is their midpoint \(c(v)\).
		Since \(u_{-v}=-u_v\), the limiting interval for \(-v\) is
		\([-b_v^\infty,-a_v^\infty]\), and hence \(c(-v)=-c(v)\).
		
		For each sufficiently small \(\tau>0\) choose \(r_0=\sqrt{2\tau}\)
		and two distinct centers \(p_1,p_2\) with
		\(p\in B_{r_0}(p_1)\cap B_{r_0}(p_2)\), where
		\(\{p\}=f_v^{-1}(1)\) or \(f_v^{-1}(-1)\).
		For \(i=1,2\), the balls with radius \(r(s)=\sqrt{r_0^2-2s}\)
		are strict outer barriers since their outward normal speed is
		\[
		-1/r>-2/r+O(r).
		\]
		For initial radius \(r_0+\epsilon\), the barriers are smooth up to
		\(s=\tau\). Comparison for every sufficiently small \(\epsilon>0\) yields
		\[
		\mathcal F_\tau(\{p\})\subset
		\bigcap_{i=1}^2\bigcap_{\epsilon>0\ {\rm small}}
		\overline B_{\sqrt{(r_0+\epsilon)^2-2\tau}}(p_i)
		=\{p_1\}\cap\{p_2\}=\varnothing.
		\]
		Neither extremal level survives at time \(\tau\). Consequently,
		\(-1<a_v(\tau)\le c(v)\le b_v(\tau)<1\).
		Locally in \(v\), we choose \(R_v\in SO(4)\) smoothly so that \(R_ve_4=v\).
		For \(\omega\in S^2\subset e_4^\perp\), the embeddings
		\[
		X_v(\omega)=c(v)v+\sqrt{1-c(v)^2}\,R_v\omega
		\]
		depend continuously on \(v\) in every \(C^k(S^2)\) norm. Their
		images for \(v\) and \(-v\) coincide, with opposite choices of side.
		
		Finally, assume \(\Ric_g\ge\kappa g\) for some \(\kappa>0\). For \(a<b\) in \([a_v(t),b_v(t)]\), write
		\(K_\lambda(s)=\{u_v(\cdot,s)=\lambda\}\) and
		\(L_v=\operatorname{Lip}_g f_v\). The distance estimate for weak set flows
		\cite[Theorems~15 and~22]{HW} gives
		\[
		\operatorname{diam}_g S^3\ge\dist_g(K_a(t),K_b(t))
		\ge e^{\kappa t}\dist_g(K_a(0),K_b(0))
		\ge e^{\kappa t}(b-a)/L_v .
		\]
		Thus \(0\le b_v(t)-a_v(t)\le L_v\operatorname{diam}_g(S^3)e^{-\kappa t}\),
		so \(a_v^\infty=b_v^\infty=c(v)\).
	\end{proof}
	
	\subsection{Finite-time sphere flows and restarts}
	Let \(M_0\subset M\) be a smooth embedded two-sphere and put
	\(M_t=\mathcal F_t(M_0)\). We write \(\mathcal M\) for the closed
	spacetime track, \(\mathcal M_{\rm reg}\) for its smooth part and
	\(\mathcal Z=\mathcal M\setminus\mathcal M_{\rm reg}\).
	A time is regular when all points of its slice are regular.
	This convention includes empty slices after extinction.
	
	\begin{proposition}[Finite-time sphere flow]\label{prop:sphere}
		For a smooth embedded two-sphere in the closed Riemannian three-sphere
		\(M\), the level set flow is nonfattening and is the spacetime support
		of a unit-regular cyclic integral Brakke flow starting with multiplicity
		one. On the regular track this flow has multiplicity one.
		At each singular point of positive finite time every backward tangent flow is a
		multiplicity-one shrinking sphere or round cylinder. Almost every
		time is regular, and every regular slice is a finite disjoint union
		of embedded two-spheres, possibly empty.
	\end{proposition}
	
	\begin{proof}
		We proceed in several steps. We use the continuation argument
		of \cite[Section~8.2]{CHH}, with a local separation of the two signs
		of mean curvature. The single-sheet assertion for the backward
		tangents at the possible stopping time will be proved separately in
		Proposition~\ref{prop:terminal}. All arguments before that time use
		only properties already established on the open time interval.
		
		\smallskip
		\noindent\emph{Choice of Brakke flow.}
		Write \(K,K'\) for the two closed sides of \(M_0\), and
		\(K_t,K'_t\) for their level set flows. If \(u\) starts from signed
		distance positive inside \(K\), these sets are \(\{u\ge0\}\) and
		\(\{u\le0\}\), by relabeling. Write \(\mathcal K,\mathcal K'\)
		for their spacetime tracks. Let \(T_{\rm disc}\) be the infimum of
		positive times when the slices of \(\partial\mathcal K\),
		\(\partial\mathcal K'\) and \(\mathcal M\) do not all agree.
		They agree through \(T_{\rm disc}\), including a finite endpoint.
		Indeed at the endpoint every point of the level set track is
		approached by points from earlier times by \cite[Lemma~18]{HW},
		and both spacetime boundaries are closed and contained in the
		zero set. There is no fattening before \(T_{\rm disc}\)
		\cite[Remark~3]{HWphase}.
		
		Use the oriented elliptic regularization of
		\cite[Theorem~19.4 and proof of Theorem~14.1]{WhiteFlow} with
		empty prescribed boundary, orienting \(M_0=\partial K\).
		This gives a unit-regular cyclic integral Brakke flow \(\mu_t\)
		starting from \(d\mu_{M_0}\), smooth initially. Its closed spacetime
		support \(\mathcal S\) lies in \(\mathcal M\) by
		\cite[Theorems~19 and~34]{HW}. For the integrated Brakke
		inequality used here, the proof of \cite[Theorem~34]{HW} applies
		directly. Indeed, integrate its barrier estimate for the test
		\((\delta-r)_+^3\), where \(r\) is signed distance, positive outside
		the barrier. One may use a \(C^2\) extension into the interior of the
		barrier, which is disjoint from the flow before first contact.
		The integral is nonincreasing and initially zero, giving a uniform
		positive separation up to the contact time. The density lower
		bound on the closed support recalled below excludes a contact
		there as well.
		We verify the reverse inclusion up to \(T_{\rm disc}\) by showing
		that no arc in the complement of \(\mathcal S\) joins the two initial
		open sides.
		
		Here are details of this separation argument. In \(M\times\R\) let
		\(P_\lambda\) be the integral three-current of the elliptic
		regularization, minimizing area with weight \(e^{-\lambda z}\)
		with boundary \([M_0\times\{0\}]\). Write \(\nu_\lambda=\|P_\lambda\|\),
		\(A_0=|M_0|\), and \(a=|(\partial_z)^\perp|\) on its approximate
		tangent planes. It lies in \(z\ge0\) by projection, and has no
		three-dimensional mass on \(z=0\). Indeed at a regular interior
		minimum of height one would have \(\Delta z=-\lambda a^2<0\),
		and the singular set and boundary have zero three-area.
		The estimates we need are
		\[
		\nu_\lambda\{0<z<b\}\le A_0(b+\lambda^{-1}),\qquad
		\lambda\int a^2\,d\nu_\lambda\le A_0.
		\]
		The first is the slab bound in \cite[proof of Theorem~14.1]{WhiteFlow}.
		For the second, vary by \(e^{\lambda z}\eta(z)\partial_z\),
		where \(\eta\) is smooth, compactly supported, one near zero,
		nonnegative and nonincreasing on the positive axis. The weighted
		first variation is
		\(\int(\eta'|(\partial_z)^\top|^2-\lambda\eta a^2)\,d\nu_\lambda\).
		It is at least \(-A_0\) since the swept boundary cylinder restoring
		the original boundary costs \(A_0\) to first order per unit variation.
		Letting the interval where \(\eta=1\) exhaust the positive axis gives
		the estimate.
		
		Push \(P_\lambda\) forward by \(p_\lambda(x,z)=(x,z/\lambda)\)
		to a spacetime current \(C_\lambda\). On the approximate tangent
		planes the three-Jacobian is
		\(\sqrt{a^2+\lambda^{-2}(1-a^2)}\le a+\lambda^{-1}\).
		Thus for a compact set
		\(D\) and \(b_\lambda(D)=\lambda^{-1}\nu_\lambda(p_\lambda^{-1}D)\)
		we obtain
		\[
		\|C_\lambda\|(D)\le
		\sqrt{A_0 b_\lambda(D)}+b_\lambda(D).
		\]
		Along the defining subsequence, the measures
		\(\nu_\lambda^s\) obtained by translating \(\nu_\lambda\)
		downward by \(\lambda s\), restricted to \(z>0\), converge
		to \(\mu_s\otimes dz\) for almost every \(s>0\)
		\cite[Sections~14 and~19]{WhiteFlow}. If
		\(D=B\times J\) is a compact box at positive times disjoint from
		\(\mathcal S\), slightly enlarge the time interval to \(J'\)
		preserving disjointness. Fubini's theorem gives for large \(\lambda\)
		\[
		b_\lambda(D)\le\int_{J'}\nu_\lambda^s(B\times[1,2])\,ds\to0
		\]
		by the translated slab bound and weak convergence.
		Also \(b_\lambda(M\times[0,\delta])\le A_0(\delta+\lambda^{-2})\).
		A finite covering followed by \(\delta\downarrow0\) thus gives
		\(\|C_\lambda\|(D)\to0\) on every compact set disjoint from
		\(\mathcal S\), including sets meeting time zero.
		
		Suppose a path in this complement joins the two initial open sides.
		Smooth and perturb it there to a properly embedded arc with both
		endpoints on \(M\times\{0\}\) and interior at positive times. In a
		small product tube about it disjoint from \(\mathcal S\), pull back
		a smooth compactly supported three-form of integral one from the
		transverse three-ball, extending by zero outside the tube. This
		closed form \(\omega\) has a compactly supported primitive on the
		half-space of times, given by
		\(\alpha(\cdot,t)=-\int_t^\infty\iota_{\partial_s}\omega(\cdot,s)\,ds\).
		Indeed \(d\omega=0\) gives \(d\alpha=\omega\), and \(M\) is compact.
		For testing currents we extend \(\alpha\) smoothly across time zero
		and cut it off at negative times. Exactly one of the two end disks
		lies in \(K\). Stokes' theorem gives
		\[
		1=\left|\int_{K\times\{0\}}\omega\right|
		=\left|\int_{M_0\times\{0\}}\alpha\right|
		=|C_\lambda(\omega)|\to0,
		\]
		a contradiction. Here the intersection argument uses integer
		currents, so no choice of representatives of mod-two chains is needed.
		
		Every point with \(u\ne0\) is joined to the initial slice in the
		complement of the level set track by
		\cite[Theorem~1(i)]{WhiteTop}, and its sign determines the initial
		side. Any point of \(\mathcal M\) through \(T_{\rm disc}\) lies on
		both spacetime boundaries, so every neighborhood meets both strict
		phases. A connected open neighborhood missing \(\mathcal S\) would
		then give the forbidden path. This proves the support identity.
		
		We use the usual integral, cyclic and unit-regular closure properties
		of this construction \cite[Section~2.1]{CHH},
		\cite[Theorems~3.3 and~4.2, Remark~4.4]{WhiteMod},
		\cite[Theorem~4.2]{SWreg}, and \cite[Sections~10--14]{WhiteFlow}.
		Here cyclic means that the associated mod-two chain has zero
		boundary at almost every time. For the blow-ups used below the
		rescaled ambient metrics converge smoothly on compact subsets in
		normal coordinates. With the local mass bounds from
		\eqref{eq:growth}, we apply the compactness and closure theorems
		\cite[Theorems~10.1, 10.2 and 13.1]{WhiteFlow} on compact
		subintervals and exhaust the limiting spacetime. For smoothly
		converging metrics see also the end of \cite[Section~14]{WhiteFlow}.
		At almost every time one can pass to a further subsequence of
		varifolds with locally bounded first variation, as required for
		mod-two closure. Thus the limit is integral, cyclic and unit-regular.
		We spell out the smooth convergence argument of
		\cite[Lemma~4.1 and Theorem~4.2]{SWreg} in this setting. If support
		points \(Y_i\) of the dilated flows tend to a multiplicity-one
		regular point \(Y\) of the limit, their densities tend to one.
		Indeed, compare with a fixed earlier Gaussian scale, pass to the
		limit using \eqref{eq:growth} for the tails, and then send the scale
		to zero. The lower bound one is recalled below. The backward
		tangents at \(Y_i\) are Euclidean self-similar flows, so the density
		gap in \cite[Lemma~4.1]{SWreg} makes their negative-time slices
		multiplicity-one planes for large \(i\). Unit regularity therefore
		excludes singular points in a fixed smaller neighborhood of \(Y\).
		By the same comparison at a fixed scale, the Gaussian ratios at support points
		in a still smaller neighborhood are uniformly bounded above by
		\(1+\epsilon\) for any prescribed \(\epsilon>0\)
		at sufficiently small scales. In the isometric embeddings the extra
		normal velocity is the negative trace of the ambient second
		fundamental form on the tangent plane. Under dilation this term
		tends smoothly to zero as a function of position and tangent plane
		on compact sets. The estimates of \cite[Theorem~4.1]{Whi} and
		interior parabolic estimates now give smooth convergence.
		The initial smooth flow agrees with the Brakke flow with multiplicity
		one for short time by smooth consistency and local regularity.
		
		\smallskip
		\noindent\emph{Stopping time.}
		Put \(\lambda_{\rm cyl}=\sqrt{2\pi/e}\) and choose
		\(\lambda_{\rm cyl}<\lambda_*<\min(2,\Upsilon)\), with
		\(\Upsilon\) as in \cite[(11), Corollary~1.4]{CHH}.
		Write \(\Theta(x,t)\) for the Gaussian density of the fixed
		Brakke flow. Set
		\[
		T=\min\big\{T_{\rm disc},\
		\inf\{t>0:\exists x\in M,\ \Theta(x,t)\ge\lambda_*\}\big\},
		\qquad \inf\varnothing=\infty .
		\]
		Then \(T>0\). At a point of the track with \(0<t<T\), every
		backward tangent flow is a nonzero self-similar ancient Euclidean
		flow in \(T_xM\), with entropy \(\Theta(x,t)<\lambda_*\).
		Here we use Brakke compactness and Gaussian monotonicity, with the
		bounded ambient error tending to zero on rescaling. At positive
		times the Gaussian density is at least one throughout \(\mathcal S\).
		This follows first at almost every point on almost every integral
		slice by monotonicity with center time shifted slightly forward and
		then by upper semicontinuity. Such points are dense in \(\mathcal S\)
		by the Brakke inequality for nonnegative spatial tests.
		For the self-similar backward tangent, cyclicity and integrality
		of almost every negative slice imply them for the slice at \(-1\)
		by dilation. Its Gaussian stationarity gives locally bounded mean
		curvature, so its tangent cones are stationary and cyclic by
		\cite[Theorem~3.3]{WhiteMod}. Their entropy is at most that of
		the slice, hence below two. They are multiplicity-one planes by
		\cite[Lemma~3.1 and proof of Theorem~3.2]{CHH}. Allard
		regularity followed by elliptic regularity gives a smooth embedded
		shrinker. By the definition of \(\Upsilon\) this leaves only a
		multiplicity-one plane, sphere or cylinder. A plane gives
		regularity by unit regularity. Conversely at a smooth support
		point the backward tangent is supported in a plane, hence is a
		single plane by the density bound. Thus, for \(t<T\),
		\[
		\spt\mu_t\subset M_t,\qquad
		\mu_t\llcorner\mathcal M_{{\rm reg},t}
		=\mathcal H^2_g\llcorner\mathcal M_{{\rm reg},t}.
		\]
		In particular the notions of regularity for the level set
		track and the Brakke flow agree on this open time interval.
		The spatial symmetry dimensions of the shrinking sphere and
		cylinder are zero and one. Thus the stratification bound of
		\cite{WhiteStrat}, with \(\mathcal Z\) restricted here to \(t<T\), is
		\begin{equation}\label{eq:singular-size}
			\dim_{\mathcal H,\mathrm p}\mathcal Z\le1,\qquad
			\mathcal H^2_{\mathrm p}(\mathcal Z)=0.
		\end{equation}
		For clarity, we give the covering argument for this bound in our
		ambient metric. At any \(X\in\mathcal Z\) and any fixed
		\(0<\epsilon<1/10\), for every sufficiently small \(r\) the
		singular points in the parabolic ball of radius \(r\) at \(X\)
		lie within parabolic distance \(\epsilon r\) of a spatial line
		through \(X\) at its time, in normal coordinates. The line may
		depend on \(r\). Otherwise, dilate along a violating sequence and
		pass to a backward tangent \(\mu^*\). Let \((z,s)\) be any limit
		of rescaled singular points along this subsequence. Their original
		densities are at least \(4/e\), the smaller of the sphere and
		cylinder densities. For every fixed \(v<\min(s,0)\) at which the
		slices converge, monotonicity and \eqref{eq:growth} give
		\[
		\frac4e\le\frac1{4\pi(s-v)}
		\int \exp\left(-\frac{|y-z|^2}{4(s-v)}\right)\,d\mu^*_v(y).
		\]
		For \(s<0\) let \(v\uparrow s\). The right side tends to at most one.
		For \(s>0\) let \(v\uparrow0\). Both models have vanishing local
		mass, and the Gaussian tails are uniform, so the limit is zero.
		For \(s=0\) the same integral tends to zero off the center of the
		sphere or the axis of the cylinder. This proves the asserted
		containment by compactness.
		
		On each compact interior slab, group the points according to the
		bound \(r<1/k\) on which the containment holds for all such radii.
		In each group, a ball of radius \(r<1/k\) centered in the group
		can be covered, on the group, by at most \(C/\epsilon\) balls of
		radius \(C\epsilon r\) centered in the group, by covering the line
		segment and recentering. Iteration for small \(\epsilon\) gives
		dimension at most
		\(\log(C/\epsilon)/\log(1/(C\epsilon))\).
		Take the countable union over \(k\) and an exhaustion by slabs,
		then let \(\epsilon\downarrow0\). The time projection is Lipschitz
		for the square-root distance on time, so the exceptional times
		have Lebesgue measure zero.
		The spacetime support is the closure of the regular track in this
		interval. This description includes extinction points even if the
		slice measure there vanishes.
		
		For the topology, let \(W[0,t]\) be the complement of \(\mathcal M\)
		in \(M\times[0,t]\), and \(W[s]\) its slice at \(s\). Every loop in
		\(W[0,t]\) is homotopic there to a loop in \(W[0]\), and the map
		\(H_1(W[t])\to H_1(W[0,t])\) is injective by
		\cite[Theorem~1(ii),(iii)]{WhiteTop}. Since \(W[0]\) consists
		of two open balls, \(H_1(M\setminus M_t)=0\). At regular times
		Alexander duality gives \(H^1(M_t)=0\). Each component separates
		and is orientable, so compactness gives precisely a finite disjoint
		union of spheres. We set \(e(t)=\int_{M_t}|\HH|^2\,d\mu_t\)
		at regular times. Until we exclude \(T<\infty\), all the following
		transport identities are taken on compact slabs in \([0,T)\).
		
		We fix an isometric embedding \(\iota:M\to\mathbb R^d\). The extra
		normal velocity in the Euclidean equation is
		\(-\operatorname{tr}_{TM_t} A_{\iota(M)}\), bounded in terms of \(M\).
		For clarity, let \(\rho_{x,t}(p,s)\) be the Euclidean backward heat
		kernel of surface dimension two, with pole \((\iota(x),t)\), evaluated
		at \((\iota(p),s)\), \(s<t\). The Brakke inequality and tangential
		integration by parts give, with \(F=\HH-\HH_{\R^d}\) and
		\(S=\HH_{\R^d}+(\iota(p)-\iota(x))^\perp/(2(t-s))\),
		\[
		\frac{d}{ds}\int\rho_{x,t}\,d\mu_s
		\le -\int\rho_{x,t}(|S|^2+F\cdot S)\,d\mu_s
		\le C\int\rho_{x,t}\,d\mu_s .
		\]
		Here the inequalities hold in integrated form between any two
		earlier times. In the first inequality the difference between the
		Brakke integrand and the displayed negative square with forcing is
		\(\diver_{M_s}(\rho_{x,t}(\iota(p)-\iota(x))^\top/(2(t-s)))\).
		Its integral vanishes by first variation at almost every time. This is
		the forced monotonicity estimate of \cite[Eq.~(3.3)]{MS}. Thus
		for \(0<\tau\le t<T\), at a regular track point \((x,t)\),
		\begin{equation}\label{eq:gauss-clear}
			1\le\frac{e^{C\tau}}{4\pi\tau}
			\int_M\exp\left(-\frac{|\iota(y)-\iota(x)|^2}{4\tau}\right)
			\,d\mu_{t-\tau}(y).
		\end{equation}
		After proving weak continuity of \(\mu_t\), we extend
		\eqref{eq:gauss-clear} to the closed track for \(0<\tau<t\).
		For \(0<\delta\le t\), applying the same monotonicity formula with
		center \((x,t+r^2)\) at times \(t-\delta\) and \(t\) yields
		\begin{equation}\label{eq:growth}
			\frac{e^{-1/4}}{4\pi r^2}\mu_t(B_r^g(x))
			\le\frac{e^{C\delta}}{4\pi(r^2+\delta)}\mu_{t-\delta}(M).
		\end{equation}
		This bound is uniform for \(t\ge\delta>0\) with \(\delta\) fixed,
		and also holds in extrinsic balls. In fact \eqref{eq:growth}
		holds for the fixed Brakke flow at all positive times, even if
		\(T<\infty\) and \(t\ge T\). Its derivation uses only the Brakke
		inequality and first variation. In particular we may take
		\(\delta=T/4\) for original times in \([T/2,3T/2]\) when taking
		two-sided blow-ups at the stopping time. We do not use the support
		identity or equality in the area dissipation formula beyond \(T\).
		
		\smallskip
		\noindent\emph{Transport across the singular set.}
		For fixed \(0\le a<b<T\), let \(q\) be any bounded locally
		constant function on the regular spacetime track. We set \(q=0\) on
		the singular set. For smooth \(\psi\) put
		\(D_t\psi=\partial_t\psi+\langle\nabla\psi,\mathbf H\rangle\).
		We claim
		\begin{equation}\label{eq:transport-q}
			\int q_b\psi_b\,d\mu_b-\int q_a\psi_a\,d\mu_a
			=\int_a^b\!\int q\big(D_t\psi-\psi|\mathbf H|^2\big)\,d\mu_t\,dt .
		\end{equation}
		In fact the global Brakke inequality gives
		\(\mu_t(M)+\int_0^t e(s)\,ds\le |M_0|\).
		The initial flow is smooth on some \([0,3\delta]\).
		For \(0<\eta<1\) cover the compact singular set in the slab by
		finitely many parabolic balls
		\(P_i=B_{r_i}(p_i)\times(t_i-r_i^2,t_i+r_i^2)\)
		with \(\sum_i r_i^2<\eta\) and doubled balls at times \(t>\delta\).
		The balls may extend past \(a,b\). We write
		\(d\lambda=d\mu_t\,dt\) on this slab. By \eqref{eq:growth},
		\[
		\sup_{t\in[a,b]}\mu_t((2P_i)_t)\le C_\delta r_i^2,\qquad
		\lambda(2P_i)\le C_\delta r_i^4 .
		\]
		Since \(\mu_t(\mathcal Z_t)\le C_\delta\sum_i r_i^2<C_\delta\eta\),
		we have \(\mu_t(\mathcal Z_t)=0\) at every time.
		We choose \(0\le\zeta_i\le1\) smooth, equal to one on \(P_i\),
		supported in \(2P_i\), with
		\(|\partial_t\zeta_i|+|\nabla\zeta_i|^2\le C r_i^{-2}\).
		Let \(\zeta=1-\max_i\zeta_i\), using \(\zeta=1\) for an empty
		cover. At almost every point on the regular track, the material derivative of the
		maximum agrees with that of a function attaining the maximum there.
		After partitioning the track according to such a choice, we obtain by
		Cauchy--Schwarz
		\[
		\begin{aligned}
			\sup_{t\in[a,b]}\int(1-\zeta)\,d\mu_t&\le C_\delta\eta,
			&\int (1-\zeta)\,d\lambda&\le C_\delta\eta^2,\\
			\int|D_t\zeta|\,d\lambda
			&\le C_\delta\left(\eta+\sqrt{\eta}\,\|\mathbf H\|_{L^2(d\lambda)}\right).
		\end{aligned}
		\]
		Since \(\zeta\) vanishes near \(\mathcal Z\), ordinary smooth
		transport in regular charts with a partition of unity applies
		to \(q\zeta\psi\). The Lipschitz factor is admissible by the chain
		rule along the smooth normal motion. The endpoint error is at
		most \(2C_\delta\|q\psi\|_\infty\eta\), and the extra integral
		of \(q\psi D_t\zeta\) tends to zero. For
		\(f=|D_t\psi|+|\psi||\mathbf H|^2\in L^1(d\lambda)\), use
		\[
		\int (1-\zeta)f\,d\lambda
		\le C_\delta N\eta^2+\int_{\{f>N\}} f\,d\lambda
		\]
		and let \(\eta\downarrow0\) followed by \(N\to\infty\).
		This proves \eqref{eq:transport-q}, including singular endpoints.
		For \(q=1\) on the regular part, the right-hand side is absolutely
		continuous as a function of the upper endpoint. Thus the measures
		are weakly continuous, and for \(\psi=1\),
		\begin{equation}\label{eq:flow-identity}
			\int_a^b e(t)\,dt=\mu_a(M)-\mu_b(M).
		\end{equation}
		The bound \eqref{eq:gauss-clear} extends to the closed track
		for \(0<\tau<t\) by approximation by regular points.
		
		\smallskip
		\noindent\emph{Continuation through a candidate stopping time.}
		Suppose \(T<\infty\). The support identity, the one-sheet property,
		\eqref{eq:singular-size} and the topology of the regular slices
		have all been proved on \([0,T)\). Each bounded interval of
		logarithmic time in the proof of Proposition~\ref{prop:terminal}
		corresponds to a compact time interval strictly before \(T\).
		We may therefore apply that proposition at each point of the
		track at \(T\). All such points have nonzero backward tangents
		by the support property and monotonicity. Hence
		\[
		\sup_{x\in M}\Theta(x,T)\le\lambda_{\rm cyl}.
		\]
		Upper semicontinuity of Gaussian density and compactness of \(M\)
		give \(\Theta<\lambda_*\) throughout a neighborhood of the time
		slice \(T\), including slightly later times. Thus \(T=T_{\rm disc}\).
		We verify the hypothesis of \cite[Theorem~7 and Remark~9]{HWphase}
		without choosing a unique cylindrical axis.
		
		At \(T\) we only assert backward regularity for the level set track.
		A backward regular patch has density one by the single sheets just
		before \(T\), so unit regularity gives a two-sided smooth patch of
		the fixed Brakke flow. Conversely a smooth Brakke patch with one
		sheet gives a backward regular level set patch by the support identity
		through \(T\).
		
		At a regular patch before \(T\), the two local sides have opposite
		signs of \(u\). Indeed, the indicator that the signs agree is locally
		constant on the regular track and initially zero. Formula
		\eqref{eq:transport-q} with \(\psi=1\) makes its integral zero at
		every time before \(T\). At a backward regular point at \(T\) the same
		conclusion follows by continuity on the two sides. Use the inward
		normal of \(K_t\) to define signed mean curvature \(H\).
		
		Fix a backward singular point \(X=(x,T)\).
		We first show that \(H\ne0\) at all regular points sufficiently
		near \(X\) at times at most \(T\), as in
		\cite[proof of Proposition~8.2(iv)]{CHH}.
		Otherwise take regular \(X_i\to X\) with \(H(X_i)=0\), and let
		\(r_i\) be the supremum of radii \(r\le1\) on whose two-sided
		parabolic ball at \(X_i\) the fixed Brakke flow is smooth with
		multiplicity one and \(|A|\le r^{-1}\). Then \(r_i\to0\).
		Dilate at \(X_i\) by \(r_i^{-1}\), using the Brakke flow also
		beyond \(T\). By a diagonal extraction on arbitrarily large
		two-sided time intervals we obtain a unit-regular cyclic integral
		Brakke flow in \(\R^3\) defined for all times, possibly empty
		after extinction, of entropy at most
		\(\Theta(X)\le\lambda_{\rm cyl}\). For this last bound, compare any fixed Gaussian
		integral on the dilated flow with the integral centered at the
		corresponding moving center at a fixed small original backward
		scale \(\rho\). The latter center tends to \(X\), the monotonicity
		factor is at most \(e^{C\rho^2+o(1)}\), and we may take
		\(T-\rho^2\) a regular time. Let \(i\to\infty\), then
		\(\rho\downarrow0\). The quadratic growth bound controls Gaussian
		tails. This argument at almost every limiting time suffices by
		monotonicity.
		
		The normalized curvature bound holds in a fixed two-sided ball
		about the origin. On a smaller ball the local interior estimates
		give bounds for all curvature derivatives. A graph patch of fixed
		size through the origin at time zero follows by lifting segments
		in the tangent plane using the curvature bound. Restricting the
		patch and following the smooth normal motion for a shorter interval
		in both time directions gives smooth subsequential convergence of
		these patches. The limit patch lies in the support of the limiting
		flow by the local area lower bound on the graphs. In particular
		time zero is strictly before extinction, and the patch has mean
		curvature zero at the origin. The classification \cite[Theorem~1.2]{CHH} excludes all nonflat
		models, since the sphere, cylinder, bowl and ancient oval have
		nonvanishing mean curvature wherever smooth. The only remaining model is a stationary
		multiplicity-one plane. It cannot disappear at a finite time by
		unit regularity. Smooth convergence on a parabolic ball
		of radius two then contradicts the definition of \(r_i\).
		
		We next show that the sign of \(H\) is fixed near \(X\) on the
		regular track before \(T\). In a small spacetime cylinder where
		\(H\ne0\) at regular points put \(q_\pm=\ind_{\{\pm H>0\}}\).
		The proof of \eqref{eq:transport-q} applies locally to these weights
		with tests supported inside the cylinder, on every slab ending
		before \(T\). Let \(0\le\chi\le1\) be a smooth ambient spatial
		cutoff supported there and equal to one on a smaller ball about
		\(\iota(x)\). For \(Y=(y,b)\) near \(X\), \(b<T\), write
		\[
		\rho_Y(p,s)=\frac{\exp(-|\iota(p)-\iota(y)|^2/(4(b-s)))}
		{4\pi(b-s)},\qquad
		I_\pm^Y(s)=\int q_\pm\chi\rho_Y\,d\mu_s .
		\]
		For a.e.\ \(s<b\) sufficiently close to \(b\),
		\[
		(I_\pm^Y)'(s)\le C I_\pm^Y(s)+
		C(b-s)^{-1}e^{-c/(b-s)} .
		\]
		Indeed, put \(F=\HH-\HH_{\R^d}\) and
		\(S=\HH_{\R^d}+(\iota(p)-\iota(y))^\perp/(2(b-s))\).
		On a regular slice integration by parts gives the integrand
		\[
		q_\pm\rho_Y
		\left[-\chi(|S|^2+\langle F,S\rangle)
		-\operatorname{tr}_{TM_s}D^2\chi + D\chi\cdot F\right].
		\]
		Writing \(z=\iota(p)-\iota(y)\), we have used
		\[
		\int q_\pm \rho_Y\left(D\chi\cdot\HH_{\R^d}
		-\frac{D\chi\cdot z^\top}{2(b-s)}\right)d\mu_s
		=-\int q_\pm\rho_Y\operatorname{tr}_{TM_s}D^2\chi\,d\mu_s .
		\]
		There is no spatial derivative of \(q_\pm\) on the support of the
		test. The term \(-\chi(|S|^2+\langle F,S\rangle)\) is bounded
		above by \(C\chi\), and the derivatives of \(\chi\) stay a fixed distance
		from \(y\). The weighted integral is absolutely continuous on
		compact subintervals by \eqref{eq:transport-q}.
		
		If regular points \(Y_i\) of a given sign tend to \(X\) from below,
		then \(I_\pm^{Y_i}(s)\to1\) as \(s\uparrow b_i\) for that sign.
		Integrating from \(T-\tau<b_i\) to \(b_i\) and sending
		\(i\to\infty\) gives
		\[
		1\le e^{C\tau}\int q_\pm\chi\rho_X(\cdot,T-\tau)\,d\mu_{T-\tau}
		+o_{\tau\downarrow0}(1).
		\]
		If both signs accumulated, addition and \(\tau\downarrow0\) would
		give \(2\le\Theta(X)\), a contradiction. By continuity on regular
		patches the common sign also holds at regular points of the final
		slice in a smaller neighborhood.
		
		After interchanging \(K,K'\) if necessary, the mean curvature
		vector thus points strictly into \(K_s\) throughout this regular
		neighborhood. We give the last comparison argument
		\cite[proof of Theorem~11, Claim~2]{HWphase}. In a smaller ball
		\(B\) and a shorter backward interval, for \(s_1<s_2\le T\) we have
		\[
		K_{s_2}\cap B\subset K_{s_1}.
		\]
		Otherwise center a small closed geodesic ball at a point of
		\(K_{s_2}\cap B\) outside \(K_{s_1}\), disjoint initially from
		\(K_{s_1}\) and contained in the comparison neighborhood. At its
		first contact, continuity
		of \(u\) places the contact point on the interface. It must lie on the boundary of the ball, since an
		interior contact would give a fixed neighborhood free of the
		interface at all slightly earlier times and hence a zero backward
		tangent. The earlier interfaces miss the open ball. On dilation
		this places the backward tangent in the closed outer half-space
		bounded by the tangent plane of the ball. A round shrinking sphere or
		cylinder cannot lie in such a half-space. Thus contact
		is regular, and the strictly inward velocity implies that the
		region met the ball already slightly earlier, a contradiction.
		
		In fact \(K_{s_2}\cap B\subset K_{s_1}\setminus M_{s_1}\).
		For a point \(p\) on the interface at \(s_2\), there is a time
		\(s_1<\tau<s_2\) with \(p\in\operatorname{int}K_\tau\).
		At a regular point this follows from the inward velocity. At a
		singular point take a sequence of backward dilations converging
		to a multiplicity-one sphere or cylinder. At rescaled time \(-1\)
		the convergence is smooth near the limiting boundary and the
		interior side is determined by the direction of the mean curvature
		vector. A compact path from a point just inside this boundary to
		the origin stays in the solid interior and eventually misses all
		approximating interfaces by Gaussian clearing. Indeed, otherwise
		intersection points on the path would converge along a subsequence
		to a point at positive distance from the limiting interface.
		Apply \eqref{eq:gauss-clear} at those points at rescaled time
		\(-1\), first passing to the limit at fixed backward increment
		\(h>0\) and then letting \(h\downarrow0\). The right side tends
		to zero by \eqref{eq:growth} and the positive distance, a contradiction.
		Thus the origin is on the interior side at those earlier times.
		If \(p\in K_{s_2}\setminus M_{s_2}\), it is already interior.
		In either case the weak inclusion applied to a small ball around
		\(p\) puts \((p,s_1)\) in the spacetime interior of
		\(\mathcal K\), since \(s_1\) lies strictly inside the comparison
		interval. This proves strict inclusion. With the opposite choice
		of side, strict inclusion for \(K'_s\) gives mean concave type for
		\(K_s\), since the two regions cover \(M\) and intersect in \(M_s\).
		
		Thus every backward singular point at \(T\) is of mean convex or
		mean concave type. By \cite[Theorem~7 and Remark~9]{HWphase},
		\(T<T_{\rm disc}\), a contradiction. The preceding estimates therefore hold
		on every finite time interval.
	\end{proof}
	
	\smallskip
	\noindent\emph{Restarts at regular times.}
	Let \(T\) be a regular time, \(M_T=\bigsqcup_{i=1}^N C_i\), and
	write \(\mu_s^{C_i}\) for the measure of the flow starting from
	\(C_i\) at time zero. For every \(s\ge0\),
	\begin{equation}\label{eq:finite-restart}
		M_{T+s}=\bigsqcup_{i=1}^N\mathcal F_s(C_i),\qquad
		\mu_{T+s}=\sum_{i=1}^N\mu_s^{C_i}.
	\end{equation}
	To prove the set identity for \(N\ge2\), fix \(L<\infty\) and
	let \(d_i\) solve the level set equation with initial data
	\(\dist_g(\cdot,C_i)\). By quantitative avoidance
	\cite[Theorem~15]{HW}, the zero sets remain disjoint. Compactness
	gives a \(\delta>0\) with
	\[
	3\delta<\min_{i<j}\min_{M\times[0,L]}\max\{d_i,d_j\}.
	\]
	The function \(d=\min\{\delta,d_1,\ldots,d_N\}\) is locally
	constant or agrees locally with \(\min\{\delta,d_i\}\) for a
	single \(i\). Invariance under nondecreasing reparametrization
	makes \(d\) a level set solution. Since \(\{d(\cdot,0)=0\}=M_T\),
	the semigroup property gives the first identity on \([0,L]\).
	The cases \(N=0,1\) follow directly. The second identity holds
	at common regular times by unit density and hence at every time
	by weak continuity. Thus \eqref{eq:finite-restart} also defines the flow
	and its area measures for a finite disjoint union of initial spheres,
	regardless of the number of minimal spheres in \(M\).
	
	\subsection{Convergence and topology of the limit}\label{sec:genus}
	We first show that the limit components in the following compactness
	argument have genus zero. We use the same argument in
	Lemma~\ref{lem:unstabletrap}. Suppose \(F_i\) are finite
	disjoint unions of smooth embedded spheres with
	\[
	\sup_i\left(|F_i|+\int_{F_i}|A_{F_i}|^2\right)<\infty,\qquad
	|F_i|_{\rm var}\rightharpoonup\sum_\alpha m_\alpha|R_\alpha|_{\rm var},
	\]
	where \(|\cdot|_{\rm var}\) denotes the associated varifold and
	the sum is finite, \(m_\alpha\in\mathbb N_{>0}\), and the
	\(R_\alpha\) are disjoint smooth closed connected embedded surfaces.
	Then each \(R_\alpha\) is a sphere. Indeed, every such surface
	in \(S^3\) separates and is two-sided. We fix \(R=R_\alpha\) and
	\(m=m_\alpha>0\). In a tube disjoint from the other components
	write \(z,\pi,n\) for signed distance, projection and \(\nabla z\).
	We choose a smooth function \(0\le f\le1\) of position and unoriented
	tangent plane, supported inside the tube where
	\(|\langle\nu,n\rangle|>1/2\), equal to one near the tangent
	planes of \(R\) along \(R\). Here \(\nu\) is either unit normal
	to the plane. We set \(f_i(p)=f(p,T_pF_i)\). Varifold convergence gives
	\[
	|T_i|\to0,\quad T_i=\{1/3\le f_i\le2/3\},\qquad
	\int_{T_i}|\nabla_{F_i}f_i|
	\le C |T_i|^{1/2}\left(\int_{F_i}(1+|A_{F_i}|^2)\right)^{1/2}=o(1).
	\]
	By coarea choose a regular value \(s_i\in(1/3,2/3)\) for which
	\(G_i=\{f_i\ge s_i\}\) satisfies \(\mathcal H^1(\partial G_i)=o(1)\).
	The projection is locally invertible up to this boundary.
	Orient \(G_i\) by projection to \(R\), and let
	\(N_i(x)=\#(G_i\cap\pi^{-1}(x))\). Then
	\[
	\int_R N_i=\int_{G_i}J_\pi\longrightarrow m|R|,\qquad
	\left|\int_R N_i\diver_R X\right|
	=\left|\int_{\partial G_i}\pi^*(\iota_X d\mu_R)\right|
	\le C\|X\|_\infty\mathcal H^1(\partial G_i).
	\]
	For the first limit, bound \(\ind_{G_i}\) above and below by
	continuous cutoffs of \(f_i\) vanishing near zero and equal to
	one near one. Both weighted Jacobian integrals tend to \(m|R|\).
	The second identity is Stokes' theorem for the oriented area
	form. The \(BV\) Poincar\'e inequality bounds the \(L^1\) distance from \(N_i\)
	to its average by \(C\mathcal H^1(\partial G_i)\). Since that average
	converges to \(m\) and \(N_i\) is integer valued, we obtain
	\[
	\|N_i-m\|_{L^1(R)}\to0,\qquad
	|\{N_i\ne m\}|\to0,\qquad
	\mathcal H^1(\pi(\partial G_i))\to0 .
	\]
	If \(R\) has positive genus, choose two smooth embedded loops
	meeting transversely once. In two fixed narrow annuli around
	them take parallel loops \(\gamma^a_s\), \(a=1,2\), \(|s|<d\),
	so that every pair from distinct families still meets exactly once.
	We set \(B_i=\pi(\partial G_i)\) and
	\(J_i^a=\{s:\gamma_s^a\cap B_i\ne\varnothing\}\).
	For \(s\notin J_i^a\), \(N_i\) is constant on \(\gamma_s^a\)
	by proper local invertibility. The Lipschitz bound on the annular
	coordinate and integration in that coordinate give
	\[
	|J_i^a|\le C\mathcal H^1(B_i)=o(1),\qquad
	\big|\{s\notin J_i^a:N_i|_{\gamma_s^a}\ne m\}\big|
	\le C|\{N_i\ne m\}|=o(1).
	\]
	We choose one loop of each family avoiding the projected boundary
	with \(N_i=m\). On each loop the inverse image in \(G_i\) with largest \(z\)-coordinate
	defines a smooth lift. The two lifts agree over the unique crossing
	of the base loops. Since projection is locally invertible, the lifted
	loops intersect transversely exactly once and lie on the same component
	of \(F_i\). Their mod-two intersection number is therefore one,
	contrary to \(H_1(S^2;\mathbb Z_2)=0\).
	
	\begin{lemma}\label{lem:weightlimit}
		Assume the list of embedded minimal two-spheres in \(M\) is finite.
		For every immortal flow from a smooth embedded sphere there are
		pairwise disjoint embedded minimal spheres \(P_1,\ldots,P_b\),
		\(b\ge1\), and \(m_i\in\mathbb N_{>0}\) such that
		\[
		\mu_t\rightharpoonup\sum_{i=1}^b m_i\,d\mu_{P_i},
		\qquad \lim_{t\to\infty}\sup_{x\in M_t}
		\dist_g(x,\textstyle\bigcup_i P_i)=0 .
		\]
		If \(\Ric_g>0\), then \(b=1\).
	\end{lemma}
	
	\begin{proof}
		We write \(a(t)=\mu_t(S^3)\), \(a_\infty=\inf_t a(t)\). By \eqref{eq:flow-identity},
		\begin{equation}\label{eq:tail}
			\int_T^\infty e(t)\,dt=a(T)-a_\infty\longrightarrow0 .
		\end{equation}
		For \(t>1\), immortality gives \(x\in M_t\). With \(\tau=1\),
		\eqref{eq:gauss-clear} implies \(a(t-1)\ge4\pi e^{-C}\), so
		\(a_\infty>0\). We set
		\(d_t=a(t)-a(t+1)\). For \(t\le s\le t+1\) and \(\phi\in C^1(S^3)\),
		\eqref{eq:transport-q} with \(q=1\) and \eqref{eq:flow-identity} give
		\[
		\begin{split}
			|\mu_s(\phi)-\mu_t(\phi)|
			&\le \|\phi\|_\infty d_t+
			\|\nabla\phi\|_\infty
			\left(\int_t^s a(q)\,dq\right)^{1/2}
			\left(\int_t^s e(q)\,dq\right)^{1/2}\\
			&\le \|\phi\|_\infty d_t+\|\nabla\phi\|_\infty\sqrt{a(0)d_t}.
		\end{split}
		\]
		Given \(t_j\to\infty\), choose globally regular \(s_j\in[t_j,t_j+1]\)
		with \(e(s_j)\le 2d_{t_j}\), using \(\int_{t_j}^{t_j+1}e=d_{t_j}\)
		and the fact that almost every time is regular. When \(d_{t_j}=0\),
		we have \(e=0\) almost everywhere on this interval.
		Thus \(\mu_{s_j}(\phi)-\mu_{t_j}(\phi)\to0\). By \eqref{eq:growth} with
		\(\delta=1\), the chosen slices have a uniform quadratic area
		bound. Their number of components is bounded as well. Indeed,
		on each closed component \(C\) of a regular slice the Euclidean
		Willmore inequality gives
		\begin{equation}\label{eq:willmore}
			16\pi\le\int_C|\HH_{\mathbb R^d}|^2
			\le 2\int_C|\HH|^2+C_M|C|,\qquad C_M\ge1 .
		\end{equation}
		Thus \(16\pi\#\pi_0(M_{s_j})\le 2e(s_j)+C_M a(0)\).
		The Gauss equation gives
		\(\int_{M_{s_j}}|A|^2\le e(s_j)+2\|\sec_M\|_\infty a(0)\).
		The area and genus bounds, the quadratic area growth estimate, and
		\(e(s_j)\to0\) give the hypotheses of \cite[Theorem~2.8]{MS}.
		We use only its varifold compactness conclusion. A subsequence
		converges as varifolds to an integral sum of disjoint smooth embedded
		minimal surfaces. For completeness, the local argument in
		Appendix~\ref{app:shrinkers} also yields precisely this conclusion
		in the minimal case. No assertion about isotopy of the approximating
		surfaces is needed. By the preceding argument,
		each limit component has genus zero.
		
		Enumerate the embedded minimal spheres as \(\Gamma_1,\ldots,\Gamma_N\)
		and write \(|\Gamma_i|=\Area(\Gamma_i)\). The set of possible limits
		is contained in the finite set
		\[
		\mathcal V=
		\left\{\sum_{i=1}^N n_i\,d\mu_{\Gamma_i}:
		n_i\in\mathbb Z_{\ge0},\
		\sum_{i=1}^N n_i|\Gamma_i|=a_\infty\right\},
		\qquad 0\le n_i\le a(0)/|\Gamma_i|.
		\]
		In the weak topology of measures,
		\(\mathcal C_T=\overline{\{\mu_t:t\ge T\}}\) is compact by the mass
		bound and connected by weak continuity. Therefore
		\(\bigcap_{k\ge1}\mathcal C_k\) is nonempty, compact and connected.
		It lies in \(\mathcal V\), so it equals \(\{\mu_\infty\}\).
		This proves \(\mu_t\rightharpoonup\mu_\infty\). Frankel's theorem
		permits only one component in the disjoint support if \(\Ric_g>0\).
		
		Let \(K=\spt\mu_\infty\), \(K\subset U\subsetneq M\) with \(U\)
		open. We fix \(0<4r<\dist_g(K,M\setminus U)\) and a finite cover
		\(M\setminus U\subset\bigcup_i B_r(p_i)\) with \(p_i\notin U\).
		Then
		\[
		\limsup_{t\to\infty}\max_i\mu_t(\overline B_{2r}(p_i))
		\le\max_i\mu_\infty(\overline B_{2r}(p_i))=0.
		\]
		Compactness gives \(d_r=\min_{d_g(x,y)\ge r}|\iota(x)-\iota(y)|>0\).
		We fix \(c>0\) so small that, for \(\tau=cr^2\),
		\(e^{C\tau}a(0)e^{-d_r^2/(4\tau)}/(4\pi\tau)<1/2\).
		If \(x\in M_t\cap B_r(p_i)\), the contribution from
		\(M\setminus B_r(x)\) to \eqref{eq:gauss-clear} is less than \(1/2\).
		Since \(B_r(x)\subset B_{2r}(p_i)\), the contribution from
		\(B_{2r}(p_i)\) is at least \(1/2\). Thus, for
		\(\delta=2\pi c e^{-C\tau}\),
		\[
		\mu_{t-cr^2}(B_{2r}(p_i))<\delta r^2
		\quad\Longrightarrow\quad M_t\cap B_r(p_i)=\varnothing .
		\]
		For large \(t\) this holds for all \(i\), giving \(M_t\subset U\).
	\end{proof}
	
	We record the regularity argument used below and in
	Lemma~\ref{lem:regular-time}. Let \(\mu_s^j\) be flows as in
	Proposition~\ref{prop:sphere}, allowing time translations and
	restrictions to independently evolving components.
	On an open time interval suppose
	\(\mu^j_s\rightharpoonup d\mu_{S_s}\) on a dense set of times,
	where \(S_s\) is a smooth compact embedded flow with multiplicity one.
	We assume a uniform area bound. Near any \((x,T)\) on this
	smooth track, the convergence is locally smooth with one sheet.
	
	Indeed, in the fixed embedding put
	\[
	\Theta^j_{y,t}(s)=\frac1{4\pi(t-s)}
	\int e^{-|\iota(q)-y|^2/(4(t-s))}\,d\mu^j_s(q),
	\qquad y\in\mathbb R^d.
	\]
	We choose \(0<\varepsilon<\varepsilon_{\rm Wh}\), the threshold in
	the smooth local regularity theorem with ambient curvature
	\cite[Sections~3--4]{Whi}, so small that
	\begin{equation}\label{eq:density-gap}
		1+2\varepsilon < \min\{4/e,\sqrt{2\pi/e}\}.
	\end{equation}
	These are the Gaussian densities of the shrinking round sphere
	and cylinder in dimension two. We choose \(s_0<T\) in the dense set
	so near \(T\) that the reference ratio
	\(e^{C(T-s_0)}\Theta_{\iota(x),T}(s_0)<1+\varepsilon/4\).
	Since the kernels at time \(s_0\) depend continuously on \((y,t)\)
	in \(C^0(M)\) for \(t>s_0\), weak convergence and a finite net
	give, on a smaller cylinder about \((x,T)\), for all large \(j\),
	\[
	\sup_{s_0<s<t}\Theta^j_{y,t}(s)
	\le e^{C(t-s_0)}\Theta^j_{y,t}(s_0)<1+\varepsilon .
	\]
	The first inequality follows from forced monotonicity. The density gap
	excludes every possible singular point of these flows in the
	cylinder. White's estimate for smooth flows, on a smaller cylinder
	whose backward comparison scales have initial times after \(s_0\),
	gives uniform curvature bounds. Interior estimates then give smooth
	local compactness. The limiting sheets, with their multiplicities,
	are determined by the measures on the dense set of times. In
	particular a second sheet would give density at least two there.
	This proves the criterion.
	
	\section{Multiplicity one at unstable minimal spheres}\label{sec:heat}
	In this section, we prove that an unstable minimal sphere occurring as a local limit
	of the flow has multiplicity one and that the convergence near the sphere is smooth.
	
	\begin{proposition}[Local multiplicity at an unstable sphere]\label{thm:main}
		Let \(\Sigma\subset M\) be an unstable embedded minimal sphere.
		Suppose a level set flow from a smooth embedded sphere satisfies
		\[
		\mu_t\rightharpoonup m\,d\mu_\Sigma\quad\text{in a neighborhood of }
		\Sigma\text{ as }t\to\infty,\qquad m\in\mathbb N_{>0}.
		\]
		Then \(m=1\). In a smaller fixed neighborhood, the late slices
		are single normal graphs converging smoothly to \(\Sigma\).
	\end{proposition}
	
	\subsection{Localization and cutoffs near singular fibers}\label{sec:capacity}
	We localize the flow near \(\Sigma\). We choose concentric tubular
	neighborhoods \(U_1\Subset U_2\) in the region of weak convergence and
	a regular time \(T\) such that
	\[
	M_t\cap(\overline U_2\setminus U_1)=\varnothing
	\quad(t\ge T).
	\]
	Indeed, the limiting measure vanishes on a neighborhood of the compact
	annulus \(\overline U_2\setminus U_1\), so the last argument in the
	proof of Lemma~\ref{lem:weightlimit} applies there. Let \(0\le\eta\le1\) be smooth,
	equal to one on \(\overline U_1\) and supported in \(U_2\).
	For a component \(C\) of \(M_T\) set
	\[
	\psi_C=
	\begin{cases}
		1-\eta,& C\subset U_1,\\
		\eta,& C\subset M\setminus\overline U_2 .
	\end{cases}
	\]
	By \eqref{eq:finite-restart}, the entire flow of \(C\) misses
	\(\spt\nabla\eta\). With \(q=1\), \eqref{eq:transport-q} gives
	\begin{equation}\label{eq:annulus-restart}
		\int_M\psi_C\,d\mu_s^C
		+\int_0^s\!\int_M\psi_C|\mathbf H|^2\,d\mu_\tau^C\,d\tau
		=\int_C\psi_C\,d\mu_C=0 .
	\end{equation}
	Both terms are nonnegative. Hence \(\psi_C=0\) on every regular
	patch of the flow of \(C\) and, by closure, on its entire track.
	Using the empty annulus again gives, for \(s\ge0\),
	\[
	M_{T+s}\cap U_1=\bigsqcup_{C\subset U_1}\mathcal F_s(C),
	\qquad
	\eta\mu_{T+s}=\sum_{C\subset U_1}\mu_s^C .
	\]
	Here \(C\) ranges over the components of \(M_T\) lying in \(U_1\).
	In particular the restricted flow satisfies the area identity
	\eqref{eq:flow-identity}. For the rest of this section
	we translate \(T\) to zero and use \(M_t,\mu_t,a(t),e(t)\) for
	this restriction. Then \(a(t)\downarrow m|\Sigma|\) and
	\eqref{eq:tail} holds.
	
	We choose a unit normal to \(\Sigma\) and let \(z\) be the corresponding
	signed distance. We write \(n_0=\partial_z\) for the extension of the
	normal along normal geodesics. In the calculations
	on \(\Sigma\), \(g_\Sigma\), abbreviated \(g\) in coordinate formulas,
	is its induced metric, and \(d\sigma=d\mu_\Sigma\). We set
	\[
	V=|A_\Sigma|^2+\operatorname{Ric}_{S^3}(n_0,n_0),
	\qquad L=\Delta_\Sigma+V,\qquad\Delta_\Sigma=\diver\nabla.
	\]
	Instability gives \(Lu=\kappa_0u\) for a positive eigenfunction \(u\)
	and some \(\kappa_0>0\).
	
	Let \(d_T=\sup_{t\ge T}\sup_{M_t}|z|\). For each \(\epsilon>0\),
	the compact subset of \(\overline U_1\) on which \(|z|\ge\epsilon\)
	has a neighborhood of zero limiting measure. The same clearing
	estimate as above gives
	\begin{equation}\label{eq:height}
		d_T\longrightarrow0.
	\end{equation}
	At a regular time \(t\ge T\), integration of
	\(\diver_{M_t}(z\nabla_{M_t}z)\) on the closed slice gives
	\begin{equation}\label{eq:weaktilt}
		\int_{M_t}\sin^2\alpha\,d\mu_t
		=\int_{M_t}|\nabla_{M_t}z|^2\,d\mu_t
		\le C d_T\big(a(0)+\sqrt{a(0)e(t)}\big),
	\end{equation}
	where \(\alpha\) is the angle between the unoriented normal and
	\(n_0\). Indeed \(\Delta_{M_t}z=\operatorname{tr}_{TM_t}\nabla^2z+
	\langle\nabla z,{\bf H}\rangle\), and \(\nabla^2z\) is bounded on
	the tube. Call a time good if it is globally regular and \(e(t)\le1\).
	For fixed \(\alpha_0\in(0,\pi/2)\), \(\ell>0\), set
	\(A_{\alpha_0}(t)=\mu_t\{\alpha\ge\alpha_0\}\). By
	\eqref{eq:weaktilt}, \(A_{\alpha_0}(t)\sin^2\alpha_0\) is bounded by
	\(Cd_T(a(0)+\sqrt{a(0)e(t)})\) for regular \(t\ge T\). Hence
	\eqref{eq:tail} and Cauchy--Schwarz give
	\[
	\sup_{\substack{t\ge T\\t\ {\rm good}}}A_{\alpha_0}(t)\longrightarrow0,
	\qquad \int_T^{T+\ell}A_{\alpha_0}(t)\,dt\longrightarrow0 .
	\]
	
	At every regular time the Gauss equation and Gauss--Bonnet give
	\begin{equation}\label{eq:gb}
		\int_{M_t}|A|^2\,d\mu_t
		=e(t)+2\int_{M_t}\sec_{S^3}(TM_t)\,d\mu_t-4\pi\chi(M_t)
		\le e(t)+C a(0).
	\end{equation}
	The inequality follows from \(\chi(M_t)=2\#\pi_0(M_t)\ge0\).
	
	\begin{lemma}\label{lem:weak-capacity}
		Let $\Sigma$ be a closed Riemannian surface, let $I=[a,b]$, and
		give $\Sigma\times\mathbb R$ the parabolic distance
		\[
		d_{\mathrm p}((x,s),(y,t))=\max\{d_\Sigma(x,y),|s-t|^{1/2}\}.
		\]
		Let $E\subset Q=\Sigma\times I$ be compact with
		$\mathcal H^{2}_{\mathrm p}(E)=0$. For every $\eta>0$ there is a
		smooth $0\leq B\leq1$ on $Q$ which vanishes in a relative
		neighborhood of $E$ and satisfies
		\begin{equation}\label{eq:weak-capacity}
			\iint_Q(1-B+|d_\Sigma B|^2+|\partial_sB|)\,d\mu_\Sigma\,ds<\eta .
		\end{equation}
		If $E$ misses the initial slice, one can take $B=1$ on
		$\Sigma\times[a,a+\sigma]$ for some $\sigma>0$.
	\end{lemma}
	
	\begin{proof}
		If \(E=\varnothing\), we take \(B\equiv1\). Otherwise, fix \(\kappa>0\)
		and choose \(0<\rho<\min\{1,\operatorname{inj}(\Sigma)/4\}\).
		If \(E\cap(\Sigma\times\{a\})=\varnothing\), we also require
		\[
		\rho<\tfrac14\sqrt{\tau},\qquad
		\tau=\min_{(x,s)\in E}(s-a)>0 .
		\]
		Since \(\mathcal H^2_{\mathrm p}(E)=0\) and \(E\) is compact, there are
		\((x_i,s_i)\in E\) and \(0<r_i<\rho\) such that
		\[
		E\subset\bigcup_{i=1}^N P_i,\qquad \sum_{i=1}^N r_i^2<\kappa,\qquad
		P_i=P_{r_i}(x_i,s_i),\quad
		P_r(x,s)=B_r(x)\times(s-r^2,s+r^2).
		\]
		
		Let \(0\le\phi\le1\) be smooth on \(\mathbb R\), with \(\phi=1\) on
		\([-1,1]\) and \(\phi=0\) for \(|t|\ge2\). Set
		\[
		v_i(x,s)=
		\phi\!\left(\frac{d_\Sigma(x,x_i)^2}{r_i^2}\right)
		\phi\!\left(\frac{s-s_i}{r_i^2}\right),\qquad
		S=\sum_{i=1}^N v_i^2,\qquad B=\phi(2S).
		\]
		Writing \(2P_i=P_{2r_i}(x_i,s_i)\), we have
		\[
		v_i=1\ \text{on }P_i,\qquad \spt v_i\subset 2P_i,\qquad
		|d_\Sigma v_i|\le\frac{2\sqrt2\,\|\phi'\|_\infty}{r_i},\qquad
		|\partial_s v_i|\le\frac{\|\phi'\|_\infty}{r_i^2}.
		\]
		The squared distance is smooth on \(B_{2r_i}(x_i)\), and the spatial
		factor vanishes outside \(B_{\sqrt2\,r_i}(x_i)\). Thus \(B\) is smooth,
		\(B=0\) on
		\(\bigcup_i P_i\), and \(B=1\) outside \(\bigcup_i 2P_i\).
		
		On the support of \(\phi'(2S)\) we have \(S\le1\). Hence
		\[
		\begin{aligned}
			|d_\Sigma B|^2
			&=16|\phi'(2S)|^2\left|\sum_i v_i\,d_\Sigma v_i\right|^2
			\le 16\|\phi'\|_\infty^2\sum_i |d_\Sigma v_i|^2,\\
			|\partial_s B|
			&=4|\phi'(2S)|\left|\sum_i v_i\,\partial_s v_i\right|
			\le 4\|\phi'\|_\infty\sum_i|\partial_s v_i|.
		\end{aligned}
		\]
		With \(d\lambda=d\mu_\Sigma\,ds\), we have
		\(\lambda(2P_i)=8r_i^2|B_{2r_i}(x_i)|\le C_\Sigma r_i^4\).
		Consequently,
		\[
		\begin{aligned}
			\iint_Q(1-B)\,d\lambda
			&\le \sum_i\lambda(2P_i)\le C\sum_i r_i^4,\\
			\iint_Q\bigl(|d_\Sigma B|^2+|\partial_s B|\bigr)\,d\lambda
			&\le C\sum_i r_i^{-2}\lambda(2P_i)\le C\sum_i r_i^2.
		\end{aligned}
		\]
		Since \(r_i<1\), the left-hand side of \eqref{eq:weak-capacity}
		is at most \(C\kappa\), with \(C\) independent of the cover.
		We choose \(\kappa<\eta/C\). In the initial-slice case,
		\(s_i-4r_i^2>a+3\tau/4\) for every \(i\), so
		\(B=1\) on \(\Sigma\times[a,a+\tau/2]\).
	\end{proof}
	
	On a compact time interval \(I\), let \(\pi\) denote nearest-point
	projection in the closed tube containing the localized flow. We write
	\(\mathcal Z\) for the singular points in this slab, with regularity at
	the endpoints understood relative to the original flow. The regular track is relatively open,
	so $\mathcal Z$ is compact. By \eqref{eq:singular-size},
	\(\mathcal H^2_{\mathrm p}(\mathcal Z)=0\).
	The map \((p,s)\mapsto(\pi(p),s)\) is Lipschitz in the parabolic
	distance on the closed tube. Its image \(E\) of \(\mathcal Z\) therefore
	has zero parabolic \(2\)-dimensional Hausdorff measure, as required by
	Lemma~\ref{lem:weak-capacity}.
	If the initial time is a globally regular time, $E$ misses the
	initial slice. For each fixed interval \(I\), we may choose any \(\eta>0\) in
	\eqref{eq:weak-capacity}.
	
	Away from $E$, every point in a fiber of the spacetime projection
	is a regular point of the flow. The compactness of the track and
	the inverse function theorem then give all the local inverse
	branches on which the angle with the collar normal is at most a
	fixed $\delta<\pi/2$. In particular the smooth angular sums and
	their flux identities can be formed on $Q\setminus E$. On each
	globally regular slice the angular sums are defined on the entire
	base, so slice integration and the spatial Poincar\'e estimates
	apply there. These slices have full measure in time by Section~\ref{sec:weight}.
	
	Suppose an angular cutoff $\xi$ on $Q\setminus E$ satisfies
	$0\le\xi\le1$ and
	$\partial_s\xi=\operatorname{div}J+R$, choose a smooth
	$\theta:[0,1]\to[0,1]$ with support in $(2/3,1]$ and $\theta=1$
	on $[3/4,1]$. The function $\widetilde\xi=\theta(B)\xi$ extends
	smoothly by zero across $E$. Its flux and remainder are
	\[
	\widetilde J=\theta(B)J,\qquad
	\widetilde R=\theta(B)R+\xi\theta'(B)\partial_s B
	-\theta'(B)\langle d_\Sigma B,J\rangle .
	\]
	The last two terms have total $L^1$ norm at most
	$C\eta+C\eta^{1/2}\|J\|_{L^2(Q\setminus E)}$. Also
	\[
	\|1-\widetilde\xi\|_1\le\|1-\xi\|_1+C\eta,\qquad
	\|d_\Sigma\widetilde\xi\|_2\le \|d_\Sigma\xi\|_2+C\eta^{1/2}.
	\]
	For the outer angular cutoff \(\zeta\), we instead use a smooth factor
	supported in \(\{B>1/3\}\) and equal to one on \(\{B\ge5/12\}\).
	If \(\zeta=1\) on the original graph region \(\mathcal U\), we restrict
	the region to \(\mathcal U\cap\{B>1/2\}\). The outer
	cutoff is still one throughout this region, and the inner cutoff
	has support compactly inside it whenever its angular thresholds
	are strictly inside those defining $\mathcal U$. The initial values
	of the cutoffs are preserved on a globally regular initial slice.
	
	\subsection{Angular cutoffs}\label{sec:angle-cutoff}
	We retain the projection \(\pi\), the normal \(n_0=\partial_z\), and
	the area measure \(d\sigma\) introduced above. We integrate in space on
	globally regular slices, which have full measure in time. For
	\(I_T=[T,T+1]\), \eqref{eq:gb} and \eqref{eq:tail} give
	\begin{equation}\label{eq:angle-window-bounds}
		\sup_{T\gg1}\int_{I_T}\int_{M_t}(1+|A|^2)\,d\mu_t\,dt<\infty,
		\qquad
		\lim_{T\to\infty}\int_{I_T}\int_{M_t}|H|^2\,d\mu_t\,dt=0.
	\end{equation}
	Here $H$ is the trace of the second fundamental form. The two bounds hold on intervals of any fixed length by subdivision.
	For the Gauss map calculation, we orient the frame chart and integrate
	on the local unit normal double cover, oriented by the chosen normal.
	We divide by two to recover the integral over the original surface.
	
	For $p\in M_t$ let $\alpha(p,t)\in[0,\pi/2]$ be the angle between
	the unoriented normal line to $M_t$ and the line spanned by $n_0(p)$.
	For $0<\delta<1/4$ choose a smooth cutoff $e_\delta=e_\delta(\alpha)$
	equal to one for $\alpha\leq\delta^2$ and zero for
	$\alpha\geq\delta$. We can arrange that $0\leq e_\delta\leq1$ and
	\[
	|e_\delta'(\alpha)|\leq
	\frac{C}{\alpha|\log\delta|}\quad(\delta^2<\alpha<\delta)
	\]
	by taking a smooth cutoff in $\log\alpha/|\log\delta|$. We use the
	same symbol for the corresponding even function on the unit sphere,
	whose two poles represent $\pm n_0$ in an adapted orthonormal frame.
	Integration in polar coordinates gives
	\begin{equation}\label{eq:angle-sphere-energy}
		\int_{\mathbb S^2}|\nabla_{\mathbb S^2}e_\delta|^2\,d\omega
		\leq\frac{C}{|\log\delta|}.
	\end{equation}
	
	\begin{lemma}\label{lem:angle-surface-energy}
		The angular cutoff satisfies
		\[
		\limsup_{T\to\infty}\int_{I_T}\int_{M_t}
		|\nabla_{M_t}e_\delta|^2\,d\mu_t\,dt
		\leq \frac{C}{|\log\delta|}.
		\]
	\end{lemma}
	
	\begin{proof}
		We choose a finite smooth partition of unity on $\Sigma$ subordinate to
		charts carrying oriented orthonormal frames of the tube with third
		vector $n_0$. Pull the partition back by $\pi$, and denote one of the
		resulting functions by $\eta$. In its chart let
		$n:M_t\to\mathbb S^2$ be the components of the oriented unit normal
		in the adapted frame. In the oriented frame, \(dn\) is the negative shape operator, composed
		with the oriented isometry \(T_pM_t\to T_{n(p)}\mathbb S^2\),
		up to a uniformly bounded term from the frame derivatives. Expanding
		its determinant gives
		\begin{equation}\label{eq:angle-frame-errors}
			|dn|\leq C(1+|A|),\qquad
			n^*d\omega=(\det A+R)\,d\mu_t,\qquad |R|\leq C(1+|A|).
		\end{equation}
		
		We set $\gamma_\delta=|\nabla_{\mathbb S^2}e_\delta|^2$ and let
		$\bar\gamma_\delta$ be its spherical average. There is a smooth
		one-form $\beta_\delta$ on $\mathbb S^2$, vanishing at both poles,
		for which
		\[
		d\beta_\delta=(\gamma_\delta-\bar\gamma_\delta)\,d\omega.
		\]
		Indeed, in polar coordinates $(s,\varphi)$ based at the north pole
		one can take
		$\beta_\delta=(\int_0^s(\gamma_\delta(a)-\bar\gamma_\delta)
		\sin a\,da)\,d\varphi$. The vanishing spherical integral gives a
		smooth extension at the south pole as well. Stokes' theorem yields
		\[
		\int_{M_t}\eta\, n^*(\gamma_\delta\,d\omega)
		=\bar\gamma_\delta\int_{M_t}\eta\,n^*d\omega
		-\int_{M_t}d\eta\wedge n^*\beta_\delta.
		\]
		We write \(d\lambda=d\mu_t\,dt\) on the oriented sheets over \(I_T\),
		with the factor \(1/2\) on the normal double cover understood, and
		restrict the following integrals to the frame chart over
		\(\operatorname{supp}\eta\). If \(f\) is a continuous function of
		the normal which vanishes at both poles, put
		\(m_f(\epsilon)=\sup_{\alpha\le\epsilon}|f|\). For
		\(0<\epsilon<\pi/2\), \eqref{eq:angle-window-bounds} gives
		\[
		\int |f(n)|^2\,d\lambda
		\le C m_f(\epsilon)^2+
		\frac{\|f\|_\infty^2}{\sin^2\epsilon}
		\int\sin^2\alpha\,d\lambda .
		\]
		We first let \(T\to\infty\) in \eqref{eq:weaktilt} and then let
		\(\epsilon\downarrow0\). Thus \(\|f(n)\|_{L^2(d\lambda)}\to0\).
		For fixed \(\delta\), this applies to \(f=|\beta_\delta|\) and
		\(f=\gamma_\delta\). By \eqref{eq:angle-frame-errors} and Cauchy--Schwarz,
		\begin{align*}
			\left|\int_{I_T}\int_{M_t}d\eta\wedge n^*\beta_\delta\,dt\right|
			&\le C\|\beta_\delta(n)\|_{L^2(d\lambda)}
			\|1+|A|\|_{L^2(d\lambda)}=o(1),\\
			\left|\int\eta\gamma_\delta(n)R\,d\lambda\right|
			&\le C\|\gamma_\delta(n)\|_{L^2(d\lambda)}
			\|1+|A|\|_{L^2(d\lambda)}=o(1).
		\end{align*}
		Since \(|\det A|\le |A|^2/2\), the signed Jacobian satisfies
		\(\left|\int\eta(\det A+R)\,d\lambda\right|\le C\) uniformly
		in \(T\). The Stokes identity above therefore gives
		\[
		\left|\int\eta\,\gamma_\delta(n)\det A\,d\lambda\right|
		\le C\bar\gamma_\delta+o(1).
		\]
		The identity \(|A|^2=H^2-2\det A\) now gives
		\[
		\int\eta\gamma_\delta(n)|A|^2\,d\lambda
		\le \|\gamma_\delta\|_\infty\int H^2\,d\lambda
		+2\left|\int\eta\gamma_\delta(n)\det A\,d\lambda\right|
		\le C\bar\gamma_\delta+o(1).
		\]
		The constants multiplying \(\bar\gamma_\delta\) are independent
		of \(\delta\). Since
		\(|\nabla_{M_t}e_\delta|^2\le C\gamma_\delta(n)(1+|A|^2)\),
		summing over the partition and using \eqref{eq:angle-sphere-energy}
		gives
		\[
		\limsup_{T\to\infty}\int_{I_T}\int_{M_t}
		|\nabla_{M_t}e_\delta|^2\,d\mu_t\,dt
		\le C\bar\gamma_\delta\le C|\log\delta|^{-1}.
		\]
	\end{proof}
	
	We set $\chi=e_\delta^2$. Define functions on the fixed base by
	\begin{equation}\label{eq:angle-moments}
		F(x,t)=\sum_{p\in M_t\cap\pi^{-1}(x)}\chi(p,t),\qquad
		G(x,t)=\sum_{p\in M_t\cap\pi^{-1}(x)}\chi(p,t)(1-\chi(p,t)).
	\end{equation}
	Only transverse inverse branches with $\alpha<\delta$ contribute.
	The weights vanish on a neighborhood of every critical point of
	$\pi|_{M_t}$. Compactness and the inverse function theorem therefore
	make both sums smooth off the projection of the spacetime singular
	set, including at critical values coming only from regular fibers.
	At every regular time the sums are defined on all of \(\Sigma\).
	A contributing branch is a normal graph of height \(h\) with
	\(|\nabla h|\le C\delta\) and area element uniformly comparable to
	\(d\sigma\).
	
	For every contributing inverse branch $p_i(x,t)$ let
	$e_i(x,t)=e_\delta(p_i(x,t),t)$. Cauchy--Schwarz gives
	\begin{equation}\label{eq:angle-moment-gradients}
		|\nabla\sqrt F|^2\leq\sum_i |\nabla e_i|^2,\qquad
		|\nabla F|^2+|\nabla G|^2\leq C F\sum_i|\nabla e_i|^2.
	\end{equation}
	The first estimate holds weakly across $F=0$, as follows by applying
	it to $\sqrt{F+\epsilon}$ and letting $\epsilon\downarrow0$.
	The integral of the right-hand sum over $\Sigma$ is at most
	$C\int_{M_t}|\nabla_{M_t}e_\delta|^2\,d\mu_t$. Define
	\[
	e_\delta^*(t)=
	\left|\int_\Sigma F(\cdot,t)\,d\sigma-m|\Sigma|\right|
	+\int_\Sigma G(\cdot,t)\,d\sigma .
	\]
	For fixed $\delta$ the area formula gives
	\begin{equation}\label{eq:angle-moment-averages}
		\lim_{T\to\infty}\int_{I_T} e_\delta^*(t)\,dt=0,\qquad
		\lim_{\substack{t\to\infty\\t\ {\rm good}}}e_\delta^*(t)=0 .
	\end{equation}
	Indeed \(J_\pi=(1+O(d_T))|\cos\alpha|\) and the area formula gives
	\[
	e_\delta^*(t)
	\le \big|a(t)-m|\Sigma|\big|+
	\int_{M_t}\!\big(|1-\chi J_\pi|+\chi(1-\chi)J_\pi\big)
	\le \big|a(t)-m|\Sigma|\big|+
	C_\delta\Big(d_Ta(t)+\int_{M_t}\sin^2\alpha\Big).
	\]
	The two limits in \eqref{eq:angle-moment-averages} now follow from
	\eqref{eq:weaktilt} and \eqref{eq:tail}.
	
	On each slab \(Q=\Sigma\times I\) let \(E\) be the projected singular set. For \(0<r<1/8\) put
	\[
	D_r=\{(x,t)\in Q\setminus E: |F(x,t)-m|<r,\ G(x,t)<r\}.
	\]
	On $D_r$ there are precisely $m$ branches with $\chi>1/2$.
	Indeed, $|z-\mathbf{1}_{\{z>1/2\}}|\leq2z(1-z)$ for $0\leq z\leq1$,
	so their number differs from $m$ by at most $|F-m|+2G<1$.
	The bound on $G$ excludes $\chi=1/2$. The selected branches therefore
	vary smoothly, and their heights are globally ordered at every point
	of $D_r$ by embeddedness and the chosen normal to $\Sigma$.
	
	For \(0<a<b<1/8\), we choose a smooth cutoff \(\xi=\xi_{a,b}(F,G)\)
	with \(0\le\xi\le1\), equal to one on \(\overline{D_a}\) and supported in
	\(D_b\), where closure and support are relative to \(Q\setminus E\). Such functions can be chosen successively
	with strictly nested thresholds. Each outer cutoff then equals one
	on an open neighborhood of the support of the preceding one.
	For fixed $a,b$, the preceding estimates give
	\begin{equation}\label{eq:angle-base-cutoff}
		\limsup_{T\to\infty}\int_{I_T}\int_\Sigma
		\big(1-\xi+|\nabla\xi|^2\big)\,d\sigma\,dt
		\leq\frac{C_{a,b}}{|\log\delta|}.
	\end{equation}
	To estimate \(1-\xi\), put
	\(a_t=|\Sigma|^{-1}\int_\Sigma\sqrt F\,d\sigma\) and
	\(b_t=|\Sigma|^{-1}\int_\Sigma F\,d\sigma\).
	Since \(a_t\le\sqrt{b_t}\), we have
	\((\sqrt{b_t}-a_t)^2\le b_t-a_t^2\) and
	\((\sqrt{b_t}-\sqrt m)^2\le |b_t-m|\). The Poincar\'e inequality
	therefore gives, on each time slice,
	\[
	\int_\Sigma|\sqrt F-\sqrt m|^2
	\le C\int_\Sigma|\nabla\sqrt F|^2+
	C\left|\int_\Sigma (F-m)\,d\sigma\right|.
	\]
	Upon integration in time, \eqref{eq:angle-moment-gradients},
	\eqref{eq:angle-moment-averages}, and
	Lemma~\ref{lem:angle-surface-energy} bound the limsup by
	\(C/|\log\delta|\). Chebyshev's inequality applied
	also to $G\geq0$ gives the desired bound on the complement of $D_a$.
	On the support of the derivatives of the cutoff, \(F\le m+b\).
	The second estimate in \eqref{eq:angle-moment-gradients} and
	Lemma~\ref{lem:angle-surface-energy} therefore bound the gradient
	term in \eqref{eq:angle-base-cutoff}.
	
	On a graph chart, write \(e_i=\mathcal A(x,h_i,\nabla h_i)\),
	where \(\mathcal A\) is smooth on the support of the weight. For
	fixed \(\delta\), its derivatives are bounded there. The normal
	velocity of the branch gives \(|(h_i)_t|\le C|H_i|\). For $b(e)=e^2$ or
	$b(e)=e^2(1-e^2)$, differentiation at fixed $x$ yields
	\[
	\partial_t b(e_i)=\operatorname{div}_\Sigma J_i+R_i,\qquad
	J_i=b'(e_i)\mathcal A_p(h_i)_t,\qquad
	R_i=\big(b'(e_i)\mathcal A_h-
	\operatorname{div}_\Sigma(b'(e_i)\mathcal A_p)\big)(h_i)_t.
	\]
	Here \(\mathcal A_p\) is the derivative with respect to the covector
	\(dh_i\), viewed as a tangent vector. Both expressions are intrinsic
	on the base and therefore agree on chart overlaps. As $|b'(e_i)|\leq C e_i$
	and $|\nabla^2 h_i|\leq C(1+|A_i|)$ on the contributing branches,
	summing gives, for $W=F,G$,
	\begin{equation}\label{eq:angle-time-flux}
		\partial_t W=\operatorname{div}_\Sigma J_W+R_W,\quad
		|J_W|^2\leq C_\delta F\sum_{i:\,\alpha_i<\delta}|H_i|^2,\quad
		|R_W|\leq C_\delta\sum_{i:\,\alpha_i<\delta}|H_i|(1+|A_i|).
	\end{equation}
	The fluxes extend by zero at the angular threshold. For
	\(Q_T=\Sigma\times I_T\) write
	\(d(T)=\int_{I_T}e(t)\,dt\). For fixed \(\delta,P_0>0\),
	\eqref{eq:angle-time-flux}, the area formula and
	\eqref{eq:angle-window-bounds} imply
	\[
	\|R_W\|_{L^1(Q_T\setminus E)}
	+\|J_W\|_{L^2((Q_T\setminus E)\cap\{F\le P_0\})}
	\le C_{\delta,P_0}\sqrt{d(T)} .
	\]
	On the supports of the cutoff derivatives, this estimate applies
	with \(P_0=m+b\).
	
	For fixed \(\delta\) we record a stronger statement at each sufficiently
	late good time. In the area formula the tangential derivative of
	\(e_\delta\) is supported where \(\delta^2\le\alpha\le\delta\).
	Consequently
	\[
	\int_\Sigma |\nabla F|\,d\sigma
	\le C_\delta\,
	\mu_t\{\alpha\ge\delta^2\}^{1/2}
	\left(\int_{M_t}(1+|A|^2)\,d\mu_t\right)^{1/2}.
	\]
	By \eqref{eq:weaktilt} and \eqref{eq:gb}, the right-hand side tends to
	zero along good times. The \(L^1\) Poincar\'e inequality and
	\eqref{eq:angle-moment-averages} give \(F\to m\) in \(L^1(\Sigma)\)
	along those times. Also, by the area formula the projection of
	\(\{\alpha\ge\delta^2\}\) has area \(o(1)\). On its complement every
	point of every fiber has weight one. There \(F\) is an integer and
	\(G=0\). Hence on a measurable subset of area \(|\Sigma|-o(1)\) there
	are precisely \(m\) points in the fiber, all selected by the cutoff,
	and every cutoff \(\xi_{a,b}\) equals one there.
	
	The chain rule and \eqref{eq:angle-time-flux} give
	\begin{equation}\label{eq:fluxxi}
		\partial_t\xi=\diver J_\xi+E_\xi,\qquad
		J_\xi=\xi_FJ_F+\xi_GJ_G,\qquad
		E_\xi=\sum_{W=F,G}\big(\xi_W R_W-
		\langle\nabla\xi_W,J_W\rangle\big).
	\end{equation}
	On each translated bounded time interval the norms
	\(\|J_\xi\|_2+\|E_\xi\|_1\) tend to zero for fixed \(\delta\).
	The identity and the norms are taken on \(Q_T\setminus E\). All the derivatives in the sums
	are supported where \(F\) is bounded. Formula \eqref{eq:angle-moment-gradients} bounds the
	spacetime \(L^2\) norms of \(\nabla F,\nabla G\) on this set.
	
	\subsection{Evolution of the separation between sheets}\label{sec:graph}
	We fix \(0<r_1<r_2<r_3<r_4<r_5<1/8\). On \(I=[T,T+\ell]\),
	with \(T\) a good time, let \(B\) be the cutoff in
	Lemma~\ref{lem:weak-capacity} with error \(\eta_T\downarrow0\).
	With \(\theta\) as in Section~\ref{sec:capacity}, choose
	\(\theta_{\rm out}\in C^\infty([0,1];[0,1])\) supported in
	\((1/3,1]\) and equal to one on \([5/12,1]\). We set
	\[
	D=D_{r_3}\cap\{B>1/2\},\qquad
	\xi=\theta(B)\xi_{r_1,r_2},\qquad
	\zeta=\theta_{\rm out}(B)\xi_{r_4,r_5}.
	\] Then \(\xi\) has compact support in \(D\), and \(\zeta=1\)
	on a relative neighborhood of its closure. The bounds
	\eqref{eq:angle-base-cutoff} and \eqref{eq:fluxxi} for the extended
	cutoffs have additional errors tending to zero by
	\eqref{eq:weak-capacity}. On \(D_{r_5}\) denote the lowest and highest of the \(m\) selected
	graphs by \(h^-\) and \(h^+\). The global ordering by signed height makes both functions well defined
	on \(D_{r_5}\). If \(m\ge2\),
	then \(w=h^+-h^->0\) on \(D_{r_5}\).
	
	We use the Levi-Civita connection of \(g=g_\Sigma\) for derivatives
	on the base. In Fermi coordinates the ambient metric is
	\(dz^2+g_z\). We set \(p=dh\), \(p_z^\sharp=g_z^{-1}p\), and
	\(\vartheta_z=(1+|p|_{g_z}^2)^{1/2}\), evaluated at \(z=h(x,t)\).
	The upward normal of the graph is
	\((\partial_z-p_z^\sharp)/\vartheta_z\). Its normal velocity is \(h_t/\vartheta_z\).
	Tracing the normal parts of the second derivatives of the graph in
	the induced metric \(g_h+dh\otimes dh\) therefore gives
	\begin{equation}\label{eq:graphop}
		h_t=\mathcal Q(h)=a^{ij}(x,h,dh)\nabla_{ij}h+b(x,h,dh),\qquad
		a=(g_h+dh\otimes dh)^{-1}.
	\end{equation}
	In particular \(|h_t|=\vartheta_h|H|\) on the branch. The function \(b\)
	is smooth and \(b(x,0,0)=0\), since the zero graph is minimal.
	The normal first variation of the mean curvature vector gives
	\(D\mathcal Q(0)=L\). Equivalently,
	\[
	a(x,0,0)=g^{-1},\qquad b_p(x,0,0)=0,\qquad b_z(x,0,0)=V .
	\]
	Indeed, with \(S_{ij}=\langle\nabla^M_{\partial_i}\partial_z,
	\partial_j\rangle=\tfrac12\partial_z(g_z)_{ij}\), the scalar normal
	component of the slice mean curvature vector is \(-\operatorname{tr} S\).
	The normal Riccati equation gives
	\(\partial_z(-\operatorname{tr} S)|_0=|A_\Sigma|^2+
	\operatorname{Ric}_M(n_0,n_0)\). If \(\Gamma(z)\) denotes the Christoffel symbols of \(g_z\), the
	remaining terms in local coordinates are
	\[
	b(x,z,p)=a^{ij}
	\left((\Gamma(0)^k_{ij}-\Gamma(z)^k_{ij})p_k-S_{ij}
	-p_k(p_i S_j{}^k+p_j S_i{}^k)\right).
	\]
	Here \(S\) and its raised index use \(g_z\). The formula follows by
	pairing \(\nabla^M_{\partial_i+p_i\partial_z}
	(\partial_j+p_j\partial_z)\) with \(\partial_z-p_z^\sharp\) and
	putting the covariant Hessian for \(g_0\) in the principal term.
	
	Let \(I\) be a translated interval of any fixed length. All spacetime norms on the base use \(d\sigma\,dt\). On either selected
	graph \(|dh|\le C\delta\) and \(\|h\|_\infty=o(1)\) as the interval
	moves to infinity. Thus, with \(H_h\) denoting the mean curvature of
	that branch, \eqref{eq:graphop} gives
	\begin{equation}\label{eq:traceerror}
		|\Delta h|\le C\big(|H_h|+\|h\|_\infty+\delta\big)
		+C\big(\|h\|_\infty+\delta^2\big)|\nabla^2 h|.
	\end{equation}
	For each fixed time, integration by parts on the support of \(\zeta\)
	gives the weighted Hessian estimate
	\begin{equation}\label{eq:hess}
		\int_\Sigma \zeta^2|\nabla^2h|^2
		\le C\int_\Sigma\zeta^2|\Delta h|^2
		+C\int_\Sigma(\zeta^2+|\nabla\zeta|^2)|\nabla h|^2 .
	\end{equation}
	Indeed the integrated Bochner formula is
	\begin{align*}
		\int\zeta^2|\nabla^2 h|^2
		&=\int\zeta^2\big((\Delta h)^2-\Ric_\Sigma(\nabla h,\nabla h)\big)\\
		&\quad+2\int\zeta\{\Delta h\,\langle\nabla\zeta,\nabla h\rangle
		-\nabla^2 h(\nabla\zeta,\nabla h)\}.
	\end{align*}
	The terms in the last line are bounded by
	\(\tfrac12\int\zeta^2|\nabla^2 h|^2+
	C\int\zeta^2|\Delta h|^2+C\int|\nabla\zeta|^2|\nabla h|^2\).
	All integrations take place on the support of the outer cutoff
	inside \(D_{r_5}\). For \(I=[T,T+\ell]\) let
	\(X_h=\iint\zeta^2|\nabla^2h|^2\).
	Substitution of \eqref{eq:traceerror} in \eqref{eq:hess} gives
	\[
	X_h\le C_\ell\left(
	\int_I e(t)\,dt+d_T^2+\delta^2+
	\delta^2\iint|\nabla\zeta|^2\right)
	+C_\ell(d_T+\delta^2)^2 X_h .
	\]
	For each sufficiently small \(\delta\), \eqref{eq:height} gives
	\(C_\ell(d_T+\delta^2)^2\le1/2\) for all sufficiently large \(T\).
	Since \(\zeta=1\) on \(D\), we can absorb this term on the left.
	We then apply \eqref{eq:angle-base-cutoff}, \eqref{eq:weak-capacity},
	and \eqref{eq:tail} to obtain
	\begin{equation}\label{eq:hesssmall}
		\lim_{\delta\downarrow0}\limsup_{\inf I\to\infty}
		\int_{D\cap(\Sigma\times I)}
		(|\nabla^2h^-|^2+|\nabla^2h^+|^2)\,d\sigma\,dt=0 .
	\end{equation}
	
	For \(h_\tau=h^-+\tau w\), the two graph equations give
	\[
	w_t=\mathcal Q(h^+)-\mathcal Q(h^-)
	=\int_0^1 D\mathcal Q(h_\tau)[w]\,d\tau .
	\]
	The second-order coefficient of \(D\mathcal Q(h_\tau)\) is
	\(a(x,h_\tau,dh_\tau)\). Its
	first-order coefficient is \(a_p^{ij}\nabla_{ij}h_\tau+b_p\),
	and its zeroth-order coefficient is
	\(a_z^{ij}\nabla_{ij}h_\tau+b_z\), with all smooth coefficients
	evaluated along \(h_\tau\). We denote the averages of these coefficients
	by \(\bar a,\bar b,\bar c\), respectively. Subtracting
	\(\diver\bar a\) from \(\bar b\) puts the equation in divergence
	form and gives
	\begin{equation}\label{eq:sep}
		w_t=\diver(\bar a\,dw)+\langle\beta,\nabla w\rangle+\bar c w.
	\end{equation}
	Here \((\diver\bar a)^k=\nabla_i\bar a^{ik}\). The covariant base
	derivative of \(a(x,0,0)=g^{-1}\) vanishes. The chain rule therefore
	bounds \(\nabla\bar a\) on \(D\) by
	\(C(\|h^\pm\|_\infty+\delta+|\nabla^2h^-|+|\nabla^2h^+|)\),
	where \(\|h^\pm\|_\infty\) denotes the larger of the two norms.
	The same bound holds for \(\beta\) and \(\bar c-V\).
	Together with \eqref{eq:hesssmall}, this proves
	\begin{equation}\label{eq:coeff}
		\lim_{\delta\downarrow0}\limsup_{\inf I\to\infty}
		\big(\|\bar a-g^{-1}\|_\infty+\|\beta\|_2+\|\bar c-V\|_2\big)=0
		\quad\text{on }D\cap(\Sigma\times I).
	\end{equation}
	
	Suppose \(m\ge2\). For fixed \(\ell\) and each good time \(T\), take
	\(I=[T,T+\ell]\). Let \(\mathcal E(T,\delta)\) denote the sum of the
	three coefficient errors in \eqref{eq:coeff},
	\(\|1-\xi\|_1+\|\nabla\xi\|_2+\|J_\xi\|_2+\|E_\xi\|_1\),
	and the area of initial fibers on which either the true extreme
	points are not selected or \(\xi\ne1\). We have shown
	\[
	\lim_{\delta\downarrow0}\limsup_{T\to\infty,\ T\ {\rm good}}
	\mathcal E(T,\delta)=0 .
	\]
	We choose \(\delta_k\downarrow0\) and \(T_k\uparrow\infty\) so that
	\(\mathcal E(T,\delta_k)<2^{-k}\) for every good \(T\ge T_k\).
	Given good times \(t_j\to\infty\), let \(k(j)=\max\{k:T_k\le t_j\}\).
	Then \(k(j)\to\infty\), and after translation by \(t_j\) the total
	error on \(\Sigma\times[0,\ell]\) is at most \(2^{-k(j)}\).
	
	Li and Wang use the normalized height difference between the top and
	bottom sheets of a rescaled flow in \(\mathbb R^3\) to study multiplicity
	\cite[Section~4.3]{LWext}. They develop this method further for flows
	with type-\(I\) mean curvature in \cite{LW}. Here we compare the separation between the extreme sheets over
	\(\Sigma\) with the heat flow generated by \(L=\Delta_\Sigma+V\).
	We write \(S=|\Sigma|\) and use the normal \(n_0\) fixed above. For a base point \(x\in\Sigma\), let
	\(W(x,t)\) be the difference between the largest and smallest signed
	heights of points of \(M_t\) on the normal fiber over \(x\). We set \(W=0\)
	if the fiber contains at most one point. The fiber is compact, and its
	extreme heights are measurable functions of \(x\). In fact, for each
	\(s>0\), the set \(\{W(\cdot,t)\ge s\}\) is the projection of the
	compact set of pairs on the same fiber whose heights differ by at least
	\(s\). The same argument on a closed time interval proves spacetime
	measurability using the closed track there.
	
	We denote by \(\mathcal T\) the set of sufficiently late globally regular times at which
	\(\int_{M_t}|H|^2\,d\mu_t\le 1\). Area dissipation gives
	\[
	|[T,\infty)\setminus\mathcal T|
	\le \int_T^\infty\int_{M_t}|H|^2\,d\mu_t\,dt\longrightarrow0.
	\]
	At times \(t\in\mathcal T\), define the upper median
	\[
	b(t)=\sup\{b\ge0:
	|\{x\in\Sigma:W(x,t)\ge b\}|\ge S/2\}.
	\]
	Here and below the measure of a subset of \(\Sigma\) is taken with
	respect to \(d\sigma\). If \(m\ge2\), the sheet-count estimate at good
	times gives \(W>0\) outside a set of area \(o(1)\), so \(b(t)>0\)
	for all sufficiently late \(t\in\mathcal T\). For each sufficiently large \(T_j\), the number
	\(b_j^*=\sup\{b(t):t\in\mathcal T,\ t\ge T_j\}\) is positive and
	finite by the uniform height bound in the tube. Given \(T_j\to\infty\),
	we choose \(t_j\in\mathcal T\), \(t_j\ge T_j\), with
	\(A_j=b(t_j)>b_j^*/2\). In particular,
	\[
	0<A_j,\qquad
	\sup_{\substack{t\in\mathcal T\\ t\ge t_j}} b(t)<2A_j.
	\]
	Continuity from above of measure gives
	\begin{equation}\label{eq:cs-median}
		|\{W(\cdot,t_j)\ge A_j\}|\ge S/2,\qquad
		|\{W(\cdot,t)>2A_j\}|\le S/2
		\quad(t\ge t_j,\ t\in\mathcal T).
	\end{equation}
	
	\begin{lemma}[Comparison on the graphical region]\label{lem:cs-heat}
		Let \(Q=\Sigma\times[0,\ell]\), \(\ell<\infty\), and let
		\(D_j\subset Q\) be relatively open. Suppose \(w_j>0\) is smooth on \(D_j\)
		and satisfies
		\[
		(w_j)_s=\diver(a_j\nabla w_j)+\beta_j\cdot\nabla w_j+c_j w_j,
		\qquad \lambda I\le a_j=a_j^*\le\lambda^{-1} I
		\]
		with smooth coefficients, identifying the principal tensor
		with an endomorphism via \(g_\Sigma\). Suppose \(0\le\xi_j\le1\) is smooth, with relative support
		compactly contained in \(D_j\), and
		\[
		(\xi_j)_s=\diver J_j+E_j,\qquad
		\begin{aligned}
			&\|a_j-I\|_\infty+\|\beta_j\|_2+\|c_j-V\|_2\\
			&\qquad+\|\nabla\xi_j\|_2+\|J_j\|_2+\|E_j\|_1
			=:\varepsilon_j\longrightarrow0 .
		\end{aligned}
		\]
		Coefficient norms are on \(D_j\), all other norms on \(Q\).
		The identity for \(\xi_j\) is in distributions. Here and below
		\(I\) denotes the identity on tangent vectors in this lemma.
		For \(A_j>0\) set
		\[
		r_j=w_j/A_j,\quad B(s)=e^{C_0s},\quad C_0=1+\|V\|_\infty,\quad
		U_j=\xi_j^2\,\frac{B(s)r_j}{B(s)+r_j}
		\]
		with zero extension. If \(p_j(s)=e^{sL}U_j(0)\), then
		\begin{equation}\label{eq:weak-comparison}
			0\le U_j\le w_j/A_j\ \text{on }D_j,\qquad
			\int_Q(p_j-U_j)_+\le C_\ell\varepsilon_j
		\end{equation}
		for all sufficiently large \(j\).
	\end{lemma}
	
	\begin{proof}
		We omit the index \(j\) and set \(u=\Psi(s,r)=Br/(B+r)\). Then
		\[
		\Psi_r=\frac{B^2}{(B+r)^2},\qquad
		-\frac{\Psi_{rr}}{\Psi_r^2}=\frac{2(B+r)}{B^2},\qquad
		\Psi_s=C_0(\Psi-r\Psi_r),\qquad 0\le r\Psi_r\le \Psi\le B .
		\]
		With \(\widehat c=\min(c,C_0)\) and \(\gamma=2\lambda/B(\ell)\),
		the equation for \(r\) and the chain rule give
		\begin{align*}
			u_s-\diver(a\nabla u)-\beta\cdot\nabla u
			&= cr\Psi_r+C_0(\Psi-r\Psi_r)
			-\Psi_{rr}\langle a\nabla r,\nabla r\rangle\\
			&\ge\widehat c\,u+\gamma|\nabla u|^2,\qquad
			|\widehat c-V|\le |c-V|.
		\end{align*}
		We multiply the inequality by \(\xi^2\) and extend the products by zero. Since
		\(\spt\xi\Subset D\) relative to \(Q\), no boundary trace of \(u\)
		on the moving boundary is needed. In distributions on \(Q^\circ\),
		\begin{equation}\label{eq:adjoint-error}
			(\partial_s-L)U\ge\diver Z+R+\gamma\xi^2|\nabla u|^2,
		\end{equation}
		where
		\[
		\begin{aligned}
			Z&=\xi^2(a-I)\nabla u-2\xi u\nabla\xi+2\xi uJ,\\
			R&=\xi^2\{\beta\cdot\nabla u+(\widehat c-V)u\}
			-2\xi\langle a\nabla u,\nabla\xi\rangle\\
			&\qquad +2\xi u E-2\langle J,u\nabla\xi+\xi\nabla u\rangle .
		\end{aligned}
		\]
		In particular the derivative of the cutoff in time enters through
		\(2\xi u\diver J=\diver(2\xi uJ)-2J\cdot\nabla(\xi u)\).
		With \(X=\|\xi\nabla u\|_2\) we have
		\[
		\|Z\|_2+\|R\|_1
		\le C_\ell\big(\varepsilon_j(1+X)+\varepsilon_j^2\big).
		\]
		For tests reaching the time endpoints, we first insert smooth
		time cutoffs supported in \((0,\ell)\), bounded between zero and
		one and converging to one at every interior time. For fixed \(j\),
		\(U\) is smooth up to the endpoints. Keeping the time derivative on
		\(U\), we can pass to the limit by dominated convergence since
		\(Z\in L^2\) and \(R\in L^1\), and then integrate by parts in time.
		We integrate \eqref{eq:adjoint-error} over \(Q\). Since \(\Sigma\)
		is closed, the divergence terms integrate to zero, and hence
		\[
		\gamma X^2\le\int_\Sigma[U(\ell)-U(0)]\,d\sigma
		-\int_Q VU+\|R\|_1
		\le C_\ell(1+\varepsilon_j X).
		\]
		Hence \(X\le C_\ell\), \(\|Z\|_2+\|R\|_1\le C_\ell\varepsilon_j\).
		
		For smooth \(0\le f\le1\) solve
		\[
		-\varphi_s-L\varphi=f,\qquad \varphi(\ell)=0.
		\]
		The maximum principle and the energy identity give
		\[
		0\le\varphi\le\ell e^{\ell\|V\|_\infty},\qquad
		\tfrac12\|\varphi(0)\|_2^2+\|\nabla\varphi\|_{L^2(Q)}^2
		=\int_Q(f\varphi+V\varphi^2)\le C_\ell .
		\]
		Since \(p(0)=U(0)\), integration against \(\varphi\) yields
		\[
		\int_Q(p-U)f
		\le\int_Q\langle Z,\nabla\varphi\rangle-\int_Q R\varphi
		\le C_\ell\varepsilon_j .
		\]
		We take the supremum over smooth \(0\le f\le1\) to obtain
		\eqref{eq:weak-comparison}.
	\end{proof}
	
	\begin{proof}[Completion of the multiplicity assertion in Proposition~\ref{thm:main}]
		Suppose \(m\ge2\). Let \(L\phi=\kappa\phi\), \(\kappa>0\),
		\(0<\phi\le1=\max\phi\), and let \(k=\min_{x,y}K_L(1,x,y)>0\)
		for the heat kernel of \(L\). We choose \(s_*>1\) so that
		\[
		\tfrac18 k S\,e^{\kappa(s_*-1)}\min\phi>3,\qquad
		\ell=s_*+1.
		\]
		For this \(\ell\), the diagonal choice following \eqref{eq:coeff}
		applies to the sequence \(t_j\) in \eqref{eq:cs-median}. The selected separation satisfies
		\(w_j(x,s)\le W(x,t_j+s)\). At \(s=0\), the projection estimate
		on good slices and the initial value of the singular cutoff give
		\[
		|G_j|=S-o(1),\quad
		G_j=\{x:\xi_j(x,0)=1,\ w_j(x,0)=W(x,t_j)\}.
		\]
		On \(G_j\cap\{W(\cdot,t_j)\ge A_j\}\) the truncation in
		Lemma~\ref{lem:cs-heat} satisfies \(U_j(0)\ge1/2\). Thus
		\[
		\int_\Sigma U_j(0)\,d\sigma\ge S/4-o(1)\ge S/8,
		\quad p_j(1)\ge kS/8,\quad
		p_j(s)\ge\tfrac18 kS\,e^{\kappa(s-1)}\phi\quad(s\ge1).
		\]
		Here the last inequality follows by comparison with the solution
		\(\tfrac18 kS e^{\kappa(s-1)}\phi\), since \(\phi\le1\).
		For \(I_*=[s_*,s_*+1]\), let
		\(B_j=\{(x,s)\in\Sigma\times I_*: U_j(x,s)\le2\}\).
		On \(B_j\), \(p_j-U_j>1\). At every good time
		\(t_j+s\), \eqref{eq:cs-median} and \(A_jU_j\le W\) imply
		\(|B_j(s)|\ge S/2\) for \(s\in I_*\). Hence
		\[
		\frac S2\left(1-|[t_j,\infty)\setminus\mathcal T|\right)
		\le |B_j|
		\le\int_Q(p_j-U_j)_+\le C_\ell\varepsilon_j\longrightarrow0 .
		\]
		Since the left-hand side tends to \(S/2>0\), we conclude that \(m=1\).
	\end{proof}
	
	\begin{proof}[Smooth convergence in Proposition~\ref{thm:main}]
		For any \(T_j\to\infty\), the restricted measures translated by
		\(T_j\) converge at each \(s\in[-2,2]\) to \(d\mu_\Sigma\).
		The unit-density criterion after \eqref{eq:density-gap} applies
		to this stationary smooth flow. At \(s=0\), a finite cover by
		smaller graphical neighborhoods shows that every normal fiber
		over \(\Sigma\) meets the restricted slice for all large \(j\).
		If two distinct points projected to the same \(x_j\in\Sigma\),
		we could pass to a subsequence with \(x_j\to x\). By
		\eqref{eq:height}, both points would converge to \(x\), contradicting
		single-sheeted graphical convergence in a fixed neighborhood of
		\(x\). The local heights therefore define one normal graph, and the
		finite cover gives convergence to zero in every \(C^k\) norm.
		The sequence \(T_j\to\infty\) was arbitrary.
	\end{proof}
	
	\begin{remark}
		The choice of \(s_*\) uses \(\lambda_1(-L)<0\).
		For the multiplicity-two example of Chen and Sun
		\cite[Theorem~1.1]{CS} in the product \(S^2\times[-1,1]\), the
		limiting sphere \(P=S^2\times\{0\}\) satisfies
		\[
		A_P=0,\qquad \Ric(\partial_z,\partial_z)=0,\qquad
		L_P=\Delta_P,\qquad \lambda_1(-L_P)=0 .
		\]
		Since \(e^{sL_P}1=1\), the first eigenfunction gives no growth.
		Moreover, every parallel slice \(S^2\times\{z\}\) is minimal.
		Lemma~\ref{lem:escape} concerns isolated spheres with expanding
		collars. Even in that setting its conclusion allows \(m_P>1\).
	\end{remark}
	
	\section{Restarts, barriers and escape from expanding collars}\label{sec:restart}
	In this section, we prove continuity at regular times and estimate the area
	lost by a flow that leaves a small collar of a degenerate minimal sphere.
	
	\begin{lemma}[Continuity at a regular time]\label{lem:regular-time}
		Let \(\Gamma_j\to\Gamma\) smoothly as oriented embedded spheres.
		At each positive regular time \(T\) of the flow from \(\Gamma\),
		\(\mu^j_T\rightharpoonup\mu_T\). If \(M_T\ne\varnothing\), the
		slices \(M^j_T\) converge smoothly with one sheet to \(M_T\).
		If \(M_T=\varnothing\), then \(M^j_T=\varnothing\) for all large \(j\).
	\end{lemma}
	
	\begin{proof}
		Let \(u_j\) and \(u\) be the level set solutions with initial data
		equal to the signed distance to \(\Gamma_j\) and \(\Gamma\),
		respectively, positive on the chosen side. We write
		\(\Omega_j(t)=\{u_j(\cdot,t)>0\}\) and
		\(\Omega(t)=\{u(\cdot,t)>0\}\). By smooth oriented convergence and
		the comparison principle,
		\begin{equation}\label{eq:compare-u}
			\sup_{s\ge0}\|u_j(s)-u(s)\|_\infty
			\le\|u_j(0)-u(0)\|_\infty\longrightarrow0 .
		\end{equation}
		If \(M_T=\varnothing\), compactness gives \(\min_M|u(\cdot,T)|>0\),
		so \eqref{eq:compare-u} implies \(M_T^j=\varnothing\) for large \(j\).
		
		\smallskip
		\noindent\emph{The phase at a regular point.}
		A sufficiently small regular spacetime patch has two connected
		open sides on which \(u\) is nonzero. Let \(q=1\) if their signs
		agree and \(q=0\) otherwise. The function \(q\) is locally constant on the regular track and
		vanishes at \(t=0\). By \eqref{eq:transport-q}
		with \(\psi=1\),
		\[
		0\le\int q_T\,d\mu_T=-\int_0^T\!\int q|\mathbf H|^2\,d\mu_t\,dt\le0 .
		\]
		Since \(q\) is locally constant and every regular neighborhood has
		positive slice area, \(q=0\) on the regular track. At every globally
		regular time the interface is therefore the smooth boundary of the
		positive phase, and
		\begin{equation}\label{eq:perim}
			|D\mathbf1_{\Omega(t)}|=\mu_t .
		\end{equation}
		
		\smallskip
		\noindent\emph{Lower bounds at a common regular time.}
		Let \(\mathcal R\) be the set of times regular for the reference
		flow and all the approximating flows. Its complement has Lebesgue measure zero.
		For \(s\in\mathcal R\), \eqref{eq:compare-u} and
		\(\vol(M_s)=0\) imply
		\[
		\mathbf1_{\Omega_j(s)}\longrightarrow\mathbf1_{\Omega(s)}
		\ \text{in }L^1,\qquad
		M^j_s\subset N_\delta(M_s)\quad(j\gg_\delta1).
		\]
		Lower semicontinuity of perimeter, tested against nonnegative
		continuous functions, gives
		\begin{equation}\label{eq:mass-liminf}
			\mu_s\le\nu\quad\text{for every weak cluster measure }
			\nu\text{ of }\mu^j_s .
		\end{equation}
		To prove \(e(s)\le\liminf_j e_j(s)\), it suffices to consider
		\(M_s\ne\varnothing\) and a subsequence on which \(e_j(s)\) tends
		to a finite lower limit. The uniform area bound gives a further
		subsequence with \(\mu^j_s\rightharpoonup\nu\), and
		\(\spt\nu\subset M_s\). Let \(z\) be signed distance in the disjoint
		tubes of the reference components. Integration on the closed
		approximating slices as in \eqref{eq:weaktilt} gives
		\[
		\int_{M^j_s}|\nabla_{M^j_s} z|^2
		\le C_s\sup_{M^j_s}|z|\,\big(\mu^j_s(M)
		+\sqrt{\mu^j_s(M)e_j(s)}\big)\longrightarrow0 .
		\]
		If \(P_j\) is the orthogonal projection onto \(TM^j_s\) and
		\(P_z=I-\nabla z\otimes\nabla z\), then
		\(|P_j-P_z|^2=2|\nabla_{M^j_s}z|^2\).
		We choose a smooth vector field \(X\) agreeing with \(\mathbf H_s\)
		on \(M_s\). The inequality \(2\langle X,\mathbf H_j\rangle-|X|^2\le|\mathbf H_j|^2\),
		the first variation formula, and the convergence of the tangent
		projections give
		\begin{align*}
			\liminf_j e_j(s)
			&\ge\lim_j\int(-2\diver_{M^j_s}X-|X|^2)\,d\mu^j_s\\
			&=\int_{M_s}(-2\diver_{M_s}X-|X|^2)\,d\nu
			=\int_{M_s}|\mathbf H_s|^2\,d\nu\ge e(s).
		\end{align*}
		Here \(\diver_{M_s}X=-\langle X,\mathbf H_s\rangle\)
		pointwise since \(X\) is normal along \(M_s\).
		
		\smallskip
		\noindent\emph{Upper bound and smooth convergence.}
		For \(t\in\mathcal R\), Fatou's lemma and \eqref{eq:flow-identity}
		give
		\[
		\limsup_j\mu^j_t(M)
		\le |\Gamma|-\int_0^t\liminf_j e_j(s)\,ds
		\le |\Gamma|-\int_0^t e(s)\,ds=\mu_t(M).
		\]
		Together with \eqref{eq:mass-liminf} this gives
		\(\mu^j_t\rightharpoonup\mu_t\) for \(t\in\mathcal R\).
		For any regular \(T>0\) with \(M_T\ne\varnothing\), the local
		regularity result following \eqref{eq:density-gap} applies at
		each point of \(M_T\), since \(\mathcal R\) has full measure in
		a regular time interval about \(T\). A finite cover gives smooth
		convergence with multiplicity one near \(M_T\). Outside this
		neighborhood, \(|u(\cdot,T)|\) has a positive minimum, so
		\eqref{eq:compare-u} excludes additional components of \(M_T^j\).
	\end{proof}
	
	Henceforth we assume that \(M\) contains only finitely many embedded
	minimal spheres. For a flow starting from a sphere \(F\),
	let \(m_P(F)\) be the coefficient of \(d\mu_P\) in its limiting
	area measure, with zero coefficients after extinction. For a finite
	disjoint union \(F=\bigsqcup_i C_i\), \eqref{eq:finite-restart} and
	Lemma~\ref{lem:weightlimit} give
	\[
	\mu_\infty^F=\sum_i\mu_\infty^{C_i}
	=\sum_P\left(\sum_i m_P(C_i)\right)d\mu_P .
	\]
	These coefficients are unique. Indeed, for distinct minimal spheres
	\(P,Q\), the set \(P\cap Q\) is closed with empty interior in \(P\)
	by unique continuation for the minimal surface equation. Since the
	list is finite, each \(P\) contains an open disk disjoint from the other spheres.
	A test function supported near a point of this disk determines the
	coefficient of \(d\mu_P\). In particular, if
	\(M_T=\bigsqcup_i C_i\) at a regular time of the original flow, then
	\begin{equation}\label{eq:add}
		m_P(M_0)=m_P(M_T)=\sum_i m_P(C_i),\qquad
		\sum_P m_P(C_i)|P|\le |C_i|.
	\end{equation}
	We abbreviate \(m_P(M_0)\) to \(m_P\) when the flow is understood.
	For any union \(F\) of whole components and any open set \(V\),
	\begin{equation}\label{eq:exclude}
		\mathcal F_s(F)\cap V=\varnothing\ \ (\forall s\ge0),\quad
		|Q\cap V|>0\quad\Longrightarrow\quad m_Q(F)=0 .
	\end{equation}
	Indeed, for \(0\le\psi\in C_c(V)\) with \(\int_Q\psi>0\),
	we have \(0=\mu_\infty^F(\psi)\ge m_Q(F)\int_Q\psi\).
	
	\subsection{Barriers and two-sided expanding collars}\label{subsec:collars}
	A compact smooth region \(K\) with strictly outward mean curvature
	vector on its boundary satisfies \(K\subset\mathcal F_t(K)\) for
	every \(t\ge0\), where \(\mathcal F_t\) is the level set evolution of
	closed sets. Smooth short-time evolution gives \(K\subset\mathcal F_h(K)\) for
	\(0<h<h_0\). Given \(t>0\), we choose an integer \(N>t/h_0\)
	and put \(h=t/N\). By order preservation and the semigroup property,
	\[
	K\subset\mathcal F_h(K)\subset\cdots\subset\mathcal F_{Nh}(K).
	\]
	If \(\Ric\ge\kappa g\), quantitative avoidance gives
	\(\dist_g(M_{T+t},K)\ge e^{\kappa t}\dist_g(M_T,K)\)
	for disjoint initial sets, since \(K\subset\mathcal F_t(K)\).
	In particular,
	\begin{equation}\label{eq:barrier}
		M_T\cap K=\varnothing\quad\Longrightarrow\quad
		M_{T+t}\cap K=\varnothing\quad(t\ge0).
	\end{equation}
	Here we use avoidance for compact weak set flows
	\cite{HW,Ilm}. If \(K\) is connected, continuity of the level
	function on \(K\times[T,\infty)\) then fixes its sign there.
	
	We orient each sphere by its positive side \(\Omega(0)\). Unless a
	defining function has already been specified, we take signed distance,
	positive on \(\Omega(0)\), as initial data and write
	\(\Omega(t)=\{u(\cdot,t)>0\}\). Any two continuous defining
	functions with identical oriented sides give the same strict phases
	at all later times. Indeed their positive and negative parts have
	the same respective zero sets initially, and relabeling gives the
	same two closed-set evolutions. For a closed ball \(D\) disjoint
	from all the minimal spheres, confinement gives an eventual sign
	\(\sigma_D\in\{-1,1\}\) on \(D\). Reversal of side reverses the
	sign. For an interval of length \(\tau\) starting at a regular
	time \(T\), one has
	\begin{equation}\label{eq:phasechange}
		\vol\big(\Omega(T+\tau)\mathbin\triangle\Omega(T)\big)
		\le \int_T^{T+\tau}\!\int |{\bf H}|\,d\mu_t\,dt
		\le \sqrt{\tau \mu_T(M)(\mu_T(M)-\mu_{T+\tau}(M))}.
	\end{equation}
	Let \(I=[T,T+\tau]\) and let \(\pi_M\) be the spatial projection.
	At each point of the symmetric difference the level function vanishes
	at some time in \(I\). Hence
	\[
	\Omega(T+\tau)\triangle\Omega(T)
	\subset\pi_M(\mathcal Z\cap(M\times I))
	\cup\pi_M(\mathcal M_{\rm reg}\cap(M\times I)).
	\]
	The first image has zero volume since
	\(\mathcal H^2_{\mathrm p}(\mathcal Z)=0\) and \(\pi_M\) is Lipschitz
	for the parabolic distance. On a regular patch
	\((y,s)\mapsto(X(y,s),s)\),
	\[
	\big|\det_g(X_1,X_2,\partial_sX)\big|
	=|\HH|\sqrt{\det(\langle X_i,X_j\rangle)_{i,j=1,2}} .
	\]
	The area formula on a countable disjoint measurable partition of
	the regular track gives the first inequality in \eqref{eq:phasechange}.
	The second follows from Cauchy--Schwarz and \eqref{eq:flow-identity}.
	The same argument applies at \(T=0\).
	
	An embedded two-sphere in the oriented three-manifold \(M\) is two-sided.
	Fix a closed embedded minimal sphere \(P\subset M\), a unit normal
	\(\nu\), and a tubular parametrization
	\(\Psi(x,r)=\exp_x(r\nu(x))\). In these coordinates the metric is
	\(dr^2+g_r\). For a small function \(v\) on \(P\), let \(H(v)\) be
	the component of the mean curvature vector of the graph \(r=v(x)\)
	in the direction of the unit normal with positive \(r\)-component,
	pulled back to \(P\). By \eqref{eq:graphop},
	\[
	H(v)=\frac{\mathcal Q(v)}{(1+|dv|_{g_v}^2)^{1/2}},\qquad
	H(0)=0,\qquad DH(0)w=L_Pw,
	\quad L_P=\Delta_P+|A_P|^2+\Ric(\nu,\nu).
	\]
	In particular, \(H\) is a smooth map from a neighborhood of \(0\)
	in \(C^{2,\alpha}(P)\) to \(C^{0,\alpha}(P)\), for \(0<\alpha<1\).
	
	The first eigenvalue of \(-L_P\) is given by
	\[
	\lambda_1=\inf_{0\ne w\in H^1(P)}
	\frac{\int_P\bigl(|\nabla w|^2-(|A_P|^2+\Ric(\nu,\nu))w^2\bigr)}
	{\int_Pw^2}.
	\]
	Compactness of \(H^1(P)\hookrightarrow L^2(P)\) gives a minimizer.
	Taking its absolute value and applying elliptic regularity and the
	strong maximum principle gives a smooth eigenfunction
	\(\phi>0\), normalized by \(\int_P\phi^2=1\). Testing
	\(-L_P\phi=\lambda_1\phi\) against \(w^2/\phi\) gives
	\[
	\int_P w(-L_P-\lambda_1)w
	=\int_P\phi^2|\nabla(w/\phi)|^2 .
	\]
	Thus the first eigenspace is spanned by \(\phi\), since \(P\) is
	connected. If \(\lambda_1\ne0\), take \(v_s=s\phi\). Taylor's
	formula gives \(H(v_s)=-s\lambda_1\phi+O(s^2)\) uniformly on \(P\).
	Since \(\min_P\phi>0\), the mean curvature vectors point towards
	\(P\) on both sides when \(\lambda_1>0\), and away from \(P\) on
	both sides when \(\lambda_1<0\).
	
	Suppose now that \(\lambda_1=0\). Consider the map
	\[
	(v,d)\longmapsto
	\left(H(v)-d,\int_Pv\phi\right)
	\quad\text{from } C^{2,\alpha}(P)\times\mathbb R
	\text{ to } C^{0,\alpha}(P)\times\mathbb R .
	\]
	Its differential at \((0,0)\) sends \((w,e)\) to
	\((L_Pw-e,\int_Pw\phi)\). Given \((f,c)\) in the target, set
	\[
	e=-\frac{\int_P f\phi}{\int_P\phi},\qquad
	w=w_0+c\phi,\qquad L_Pw_0=f+e,\qquad \int_Pw_0\phi=0.
	\]
	The right-hand side \(f+e\) is orthogonal to \(\phi\). Since
	\(L_P\) is self-adjoint with kernel \(\mathbb R\phi\), the Fredholm
	alternative gives a unique \(w_0\), and the Schauder estimate on
	\(\phi^\perp\) gives a bounded inverse. The implicit function theorem
	therefore gives a smooth curve \((v_s,b(s))\) through \((0,0)\)
	satisfying
	\[
	H(v_s)=b(s),\qquad \int_Pv_s\phi=s .
	\]
	Elliptic regularity for the graph equation and its derivatives in
	\(s\) gives smoothness in \((x,s)\). Differentiation at \(s=0\)
	yields
	\[
	L_Pv'_0=b'(0),\qquad \int_Pv'_0\phi=1,\qquad
	b'(0)\int_P\phi=\int_Pv'_0L_P\phi=0.
	\]
	Consequently \(b'(0)=0\) and \(v'_0=\phi\).
	
	For both constructions, after decreasing \(h_0>0\) we have
	\(\partial_s v_s\ge\tfrac12\min_P\phi>0\) for \(|s|\le h_0\).
	For each \(x\), the heights \(v_s(x)\) are strictly increasing.
	It follows in tubular coordinates that \(X(x,s)=\Psi(x,v_s(x))\)
	is a diffeomorphism onto a collar of \(P\). Write \(P_s=X(P,s)\),
	\(z(X(x,s))=s\), and \(U_h(P)=\{|z|<h\}\) in this collar.
	If \(\lambda_1=0\) and \(b(s_j)=0\) for a sequence of distinct
	nonzero \(s_j\to0\), then the \(P_{s_j}\) are distinct embedded
	minimal spheres. By the finiteness assumption we can therefore
	choose \(h_0\) so that \(b(s)\ne0\) for \(0<|s|\le h_0\).
	Its sign is constant on each of \((-h_0,0)\) and \((0,h_0)\).
	Since \(\partial_r z=1/\partial_s v_s>0\) along each graph,
	\(n_s=\nabla z/|\nabla z|\) is its chosen normal. Set
	\(H_s=\langle\HH_{P_s},n_s\rangle\).
	The side is contracting, denoted \(C\), if \(sH_s<0\), and expanding,
	denoted \(E\), if \(sH_s>0\).
	
	For a sphere of type \(EE\) with \(\lambda_1=0\) we have
	\(H_s=b(s)\), \(b(0)=b'(0)=0\), and \(s b(s)>0\) for \(s\ne0\).
	Taylor's formula gives \(\lim_{s\to0}b(s)/s^2=b''(0)/2\).
	The ratio is positive on one side and negative on the other, so
	\(b''(0)=0\) and
	\begin{equation}\label{eq:cubic}
		|b(s)|\le \tfrac16\sup_{|r|\le |s|}|b^{(3)}(r)|\,|s|^3 .
	\end{equation}
	
	For every sphere of type \(EE\), differentiating \(z(X(x,s))=s\)
	gives \(\langle\partial_s X,n_s\rangle=|\nabla z|^{-1}\).
	The first variation on the closed leaf \(P_s\) therefore gives
	\begin{equation}\label{eq:collar-leaf-area}
		\begin{aligned}
			\frac{d}{ds}|P_s|&=-\int_{P_s}\frac{H_s}{|\nabla z|}\,d\mu_{P_s},\\
			|P|-|P_s|&=\int_0^s\!\int_{P_u}\frac{H_u}{|\nabla z|}\,d\mu_{P_u}\,du>0
			\qquad(0<|s|\le h_0).
		\end{aligned}
	\end{equation}
	For \(s<0\) both the sign of \(H_u\) and the direction of integration
	are reversed. If \(\lambda_1=0\), the leaf areas and the normal speeds
	are uniformly bounded on a smaller closed collar, so \eqref{eq:cubic}
	also gives \(0<|P|-|P_s|\le C|s|^4\) there for \(s\ne0\).
	At \(P_h\) and \(P_{-h}\) the outward unit normals of
	\(\overline U_h(P)\) are \(n_h\) and \(-n_{-h}\), respectively.
	Since \(hH_h>0\) and \((-h)H_{-h}>0\), the mean curvature vector
	points strictly out of the slab on both boundary components.
	Thus \eqref{eq:barrier} applies to \(\overline U_h(P)\).
	If a union \(F\) of components is initially disjoint from this slab
	and \(Q\cap P\ne\varnothing\), then \(Q\cap U_h(P)\) contains an
	open subset of \(Q\). Equation~\eqref{eq:exclude} with \(V=U_h(P)\)
	gives \(m_Q(F)=0\).
	
	\subsection{Escape from a degenerate expanding collar}\label{sec:escape}
	Throughout this subsection \(P\) is of type \(EE\) with
	\(\lambda_1(-L_P)=0\), \(A=|P|\), and the area bound is \(\Lambda\).
	The constants below may depend on \(\Lambda\), \(g\), and the collar. We use the leaf coordinate \(z\) constructed above.
	Let \(\beta=|\nabla^M z|>0\) and \(n=\nabla^M z/\beta\).
	
	\begin{lemma}\label{lem:tilt}
		Let \(F\subset\overline U_h(P)\) be a smooth finite disjoint union
		of embedded spheres, with \(|F|\le\Lambda\) and
		\(e=\int_F|{\bf H}|^2\le1\). For \(h\) sufficiently small,
		\begin{align}
			E:=\int_F|\nabla_F z|^2&\le C h(\sqrt e+h^3),\label{eq:weightedtilt}\\
			\dist(|F|,A\mathbb Z_{\ge0})&\le C(h+\sqrt E).\label{eq:quant}
		\end{align}
	\end{lemma}
	\begin{proof}
		Let \(\nu\) be a unit normal to \(F\), \(a=\langle \nu,n\rangle\),
		\(v=\nu-an\). Then \(\nabla_F z=\beta(|v|^2 n-av)\) and
		\(|\nabla_F z|=\beta |v|\).
		For \(v\perp n\), \(\nabla^2 z(n,v)=v(\beta)\).
		We compare the traces of \(\nabla^2z\) on \(TF\) and \(n^\perp\)
		to obtain
		\[
		\operatorname{tr}_{TF}\nabla^2z
		=-\beta b(z)-2a v(\beta)+O(|v|^2)
		=-\beta b(z)+2\langle\nabla_F\log\beta,\nabla_F z\rangle
		+O(|\nabla_F z|^2).
		\]
		Indeed, \(z|_{P_s}=s\) gives
		\(\operatorname{tr}_{TP_s}\nabla^2 z=-\beta b(s)\).
		Since \(\Delta_F z=\operatorname{tr}_{TF}\nabla^2z+
		\langle\mathbf H,\nabla^M z\rangle\), \eqref{eq:cubic} now gives
		\[
		\left|\diver_F(\beta^{-2}\nabla_F z)\right|
		\le C\big(|{\bf H}|+h^3+|\nabla_Fz|^2\big).
		\]
		With \(c_0=\inf\beta^{-2}>0\), we integrate by parts to obtain
		\[
		c_0E\le-\int_F z\diver_F(\beta^{-2}\nabla_F z)
		\le Ch(\sqrt{\Lambda e}+\Lambda h^3+E).
		\]
		For \(Ch<c_0/2\), we absorb \(ChE\) on the left to obtain
		\eqref{eq:weightedtilt}.
		
		Put \(Y=\beta^{-2}\nabla^M z\). Since \(Yz=1\), its integral curve
		through \(x\in P\) meets \(P_s\) at parameter \(s\). In these coordinates
		the projection is \(\pi(x,s)=x\). The coordinate field \(Y\) is
		orthogonal to \(P_s\) and has length \(\beta^{-1}\), so
		\(g=\beta^{-2}dz^2+g_z\). The restriction of \(d\pi\) to \(T_pF\)
		factors through orthogonal projection onto \(T_pP_{z(p)}\), whose
		absolute area Jacobian is \(|\langle\nu,n\rangle|=|a(p)|\).
		The remaining map identifies the leaf coordinates with those of \(P\);
		it changes the area element by the ratio of their metric densities.
		Consequently,
		\[
		J_\pi(p)=|a(p)|\sqrt{\frac{\det g_0}{\det g_{z(p)}}}
		=(1+O(h))|a(p)| .
		\]
		The error is uniform by smoothness on the closed collar.
		Let \(\chi(a)\) be smooth
		and even, zero on \(|a|\le1/2\) and one on \(|a|\ge3/4\), with
		values in \([0,1]\). Define \(N(x)=\sum_{p\in F\cap\pi^{-1}(x)}
		\chi(a(p))\), summing only nonzero terms. The inverse branches have
		bounded first derivative on the support. The cutoff vanishes near
		critical points of the projection, so \(N\) is smooth. We write \(B_F=\{|a|\le3/4\}\).
		Since \(|\nabla_Fa|\le C(1+|A_F|)\),
		\[
		\begin{aligned}
			|B_F|&\le CE,\qquad |1-\chi(a)J_\pi|\le C(h+|\nabla_Fz|^2),\\
			|\nabla N(x)|&\le C\sum_{\pi(p)=x,\ 1/2<|a(p)|<3/4}(1+|A_F(p)|).
		\end{aligned}
		\]
		The area formula and Gauss--Bonnet give
		\[
		\begin{split}
			\left|\int_P N\,d\mu_P-|F|\right|&\le C(h+E),\\
			\int_P|\nabla N|
			&\le C\int_{\{|a|\le3/4\}}(1+|A_F|)
			\le C\sqrt E,\qquad
			\int_F |A_F|^2\le e+C\Lambda .
		\end{split}
		\]
		In particular \(|\pi(B_F)|\le CE\). We set
		\(\overline N=A^{-1}\int_P N\). Since \(N\) is a nonnegative
		integer off \(\pi(B_F)\), the \(L^1\) Poincar\'e inequality gives
		\[
		\frac{A}{2}\dist(\overline N,\mathbb Z_{\ge0})
		\le\int_{P\setminus\pi(B_F)}|N-\overline N|
		\le C\int_P|\nabla N|\le C\sqrt E .
		\]
		Here \eqref{eq:weightedtilt} makes \(CE<A/2\) uniformly when
		\(e\le1\) and \(h\) is small. Together with
		\(\big||F|-A\overline N\big|\le C(h+E)\) this proves \eqref{eq:quant}.
	\end{proof}
	
	\begin{lemma}\label{lem:osc}
		Under the assumptions of Lemma~\ref{lem:tilt}, fix \(C_0<\infty\)
		and suppose \(e\le C_0 h^3\). For all sufficiently small \(h\), every connected
		component \(F_0\) satisfies \(\osc_{F_0} z<h/4\).
	\end{lemma}
	\begin{proof}
		By \eqref{eq:weightedtilt},
		\(\|\nabla_F z\|_2\le C h^{5/4}\).
		In the fixed isometric embedding of \(M\), the Michael--Simon
		inequality \cite{MiSi} gives
		\[
		\|u\|_2\le C\left(\|\nabla_F u\|_1+
		(\sqrt e+C_M|\spt u|^{1/2})\|u\|_2\right).
		\]
		We choose \(\delta>0\) and then \(h>0\) sufficiently small that
		\(C(\sqrt{C_0 h^3}+C_M\sqrt\delta)\le1/2\). For
		\(|\spt u|\le\delta\), we absorb the last term and apply the resulting
		inequality to \(|u|^k\), \(1\le k\le6\), to obtain
		\[
		\|u\|_{2k}^{k}\le Ck\|u\|_{2k-2}^{k-1}\|\nabla_F u\|_2
		\quad(k\ge2),\qquad
		\|u\|_2\le C\sqrt\Lambda\|\nabla_Fu\|_2 .
		\]
		In particular \(\|u\|_{12}\le C\|\nabla_F u\|_2\) on such supports.
		
		Suppose \(\osc_{F_0}z\ge h/4\). The image of \(F_0\) contains
		an interval of length \(h/4\). Subdivide it into \(N_0>\Lambda/\delta\)
		equal intervals. Some open interval \(I\) has
		\(|F_0\cap z^{-1}(I)|\le\delta\). Let \(J\) be its middle third.
		We set \(u=\eta(z)\) on \(F_0\) and \(u=0\) on the other components,
		where \(\eta\in C_c^\infty(I)\), \(\eta=1\) on \(J\) and
		\(|\eta'|\le C/h\). Then
		\(\|\nabla_F u\|_2\le Ch^{-1}\|\nabla_F z\|_2\le Ch^{1/4}\).
		For \(G=F_0\cap z^{-1}(J)\), this yields
		\begin{equation}\label{eq:smallband}
			|G|\le\|u\|_{12}^{12}\le C h^3 .
		\end{equation}
		For almost every \(s\in J\) the nonempty level in \(F_0\) contains
		a smooth closed curve. Its total Euclidean curvature is at least
		\(2\pi\) by Fenchel's theorem. For a unit tangent \(T\) the geodesic
		curvature in \(F_0\) has absolute value
		\(|\nabla^2_{F_0}z(T,T)|/|\nabla_{F_0}z|\). At a regular level, writing \(k_g\) for this geodesic curvature
		and \(\kappa\) for Euclidean curvature, we have
		\[
		\begin{aligned}
			|\nabla_{F_0}z|\, |k_g|
			&\le|\nabla_M^2 z|+|\nabla^M z|\,|A_F|,\\
			|\kappa|&\le |k_g|+|A_F|+\|A_{\iota(M)}\|_\infty .
		\end{aligned}
		\]
		With \(G_{\rm reg}=G\cap\{|\nabla_F z|>0\}\), coarea and
		\eqref{eq:smallband} yield
		\[
		\begin{aligned}
			\frac{\pi h}{6N_0}
			&=2\pi|J|\le\int_J\int_{F_0\cap\{z=s\}}|\kappa|\,d\mathcal H^1ds
			=\int_{G_{\rm reg}} |\kappa|\,|\nabla_F z|\,d\mu_F\\
			&\le C\int_G(1+|A_F|)\,d\mu_F
			\le C(\Lambda+e+C_M\Lambda)^{1/2}|G|^{1/2}\le C h^{3/2},
		\end{aligned}
		\]
		which is impossible for sufficiently small \(h\), since \(N_0\) is fixed.
	\end{proof}
	
	\begin{lemma}[One passage]\label{lem:pass}
		There are \(h_0>0\) and \(C<\infty\), depending only on the fixed
		collar, metric and \(\Lambda\), with the following property.
		For \(0<h<h_0\), let \(|M_0|\le\Lambda\), \(M_0\subset U_{h/4}(P)\)
		and \(T=\inf\{s\ge0:M_s\not\subset U_h(P)\}<\infty\).
		There is a regular \(t<T\) and a component \(C_t\) of \(M_t\) such that
		\begin{equation}\label{eq:discard}
			C_t\cap\overline U_{h/4}(P)=\varnothing,\qquad
			|C_t|\ge A-Ch\ge A/2.
		\end{equation}
	\end{lemma}
	\begin{proof}
		Let \(C_b=\sup_{0<|s|\le h_0}|b(s)|/|s|^3<\infty\) by
		\eqref{eq:cubic}, and fix \(B>C_b\sup\beta\). The solution of
		\(r'=Br^3\), \(r(0)=h/2\), satisfies
		\[
		r(\tau)=(4h^{-2}-2B\tau)^{-1/2},\qquad
		\tau_h=\int_{h/2}^{h}\frac{dr}{Br^3}=\frac{3}{2Bh^2}.
		\]
		The outward speed at both components \(z=\pm r(\tau)\) of the
		slab boundary is \(r'/\beta>|b(\pm r)|\).
		Smooth barrier comparison for weak set flows gives
		\[
		M_s\subset U_{h/2}(P)
		\quad\Longrightarrow\quad
		M_{s+\tau}\subset U_h(P)\qquad(0\le\tau<\tau_h).
		\]
		The closed track attains the first exit on the compact manifold.
		Thus \(T\ge\tau_h\) and, with \(c=1/(2B)\),
		\begin{equation}\label{eq:longwindow}
			h/2\le\max_{M_s}|z|<h \quad
			(s\in I_h=[T-ch^{-2},T)).
		\end{equation}
		Indeed, \(T-s\le ch^{-2}<\tau_h\) on \(I_h\). If \(M_s\) were
		empty or contained in \(U_{h/2}(P)\), comparison from time \(s\)
		would give \(M_T\subset U_h(P)\), contrary to the definition of \(T\).
		
		We divide \(I_h\) into \(2N\) consecutive intervals of length
		\(d=ch^{-2}/(2N)\), where \(N>\Lambda/A+3\) is an integer.
		In the \((2i-1)\)-st interval we choose a regular time \(t_i\) with
		\[
		e(t_i)\le 2\Lambda/d\le C h^2,\qquad
		t_j-t_i\ge d\quad (j>i).
		\]
		Such times exist by \eqref{eq:flow-identity} and
		\(\int_{I_h}e\le\Lambda\).
		By Lemma~\ref{lem:tilt},
		\[
		E(t_i)\le Ch^2,\qquad
		\big|\mu_{t_i}(M)-k_i A\big|\le C_1 h,\qquad
		k_i\in\mathbb Z\cap[0,\Lambda/A+1].
		\]
		For small \(h\) there are fewer than \(N\) choices of \(k_i\).
		For a pair \(i<j\) with \(k_i=k_j\) we obtain
		\begin{equation}\label{eq:passgain}
			\frac1{t_j-t_i}\int_{t_i}^{t_j}e(s)\,ds
			=\frac{\mu_{t_i}(M)-\mu_{t_j}(M)}{t_j-t_i}
			\le\frac{2C_1h}{d}=\frac{4NC_1}{c}h^3.
		\end{equation}
		We fix \(C_0>4NC_1/c\). By \eqref{eq:passgain}, some regular
		\(t\in(t_i,t_j)\) satisfies \(e(t)\le C_0h^3\). Let \(C_t\)
		be a component containing a maximizer \(p\) of \(|z|\).
		Equation~\eqref{eq:longwindow} and Lemma~\ref{lem:osc} give
		\[
		\min_{C_t}|z|\ge |z(p)|-\osc_{C_t}z>h/2-h/4=h/4 .
		\]
		By \eqref{eq:willmore}, \(|C_t|\ge(16\pi-2C_0 h^3)/C_M\).
		On \(C_t\), \eqref{eq:weightedtilt} gives \(E\le Ch^{5/2}\), so
		\eqref{eq:quant} implies \(\dist(|C_t|,A\mathbb Z_{\ge0})\le Ch\).
		The positive lower bound from \eqref{eq:willmore} excludes zero as the
		nearest multiple of \(A\) for all sufficiently small \(h\).
		Thus \(|C_t|\ge A-Ch\).
	\end{proof}
	
	\begin{lemma}[Escape from a thin collar]\label{lem:escape}
		Suppose the list of minimal spheres is finite. For every
		\(\Lambda<\infty\) and every collar radius \(\rho>0\) there exists
		\(0<\epsilon<\rho\) such that for every flow starting from a finite
		disjoint union of smooth spheres in \(U_\epsilon(P)\) of total area
		at most \(\Lambda\),
		\begin{align}
			Q\ne P,\quad Q\cap P\ne\varnothing&\ \Longrightarrow\ m_Q=0,
			\label{eq:nocross}\\
			|M_0|-m_P A<A/2&\ \Longrightarrow\
			M_t\subset U_\rho(P)\quad(t\ge0).
			\label{eq:noleave}
		\end{align}
	\end{lemma}
	\begin{proof}
		We choose \(0<h_*<\min(\rho,h_0)\) such that
		\[
		Q\not\subset\overline U_{h_*}(P)
		\quad\text{for every listed }Q\ne P.
		\]
		Each distinct sphere has a point off \(P\), so such \(h_*\) exists.
		Suppose \(0<h\le h_*\), \(M_0\subset U_{h/4}(P)\), and the flow
		exits \(U_h(P)\). We restart at the regular time \(t\) supplied
		by Lemma~\ref{lem:pass}. Let
		\(F=M_t\setminus C_t\) be the union of the other components. By \eqref{eq:barrier} and \eqref{eq:add},
		\[
		\begin{aligned}
			Q\cap P\ne\varnothing
			&\ \Longrightarrow\
			m_Q(C_t)=0,\qquad m_Q(F)=m_Q(M_0),\\
			m_P(M_0) A&\le |F|\le |M_0|-A+Ch\le |M_0|-A/2 .
		\end{aligned}
		\]
		Indeed, \(C_t\) and all its later slices miss \(\overline U_{h/4}(P)\).
		Every sphere \(Q\) meeting \(P\), including \(P\) itself, has positive
		area in \(U_{h/4}(P)\), so \eqref{eq:exclude} gives \(m_Q(C_t)=0\).
		Equation~\eqref{eq:add} then identifies the coefficient of \(Q\)
		in the flow from \(F\) with its coefficient in the original flow.
		
		We set \(L=\lfloor2\Lambda/A\rfloor+1\) and
		\[
		h_i=5^{i-L}h_*\quad(1\le i\le L),\qquad \epsilon=h_1/4 .
		\]
		A passage to \(h_1\) contradicts the hypothesis in
		\eqref{eq:noleave}, proving confinement. To prove
		\eqref{eq:nocross}, suppose \(m_Q(M_0)>0\) for a distinct \(Q\)
		meeting \(P\). We set \(F_0=M_0\). We choose \(0\le\psi\in C_c^\infty(M\setminus\overline U_{h_*}(P))\)
		such that \(\int_Q\psi>0\). As long as \(m_Q(F_{i-1})>0\), the flow
		from \(F_{i-1}\) must exit \(U_{h_i}(P)\), since \(\lim_{t\to\infty}\mu_t^{F_{i-1}}(\psi)\ge
		m_Q(F_{i-1})\int_Q\psi>0\).
		We define \(F_i\) by removing \(C_t\) at the regular time supplied
		by Lemma~\ref{lem:pass}. For \(1\le i\le L\),
		\[
		m_Q(F_i)=m_Q(F_0)>0,\quad
		|F_i|\le |F_{i-1}|-A/2,\quad
		F_i\subset U_{h_i}(P)\subset U_{h_{i+1}/4}(P)\quad(i<L)
		\]
		where \(h_{i+1}=5h_i\) if \(i<L\). After \(L\) steps this gives \(0\le |F_L|\le\Lambda-LA/2<0\).
	\end{proof}
	
	\begin{lemma}[Small area loss and a finite list]\label{lem:unstabletrap}
		Suppose that the list of minimal spheres is finite. Let \(F_i\) be
		finite unions of disjoint smooth embedded spheres,
		\(|F_i|\le\Lambda\), with area measures \(\mu^i_t\) under the flow.
		Suppose
		\[
		\mu^i_0\rightharpoonup m\,d\mu_R,\qquad
		D_i:=|F_i|-\lim_{s\to\infty}\mu_s^i(M)\to0 ,
		\]
		where \(R\) is a listed sphere and \(m\ge1\) an integer.
		Then \(\mu^i_{s_i}\rightharpoonup m\,d\mu_R\) for every choice
		\(s_i\ge0\), and the terminal measure is exactly \(m\,d\mu_R\)
		for large \(i\). If, in addition,
		\(F_i\subset U_{\epsilon_i}(R)\), \(\epsilon_i\to0\), the entire
		future lies in any fixed tube of \(R\) for large \(i\).
	\end{lemma}
	\begin{proof}
		Let \(\mathcal V_\Lambda\) consist of all nonnegative integral
		sums of the listed area measures of total mass at most \(\Lambda\),
		including zero. Endow the set of measures of mass at most \(\Lambda\)
		with the bounded Lipschitz metric \(d_{\rm BL}\) for weak convergence.
		We claim
		\begin{equation}\label{eq:uniformfinite}
			\sup_{s\ge0}d_{\rm BL}(\mu^i_s,\mathcal V_\Lambda)\longrightarrow0 .
		\end{equation}
		For any sequence \(s_i\ge0\), \eqref{eq:flow-identity} gives
		regular times \(t_i\in[s_i+1,s_i+2]\) such that \(e_i(t_i)\le2D_i\).
		By \eqref{eq:transport-q} with \(q=1\), for smooth \(\psi\),
		\[
		|\mu^i_{s_i}(\psi)-\mu^i_{t_i}(\psi)|
		\le\|\psi\|_\infty D_i+\|\nabla\psi\|_\infty\sqrt{2\Lambda D_i}.
		\]
		The slices at \(t_i\) satisfy the uniform bounds
		\eqref{eq:growth} with \(\delta=1\) and \eqref{eq:willmore}.
		For the nonempty slices, \eqref{eq:gb} gives a uniform
		\(L^2\) curvature bound. The varifold conclusion of
		\cite[Theorem~2.8]{MS} and the genus
		argument in Section~\ref{sec:weight} imply that every weak
		subsequential limit of \(\mu^i_{t_i}\) belongs to \(\mathcal V_\Lambda\).
		A subsequence of empty slices contributes the zero measure.
		Since \(D_i\to0\), the transport estimate gives the same weak limits
		at \(s_i\). As the sequence \(s_i\) was arbitrary, this proves
		\eqref{eq:uniformfinite}.
		
		We set \(\nu=m\,d\mu_R\) and
		\(\delta_*=\tfrac13\min\{d_{\rm BL}(\alpha,\beta):
		\alpha,\beta\in\mathcal V_\Lambda,\ \alpha\ne\beta\}>0\).
		For \(0<\delta<\delta_*\) and large \(i\), the continuous path
		of measures satisfies
		\[
		\mu_0^i\in B_\delta(\nu),\qquad
		\{\mu_s^i:s\ge0\}\subset
		\bigsqcup_{\alpha\in\mathcal V_\Lambda} B_\delta(\alpha).
		\]
		By connectedness, \(\mu_s^i\in B_\delta(\nu)\) for every \(s\ge0\).
		Thus \(\mu_\infty^i\in\overline B_\delta(\nu)\cap
		\mathcal V_\Lambda=\{\nu\}\). Since \(\delta>0\) is arbitrary,
		the convergence to \(\nu\) is uniform in \(s\).
		
		For any fixed tube \(U_\rho(R)\), the Gaussian clearing estimate
		in Lemma~\ref{lem:weightlimit} with \(a(0)\le\Lambda\) gives
		\(M_s^i\subset U_\rho(R)\) for all \(s\ge1\) and large \(i\).
		Indeed, we cover the compact complement of \(U_\rho(R)\) by
		finitely many balls whose doubled closed balls miss \(R\).
		For each doubled ball \(B\), a continuous cutoff supported away from
		\(R\) and equal to one on \(B\) gives
		\(\sup_{s\ge0}\mu_s^i(B)\to0\). We may therefore apply the clearing
		estimate with a fixed backward time \(0<\tau<1\) on this cover.
		For \(0\le s\le1\), smoothness of the collar and minimality at its
		center give \(|H_z|\le C|z|\). The slabs of radii
		\(2\epsilon_i e^{Bs}\), \(B>C\sup|\nabla z|\), are strict outer
		barriers. For large \(i\) these slabs lie in \(U_\rho(R)\).
	\end{proof}
	
	\section{Configurations of at most three minimal spheres}\label{sec:list}
	In this section, we classify the possible configurations of at most three minimal spheres
	and use the Borsuk--Ulam theorem to exclude the case in which every sphere in the
	collection of Lemma~\ref{lem:list} is unstable.
	
	We assume, for contradiction, that \(M\) contains
	at most three embedded minimal spheres. Proposition~\ref{prop:selection}
	and Lemma~\ref{lem:weightlimit} give at least one. We say that two
	distinct spheres cross if they meet. The strong maximum principle then excludes containment
	of either sphere in one closed side of the other.
	
	\begin{lemma}\label{lem:chamber}
		Let \(O\) be a connected open region with nonempty boundary
		consisting of disjoint minimal spheres. If every side facing \(O\)
		is contracting, then \(O\) contains a closed embedded minimal
		sphere.
	\end{lemma}
	\begin{proof}
		Choose the collar coordinate on each boundary sphere to increase
		into \(O\). Since this side is contracting, a leaf \(P_h\) with
		\(h>0\) small satisfies \(H_h<0\) with respect to \(n_h\).
		Remove the open half-collars \(0<z<h\) from \(O\), choosing them
		pairwise disjoint. The remaining compact region \(K\Subset O\) is
		connected, since pushing each half-collar onto its inner boundary
		gives a retraction onto \(K\). Along the new boundary,
		\(\nu_{\rm out}=-n_h\) and
		\(\langle\HH_{\partial K},\nu_{\rm out}\rangle=-H_h>0\).
		For a continuous family of oriented spheres \(\Gamma_s\) let
		\(u_s\) denote the evolution of signed distance. We set
		\[
		\mathcal O_\pm=\bigcup_{t\ge0}
		\{s\in[0,1]:\min_K(\pm u_s(\cdot,t))>0\}.
		\]
		At each fixed \(t\), \eqref{eq:compare-u} gives uniform continuity
		of \(u_s(\cdot,t)\) in the parameter \(s\). Thus \(\mathcal O_+\)
		and \(\mathcal O_-\) are relatively open. Once \(u_s\) has a strict
		sign on \(K\), its zero set misses \(K\) at every later time by
		\eqref{eq:barrier}, and continuity preserves that sign.
		Thus \(\mathcal O_+\cap\mathcal O_-=\varnothing\).
		If \(0\in\mathcal O_+\), \(1\in\mathcal O_-\),
		the connectedness of \([0,1]\) gives an \(s_*\) in neither set.
		Since \(K\) is connected,
		\begin{equation}\label{eq:hit}
			\exists\,s_*\ \forall t\ge0,\quad
			\min_K u_{s_*}(\cdot,t)\le0\le\max_K u_{s_*}(\cdot,t),
			\quad M_t^{s_*}\cap K\ne\varnothing .
		\end{equation}
		By the hypothesis of this section, \(1\le b=\#\pi_0(\partial O)\le3\).
		We construct the required families in each case. We use the following
		consequence of comparison. If the closed positive side of an oriented
		sphere is contained in a sufficiently small geodesic ball, then it
		becomes empty in finite time. Indeed, \(\max\{-u,0\}\) has zero set
		\(\{u\ge0\}\) and solves the level set equation by geometric
		invariance. If the initial positive side lies in \(\overline B_R(p)\),
		the concentric barriers of initial radius \(R+\epsilon\) used in the
		proof of Proposition~\ref{prop:selection} give
		\[
		\{u(\cdot,R^2/2)\ge0\}\subset
		\bigcap_{\epsilon>0\ {\rm small}}
		\overline B_{\sqrt{(R+\epsilon)^2-R^2}}(p)=\{p\}.
		\]
		The semigroup property and extinction of the singleton prove the claim.
		The same argument with \(-u\) applies to the
		closed negative side.
		\begin{enumerate}
			\item If \(b=1\), the smooth Schoenflies theorem gives a
			diffeomorphism from \(\mathbb R^3\) onto \(O\) taking the origin
			into \(\operatorname{int}K\). Images of concentric balls give a
			smooth decreasing family \(B_s\) with \(K\subset\operatorname{int}B_0\)
			and \(B_1\) in a sufficiently small geodesic ball in \(\operatorname{int}K\).
			Orient \(\partial B_s\) positively on \(B_s\). At \(s=0\) the sign
			on \(K\) is positive at time zero. At \(s=1\) the closed positive
			side becomes empty in finite time, giving the negative sign on \(K\).
			\item If \(b=2\), use a product identification
			\(\overline O\simeq S^2\times[0,1]\). We choose
			\(0<a<d<1\) with \(K\subset S^2\times(a,d)\). The sections at
			height \((1-s)a+sd\), positive on the side of larger height,
			give the required opposite signs at \(t=0\).
			\item If \(b=3\), the boundary exhausts the assumed list.
			Fix a smooth identification \(M\simeq S^3\) and take the oriented
			levels \(\{x_4=c\}\), positive on \(\{x_4>c\}\), with \(c\)
			increasing from \(-1+\epsilon\) to \(1-\epsilon\). For small
			\(\epsilon>0\), the first closed negative cap and the last closed
			positive cap each lie in a small geodesic ball. Their extinction
			gives \(0\in\mathcal O_+\) and \(1\in\mathcal O_-\) after a linear
			reparametrization of the interval. By \eqref{eq:hit} and
			Lemma~\ref{lem:weightlimit}, a listed sphere meets \(K\), contrary to
			\(\partial O\cap K=\varnothing\).
		\end{enumerate}
		For \(b=1,2\), the closed region \(M\setminus O\) has stationary
		smooth boundary. Avoidance of this stationary region gives
		\(M_t^{s_*}\subset O\) for every finite \(t\).
		Take \(t_i\to\infty\) and \(x_i\in M_{t_i}^{s_*}\cap K\) by
		\eqref{eq:hit}. After passage to a subsequence \(x_i\to x\in K\).
		Lemma~\ref{lem:weightlimit} gives
		\(\dist(x_i,\spt\mu_\infty)\to0\), so \(x\) belongs to a limiting
		sphere \(R\). Since all slice measures are supported in
		\(\overline O\), the weak limit is supported there as well.
		Thus \(R\subset\overline O\) and \(R\cap K\ne\varnothing\).
		Contact with any boundary sphere would give coincidence by the
		strong maximum principle, contradicting the second condition.
		Thus \(R\subset O\).
	\end{proof}
	
	\begin{lemma}\label{lem:list}
		There exist a nonempty pairwise intersecting subcollection
		\(\mathcal P\) of spheres of type \(EE\) and a connected compact
		region \(W\) satisfying \eqref{eq:barrier}, with
		\begin{equation}\label{eq:select}
			R\cap\operatorname{int}W\ne\varnothing\quad(R\in\mathcal P),
			\qquad S\cap W=\varnothing\quad(S\notin\mathcal P).
		\end{equation}
		Here \(W=M\) is allowed, and \(S\) ranges over the given list.
	\end{lemma}
	\begin{proof}
		We write \(n\le3\) for the number of spheres and \(d\) for the number
		of unordered disjoint pairs. By Lemma~\ref{lem:chamber}, a side containing no entire listed
		sphere is expanding. If \(d=0\), every side is expanding, so the full
		list and \(W=M\) satisfy \eqref{eq:select}.
		
		If \(d=\binom n2\), the dual graph of the complementary chambers is
		a tree with \(n\) edges and \(n+1\) vertices. Each new disjoint
		separating sphere cuts one chamber into two. By
		Lemma~\ref{lem:chamber}, each chamber has an expanding boundary
		side. Hence
		\[
		\sum_{R}\#\{\text{expanding sides of }R\}
		=\sum_{O}\#\{\text{expanding boundary sides into }O\}
		\ge n+1 .
		\]
		Thus some sphere \(R\) has two expanding sides. We take
		\(\mathcal P=\{R\}\) and choose \(\delta>0\) so that
		\(W=\overline U_\delta(R)\) misses all the other spheres.
		
		It remains to consider \(n=3,\ d\in\{1,2\}\). For any disjoint pair
		\(S,Q\), write \(s(S,Q)\) for the type on the side of \(S\)
		containing \(Q\). We claim
		\begin{equation}\label{eq:types}
			\{s(S,Q),s(Q,S)\}=\{C,E\}.
		\end{equation}
		If both sides are contracting, Lemma~\ref{lem:chamber} gives a
		third sphere in the open annulus, forcing \(d=3\).
		If both sides are expanding, we move both boundaries slightly into
		the annulus along their respective foliations. We denote by \(K_S,K_Q\)
		the closed balls behind the pushed leaves containing \(S,Q\),
		respectively. Both balls satisfy \eqref{eq:barrier}.
		We choose a separating sphere in the open annulus between these balls
		and orient it positively on \(K_S\). By \eqref{eq:barrier},
		\[
		\min_{K_S}u(\cdot,t)>0>\max_{K_Q}u(\cdot,t)
		\quad(t\ge0).
		\]
		The flow survives with limiting support in
		\(M\setminus(\operatorname{int} K_S\cup\operatorname{int} K_Q)\),
		again forcing \(d=3\). This proves \eqref{eq:types}.
		
		If \(d=1\), call the disjoint pair \(S,Q\) with \(s(S,Q)=C\).
		The third sphere \(V\) meets both. By \eqref{eq:types} and the
		empty-side observation, \(Q,V\) are \(EE\). If \(d=2\), let
		\(S\) be disjoint from \(Q,V\) with \(Q\cap V\ne\varnothing\).
		Both are on the same side of \(S\), whose opposite side is \(E\).
		If \(S\) is \(EE\), take \(\{S\}\) and its thin slab. Otherwise
		\(s(S,Q)=s(S,V)=C\), and \eqref{eq:types} and the empty sides
		give \(Q,V\) of type \(EE\). In the remaining two configurations we set
		\[
		\mathcal P=\{Q,V\},\qquad
		W=B_{S,Q}\setminus\{0\le z_S<\delta\}.
		\]
		Here \(B_{S,Q}\) is the closed side of \(S\) containing \(Q\),
		and \(z_S\) increases from zero into that side. Since \(s(S,Q)=C\), the leaf \(z_S=\delta\) has mean curvature vector
		pointing out of \(W\), so \(W\) satisfies \eqref{eq:barrier}.
		For \(\delta\) sufficiently small, \(Q\subset\operatorname{int}W\).
		Since \(V\) meets \(Q\), \eqref{eq:select} follows for \(V\) as well.
	\end{proof}
	
	\paragraph*{Terminal data and the unstable case.}
	The members of \(\mathcal P\) intersect pairwise, whereas the
	components of a limiting support are disjoint. Thus at most one
	member \(R\) occurs in the terminal measure. We set \(\ell=0\) if
	there is none and \(\ell=(R,m_R)\) otherwise.
	We fix any closed ball \(D\subset\operatorname{int}W\) disjoint from
	the finite list, and set \(\sigma=\sigma_D\).
	
	\begin{proposition}\label{prop:labels}
		For a \(C^\infty\)-continuous family of oriented embedded spheres, let
		\(x_j\to x\). The following assertions hold eventually.
		\begin{enumerate}
			\item If \(\ell(x)=0\) then \(\ell(x_j)=0\) and
			\(\sigma(x_j)=\sigma(x)\).
			\item If \(\ell(x)=(R,m)\) with \(\lambda_1(-L_R)=0\), then
			\(\ell(x_j)=0\) or \(\ell(x_j)=(R,k)\) with \(k\le m\).
			In the case \(k=m\) the signs agree.
			\item If \(\ell(x)=(R,m)\) with \(R\) unstable, then \(m=1\).
			If \(\ell(x_j)=(Q,k)\), either \(k|Q|<|R|\) or
			\((Q,k)=(R,1)\) with the same sign.
		\end{enumerate}
	\end{proposition}
	\begin{proof}
		If \(\ell(x)=0\), confinement and \eqref{eq:select} give a time
		\(T\) with \(M_T^x\cap W=\varnothing\). For \(a=\sigma(x)\), write
		\(\delta=\min_W a u_x(\cdot,T)>0\). Then
		\[
		\min_W a u_{x_j}(\cdot,T)\ge
		\delta-\|u_{x_j}(0)-u_x(0)\|_\infty>0
		\]
		for large \(j\). By \eqref{eq:barrier} the sign persists and no
		member of \(\mathcal P\) can occur by \eqref{eq:select}.
		
		Suppose \(\ell(x)=(R,m)\) and take a violating subsequence.
		We write the reference limit as
		\(m\,d\mu_R+\nu\), \(K'=\spt\nu\). We have
		\(K'\cap(R\cup W)=\varnothing\), even though \(R\) need not lie
		in \(W\). We choose an open \(V'\supset K'\) with
		\(\overline V'\cap(R\cup W)=\varnothing\), using \(V'=\varnothing\)
		if \(\nu=0\). We fix \(0\le\eta\le1\) equal to one on a tube about
		\(R\) and zero on \(V'\), shrinking \(V'\) if needed.
		For \(\epsilon_i\downarrow0\) take \(T_i\to\infty\) regular
		simultaneously for the reference and all members of the sequence.
		The countable intersection of the regular time sets has full
		measure. Require
		\[
		\begin{aligned}
			M_{T_i}^x&\subset U_{\epsilon_i/2}(R)\cup V',\qquad
			\delta_i:=\min_D \sigma(x)u_x(\cdot,T_i)>0,\\
			d_{\rm BL}(\eta\mu^x_{T_i},m\,d\mu_R)&<1/i .
		\end{aligned}
		\]
		We choose the tubes and \(V'\) to have disjoint closures. At each
		\(T_i\), the function \(|u_x(\cdot,T_i)|\) has a positive minimum on
		the compact complement of \(U_{\epsilon_i}(R)\cup V'\).
		By \eqref{eq:compare-u} on this complement and on \(D\), and by
		Lemma~\ref{lem:regular-time} at \(T_i\), we can choose
		\(j(i)>j(i-1)\) such that
		\[
		\begin{aligned}
			M_{T_i}^{x_{j(i)}}&=F_i\sqcup G_i,\quad
			F_i\subset U_{\epsilon_i}(R),\quad G_i\subset V',\\
			\min_D\sigma(x)u_{x_{j(i)}}(\cdot,T_i)&>\delta_i/2,\qquad
			d_{\rm BL}(\eta\mu^{x_{j(i)}}_{T_i},\eta\mu^x_{T_i})<1/i .
		\end{aligned}
		\]
		Here \(F_i,G_i\) are unions of whole components and
		\(\eta\mu^{x_{j(i)}}_{T_i}=d\mu_{F_i}\) for large \(i\).
		The constant function \(1\) is admissible in the bounded Lipschitz
		metric with \(\|f\|_\infty+\operatorname{Lip}f\le1\). Hence
		\begin{equation}\label{eq:diagonal-F}
			\big||F_i|-m|R|\big|\le
			d_{\rm BL}(d\mu_{F_i},m\,d\mu_R)<2/i.
		\end{equation}
		If \(R\) is unstable, Proposition~\ref{thm:main} gives \(m=1\).
		
		By \eqref{eq:barrier}, \(\mathcal F_s(G_i)\cap W=\varnothing\)
		for \(s\ge0\). Since every \(Q\in\mathcal P\) has positive area in
		\(\operatorname{int}W\), \eqref{eq:exclude} and \eqref{eq:add} give
		\[
		m_Q(G_i)=0,\qquad m_Q(x_{j(i)})=m_Q(F_i),\qquad
		m_Q(F_i)|Q|\le |F_i| .
		\]
		The assertions for \(\ell(x_j)=0\) are immediate. On a violating
		subsequence we may therefore assume \(\ell(x_{j(i)})=(Q,k)\) with
		\(Q\) and \(k\ge1\) fixed, since the list is finite and
		\(k|Q|\le|F_i|\). Passing to the limit in \eqref{eq:diagonal-F}
		gives \(k|Q|\le m|R|\).
		
		If \(\lambda_1(-L_R)=0\), use Lemma~\ref{lem:escape} with the
		fixed area bound \(m|R|+2\). Since \(Q\cap R\ne\varnothing\),
		\eqref{eq:nocross} gives \(Q=R\), hence \(k\le m\). For \(k=m\), \eqref{eq:diagonal-F} gives
		\[
		0\le |F_i|-m_R(F_i)|R|<2/i .
		\]
		We choose \(\rho>0\) with \(U_\rho(R)\cap D=\varnothing\).
		For all sufficiently large \(i\), \eqref{eq:noleave} then gives
		\(\mathcal F_s(F_i)\subset U_\rho(R)\) for every \(s\ge0\).
		
		If \(R\) is unstable, only equality \(k|Q|=|R|\) needs checking.
		With \(a_\infty(F_i)\) the terminal area of the entire group,
		\[
		0\le |F_i|-a_\infty(F_i)\le |F_i|-k|Q|<2/i.
		\]
		Lemma~\ref{lem:unstabletrap} and \eqref{eq:diagonal-F} give
		\[
		k\,d\mu_Q\le\mu_\infty^{F_i}=d\mu_R,\qquad
		\mathcal F_s(F_i)\cap D=\varnothing\quad(s\ge0)
		\]
		for large \(i\). It follows that \(Q\subset R\), and hence \(Q=R\) and \(k=1\).
		In both equality cases the full track misses \(D\) after \(T_i\).
		Its sign on \(D\) agrees at time \(T_i\) with \(\sigma(x)\) and
		therefore remains equal to \(\sigma(x)\), a contradiction.
	\end{proof}
	
	\begin{proof}[Proof of Theorem~\ref{thm:four} in the unstable case]
		Suppose every \(R\in\mathcal P\) is unstable. We apply
		Proposition~\ref{prop:labels} to the oriented spheres defined by
		\(u_v-c(v)\) in Proposition~\ref{prop:selection}. Let \(\mathcal I\)
		be the set of labels attained by this family. Then
		\[
		|\mathcal I|\le |\mathcal P|+\ind_{\{0\in\mathcal I\}}\le n\le3,
		\]
		because an immortal flow with zero label requires a listed sphere
		outside \(\mathcal P\). For each \(i\in\mathcal I\) the sets
		\[
		A_i^\pm=\{v:\ell(v)=i,\ \sigma(v)=\pm1\}
		\]
		are nonempty and satisfy \(A_i^-=-A_i^+\) and
		\(A_i^\pm\cap\overline{A_i^\mp}=\varnothing\)
		by Proposition~\ref{prop:labels}. With \(d\) denoting the round
		distance on \(S^3\), define
		\[
		f_i(v)=d(v,A_i^-)-d(v,A_i^+),\quad f=(f_i)_{i\in\mathcal I}.
		\]
		Then \(f\) is continuous, \(f(-v)=-f(v)\), and
		\(\pm f_i(v)>0\) on \(A_i^\pm\). Thus
		\(f:S^3\to\mathbb R^{|\mathcal I|}\setminus\{0\}\)
		contradicts the Borsuk--Ulam theorem since \(|\mathcal I|\le3\).
	\end{proof}
	
	\section{The simplex construction in the degenerate case}\label{sec:simplex}
	In this section, we construct a family of spheres parametrized by a simplex
	and use it to complete the proof in the case in which \(\mathcal P\) contains a sphere \(R\)
	with \(\lambda_1(-L_R)=0\). We call such a sphere degenerate and
	choose one of least area, denoted by \(P\). We set \(A=|P|\).
	Fix a collar radius \(0<r_0<h_0\) as in
	Section~\ref{subsec:collars}, and set \(S(t)=P_{r_0(2t-1)}\) for
	\(0\le t\le1\). Let \(B(t)\) be the closed ball bounded by \(S(t)\)
	on the side of decreasing \(z\). These balls are nested because \(z\)
	increases through the collar. Write \(a(t)=|S(t)|\). Applying
	\eqref{eq:collar-leaf-area} at \(s=r_0(2t-1)\) gives
	\[
	a(1/2)=A,\qquad a(t)<A\quad (t\ne1/2),\qquad
	\min\{A-a(0),A-a(1)\}>0 .
	\]
	Since \(P\cap\operatorname{int}W\ne\varnothing\), we can choose
	a closed ball \(D\Subset\operatorname{int}W\) of positive radius
	strictly between the end leaves and disjoint from all the listed
	spheres. In particular,
	\(D\subset\operatorname{int}B(1)\setminus B(0)\).
	The indicator \(\mathbf1_{B(1/2)}\) is constant on \(D\).
	We denote its value by \(\beta_D\in\{0,1\}\).
	
	For initial spheres \(\Gamma\) of area less than \(KA\), where \(K\)
	will be chosen below, assign an integer \(w\) to each terminal label by
	\begin{equation}\label{eq:rank}
		w(0)=0,\qquad w(R,m)=m\quad(R\text{ degenerate}),\qquad
		w(R,1)=H_R\quad(R\text{ unstable}).
	\end{equation}
	We set
	\[
	\begin{aligned}
		\mathcal A_-&=\{|R|:R\in\mathcal P,\ \lambda_1(-L_R)<0\},
		& B_-&=\max(\mathcal A_-\cup\{0\}),\\
		H_R&=2+\lfloor B_-/A\rfloor+\#\{a\in\mathcal A_-:a<|R|\}
		&&(R\text{ unstable}).
	\end{aligned}
	\]
	We choose an integer \(K>\max(\{0\}\cup\{H_R:R\in\mathcal P
	\text{ is unstable}\})\). The terminal area bound \eqref{eq:add}
	gives the following estimate for each degenerate label.
	\[
	\ell=(R,m),\ R\text{ degenerate}
	\ \Longrightarrow\ mA\le m|R|\le|\Gamma|<KA.
	\]
	Hence \(0\le w\le K-1\). To check upper semicontinuity in a smooth
	family, let \(x_j\to x\). If \(\ell(x)=(R,1)\) with \(R\) unstable
	and \(\ell(x_j)=(Q,k)\) with \(Q\) degenerate, then
	Proposition~\ref{prop:labels} gives
	\(w(x_j)=k\le k|Q|/A<|R|/A<H_R\).
	If \(Q\ne R\) is unstable instead, then \(|Q|<|R|\) and
	\(H_Q<H_R\) by definition. Together with the remaining cases of
	Proposition~\ref{prop:labels}, this proves that for all large \(j\),
	\begin{equation}\label{eq:weight-usc}
		w(x_j)\le w(x),\qquad
		w(x_j)=w(x)\ \Longrightarrow\
		\ell(x_j)=\ell(x),\quad \sigma(x_j)=\sigma(x).
	\end{equation}
	Thus \(w\) is upper semicontinuous, and the label and sign are locally
	constant on each set \(\{w=r\}\).
	
	\subsection{Alternating caps and the family of spheres}\label{subsec:alternating-caps}\label{subsec:cap-simplex}
	We adapt the neck construction of Wang and Zhou
	\cite[Definition~3.2 and Sections~4--5]{WZtwo} to a collar whose
	two end leaves have positive area. The cap removed between two
	successive leaves will depend on the neighboring gaps as well as
	their own separation. This choice gives the strict area estimate on
	the collision faces in Proposition~\ref{prop:faces}.
	
	We choose a parametrization \(F:[0,1]\times S^2\to M\) of the
	closed collar such that \(F(t,S^2)=S(t)\) and
	\[
	F(t,\cdot)^*(d\mu_{S(t)})=a(t)\,d\omega,\qquad
	\int_{S^2}d\omega=1 ,
	\]
	where \(d\omega\) is normalized round area. To construct \(F\), start
	with a smooth trivialization in which the normalized area forms are
	\(\rho_t\,d\omega\). By Moser's theorem on volume forms, we may assume
	\(\rho_{1/2}=1\). Since \(\int_{S^2}\partial_t\rho_t\,d\omega=0\),
	the equation \(\Delta f_t=\partial_t\rho_t\) has a unique solution
	of mean zero. We set \(Y_t=-\nabla f_t/\rho_t\), and solve
	\(\dot\phi_t=Y_t\circ\phi_t\) with \(\phi_{1/2}=\mathrm{id}\). Then
	\[
	\partial_t\big(\phi_t^*(\rho_t\,d\omega)\big)
	=\phi_t^*((\partial_t\rho_t+\diver(\rho_tY_t))\,d\omega)=0 .
	\]
	We obtain \(F\) by composing the original trivialization on each
	leaf with \(\phi_t\). We set \(I=[0,1]\).
	
	For \(t_1<\cdots<t_K\) in \(I\), write \(d_i=t_{i+1}-t_i\).
	Given \(L>0\), define, for \(1\le i<K\),
	\begin{equation}\label{eq:caps}
		h_i=e^{-L d_i},\qquad
		u_i=\frac{9h_i}{10(1+\max\{h_{i-1},h_{i+1}\})},\qquad
		h_0=h_K=u_0=u_K=0 .
	\end{equation}
	Let \(A_i\subset S^2\) be the open round cap of normalized area \(u_i\)
	centered at the north pole if \(i\) is odd and at the south pole
	otherwise. From each of \(S(t_i)\) and \(S(t_{i+1})\) we remove the
	image of \(A_i\). We join the resulting boundary circles by the annulus
	\(F([t_i,t_{i+1}]\times\partial A_i)\). Two caps on the same leaf
	have opposite centers and disjoint closures. Indeed, for \(x,y\in[0,1]\),
	\[
	\frac{x}{1+y}+\frac{y}{1+x}\le1,
	\qquad\text{since }\ x^2+y^2-xy\le1 .
	\]
	Applying this inequality with \(x=h_{i-1}\) and \(y=h_i\) gives
	\(u_{i-1}+u_i\le9/10\). The first and last leaves contribute disks,
	and the intermediate leaves contribute annuli. The joining annuli
	have disjoint interiors and connect the leaf pieces in order.
	Their union is therefore an embedded piecewise smooth sphere
	\(\Gamma\).
	
	The portion of \(S(t_i)\) in \(\Gamma\) has area \(a(t_i)\theta_i\),
	where \(\theta_i=1-u_{i-1}-u_i\ge1/10\). A cap of normalized
	area \(u\) has round boundary length \(4\pi\sqrt{u(1-u)}\) for the
	unit round metric. Boundedness of \(dF\) on \(I\times S^2\) gives
	the estimate \(C_I d_i\sqrt{u_i}\) for the \(i\)-th cylinder. Thus
	\begin{align}
		\Area(\Gamma)&\le\sum_i a(t_i)\theta_i+C_I\sum_{i<K}d_i\sqrt{u_i},
		\label{eq:raw}\\
		\Area(\Gamma)&\le KA-(2A-\alpha)\sum_{i<K}u_i
		-\sum_{i=1}^K \theta_i(A-a(t_i))+\epsilon_I(L),       \label{eq:saved}\\
		\epsilon_I(L)&=\frac{C_I^2}{4\alpha\sqrt L}
		+ C_Ie^{-\sqrt L/2},\qquad \alpha>0 . \notag
	\end{align}
	For the indices with \(d_i\le L^{-1/2}\), Young's inequality gives
	\(C_I d_i\sqrt{u_i}\le\alpha u_i+C_I^2d_i^2/(4\alpha)\), and
	\(\sum_{d_i\le L^{-1/2}}d_i^2\le L^{-1/2}\sum_i d_i\le L^{-1/2}\).
	For the remaining indices, \(\sqrt{u_i}\le e^{-\sqrt L/2}\).
	These two estimates give the error in \eqref{eq:saved}, uniformly
	in \(K\). For fixed \(K\) we shall also use
	\begin{equation}\label{eq:smallbridge}
		\sum_i\Area(\text{cylinder}_i)\le C_I K/L,\qquad
		\sum_i\vol F([t_i,t_{i+1}]\times\text{cap}_i)\le C_I K/L .
	\end{equation}
	Indeed, each term in the area sum is at most \(C_I d_i e^{-Ld_i/2}\),
	and the Jacobian of \(F\) bounds the corresponding volume by
	\(C_I d_i e^{-Ld_i}\). Both estimates follow from
	\(\sup_{d\ge0} d e^{-cd}=1/(ec)\) for \(c>0\).
	
	We identify the mod-two chain \([E]\) of a region with its indicator.
	Addition then corresponds to symmetric difference. To specify the
	positive side of \(\Gamma\), define
	\begin{equation}\label{eq:filling}
		[\Omega]=\sum_{i=1}^K[B(t_i)]
		+\sum_{i=1}^{K-1}[F([t_i,t_{i+1}]\times\text{cap}_i)] .
	\end{equation}
	We write \(D_i=F([t_i,t_{i+1}]\times A_i)\). In mod-two chains,
	\[
	\partial[D_i]=[F(t_i,A_i)]+[F(t_{i+1},A_i)]
	+[F([t_i,t_{i+1}]\times\partial A_i)] .
	\]
	Thus \(\partial[\Omega]=[\Gamma]\). By the constancy theorem,
	\(\mathbf1_\Omega\) is constant almost everywhere on each
	complementary component. The two constants differ because the
	boundary has multiplicity one on each smooth patch of \(\Gamma\).
	This determines one side of \(\Gamma\) up to a null set. The
	chosen side depends continuously in volume on the parameters, since
	\[
	\vol(\Omega\triangle\Omega')
	\le\sum_i\vol(B(t_i)\triangle B(t'_i))
	+\sum_i\vol(D_i\triangle D'_i).
	\]
	
	Let \(\Delta_K=\{0\le x_1\le\cdots\le x_K\le1\}\). Its faces
	\(F_{\ell,m}=\{x\in\Delta_K:x_i=0\ (i<\ell),\ x_i=1\ (i>m)\}\)
	have free coordinates \(x_\ell,\ldots,x_m\). We set \(E_r=F_{1,r}\).
	Below \(t_i\) denotes the position of a leaf, and \(\tau\) denotes
	elapsed flow time.
	
	\begin{lemma}\label{lem:family}
		There exist \(K\ge2\) greater than all the \(H_R\), a number
		\(\gamma>0\) and \(C^\infty\)-continuous families of smooth
		oriented embedded spheres \(\Gamma_j(x)\), \(x\in\Delta_K\), with
		\(\max_x|\Gamma_j(x)|\le KA-\gamma\).
		On \(\partial\Delta_K\) the families are given, up to smoothing
		errors tending to zero in area and volume, by
		\eqref{eq:caps} and \eqref{eq:filling} with \(L=L_j\to\infty\) and
		\begin{equation}\label{eq:retract}
			t_i=(1-(K+1)\delta_j)x_i+i\delta_j,\qquad
			0<\delta_j<\frac1{K+1},\quad L_jK\delta_j\to0 .
		\end{equation}
	\end{lemma}
	\begin{proof}
		Let \(\eta=\min\{A-a(0),A-a(1)\}>0\). In \eqref{eq:saved} take
		\(\alpha=A/4\) and choose \(L_0\) such that
		\(\epsilon_I(L)<\min\{\eta,A\}/100\) for all \(L\ge L_0\).
		Next choose \(K\ge2\) so large that \(e^{-L_0/(K-1)}\ge1/2\)
		and \(K>H_R\) for every unstable \(R\in\mathcal P\).
		We fix \(L_j\ge L_0\) tending to infinity and choose \(\delta_j\)
		as in \eqref{eq:retract}. Let \(p\) be the barycenter of \(\Delta_K\).
		Each \(x\ne p\) lies on a unique segment from \(p\) to
		\(y\in\partial\Delta_K\), with \(x=p+\rho(y-p)\) and \(0<\rho\le1\).
		We set \(\rho=0\) at \(p\). We use \eqref{eq:retract} with parameter
		\(\widehat x\) and \eqref{eq:caps} with exponent \(L\), where
		\[
		(\widehat x,L)=
		\begin{cases}
			(2x-p,L_0),&\rho\le1/2,\\
			(y,L_0+(2\rho-1)(L_j-L_0)),&\rho\ge1/2 .
		\end{cases}
		\]
		The two formulas agree at \(\rho=1/2\) and give
		\(\widehat x=x,\ L=L_j\) on the boundary. Since
		\(\widehat x\in\Delta_K\), for every \(x\in\Delta_K\) we have
		\[
		\begin{aligned}
			\min\{t_1,1-t_K\}&\ge\delta_j,\\
			d_i&=(1-(K+1)\delta_j)(\widehat x_{i+1}-\widehat x_i)
			+\delta_j\ge\delta_j,\\
			\tfrac9{20}e^{-L_j}&\le u_i\le\tfrac9{10}\quad(1\le i<K),\qquad
			\theta_i\ge\tfrac1{10}\quad(1\le i\le K).
		\end{aligned}
		\]
		In particular \(d_i=\delta_j\) on the face \(x_i=x_{i+1}\).
		For the unsmoothed sphere put
		\(\mathfrak D=(2A-\alpha)\sum_{i<K}u_i+
		\sum_i\theta_i(A-a(t_i))\).
		For large \(j\),
		\[
		\begin{aligned}
			\rho\le\tfrac12&\ \Longrightarrow\
			\min d_i\le1/(K-1),\qquad\max u_i\ge9/40,\\
			\rho\ge\tfrac12,\ y_1=0\text{ or }y_K=1
			&\ \Longrightarrow\ \max_i\theta_i(A-a(t_i))\ge\eta/20,\\
			\rho\ge\tfrac12,\ y_i=y_{i+1}
			&\ \Longrightarrow\ u_i\ge(9/20)e^{-L_j\delta_j}\ge9/40 .
		\end{aligned}
		\]
		Every boundary point \(y\) belongs to at least one of the faces
		in the last two cases. Since \(\eta\le A\), the three estimates give
		\(\mathfrak D\ge\eta/20\). Equation~\eqref{eq:saved} now yields
		\(\Area(\Gamma)\le KA-\eta/25\) uniformly on \(\Delta_K\).
		
		For fixed \(j\), let \(\vartheta\) be the colatitude in the meridional
		rectangle \([0,1]\times[0,\pi]\), and let
		\(q(\vartheta)=(1-\cos\vartheta)/2\) be the normalized area of the north cap.
		The \(i\)-th cylinder lies at \(q=u_i\) for odd \(i\) and
		\(q=1-u_i\) for even \(i\). The retained interval on the \(i\)-th
		leaf has \(q\)-length \(\theta_i\). Since \(|q'|\le1/2\), the corners
		of the resulting polygonal arc are separated from one another,
		from the poles and from nonincident segments by at least
		\[
		b_j^*=\min\{\delta_j,\tfrac9{20}e^{-L_j},\tfrac1{10}\}>0 .
		\]
		We choose \(0<a_j<b_j^*/10\), independently of \(x\). In each square
		of side \(2a_j\) centered at a corner, choose orthonormal coordinates
		in which the two segments lie on \(v=|u|\). Let
		\(\varphi_\epsilon\) be an even nonnegative mollifier of mass one,
		supported in \((-\epsilon,\epsilon)\). We replace the corner by
		\[
		v_j=\varphi_{a_j/4}*|\cdot|,\qquad
		|v_j'|\le1,\qquad v_j(u)=|u|\quad (|u|\ge a_j/4).
		\]
		The squares are disjoint, and each replacement agrees with the
		original arc near the boundary of its square. The rounded arc is
		simple and unchanged near its two endpoints. Revolving it in
		\([0,1]\times S^2\) and applying \(F\) gives an embedded sphere
		\(\Gamma_j(x)\).
		
		Parametrize the rounded arc at constant speed on \([0,\pi]\), from
		the first leaf to the last, and denote it by
		\((T_x(s),\vartheta_x(s))\). The corner positions and the lengths
		of the straight segments depend continuously on \(x\), even where
		the maximum in \eqref{eq:caps} changes branch. In arclength
		coordinates each rounded corner is a translate of a fixed smooth
		arc, up to a fixed reflection. The pieces coincide with straight
		segments near their joins. Consequently,
		\[
		(T_x,\vartheta_x)\longrightarrow(T_{x_0},\vartheta_{x_0})
		\quad\text{in }C^m([0,\pi])\quad(x\to x_0,\ m\ge0).
		\]
		In spherical coordinates the embeddings are
		\[
		(s,\phi)\longmapsto F\bigl(T_x(s),\omega(\vartheta_x(s),\phi)\bigr),
		\]
		where \(\omega\) is the standard spherical parametrization.
		Near either pole \(T_x\) is constant and the angular distance
		to the corresponding target pole is \(c_xs\) or \(c_x(\pi-s)\),
		where \(c_x>0\) is the speed. Thus in geodesic coordinates on the
		two spheres the angular map is a dilation up to a fixed orthogonal
		map. This proves \(C^\infty\) continuity also at the poles.
		
		Let \(U_j\) be the image under \(F\) of the revolved squares. We modify
		\(\Omega\) from \eqref{eq:filling} by symmetric difference with the
		regions between the old and rounded arcs, revolved in the collar,
		and denote the resulting side by \(\Omega_j\). These regions depend
		continuously in volume on the positions of the corners.
		Each modified arc has length \(O(a_j)\), each square has area
		\(4a_j^2\), and the Jacobians of the parametrizations are bounded.
		Hence, uniformly in \(x\),
		\[
		|\Gamma\cap U_j|+|\Gamma_j\cap U_j|\le C_Ka_j,\qquad
		\vol(\Omega_j\triangle\Omega)\le C_Ka_j^2 .
		\]
		We choose \(a_j\) small enough that
		\(C_K(a_j+a_j^2)<\min\{1/j,\eta/50\}\).
		The smoothed spheres then satisfy the asserted area bound with
		\(\gamma=\eta/50\). If \(x_k\to x\), smooth convergence of the
		embeddings implies that the normal projection
		\(\Gamma_j(x_k)\to\Gamma_j(x)\) is a diffeomorphism for large \(k\).
		In particular,
		\[
		\Gamma_j(x_k)=\operatorname{graph}_{\Gamma_j(x)}v_k,\qquad
		\|v_k\|_{C^m(\Gamma_j(x))}\longrightarrow0\quad(m\ge0).
		\]
		Since the positive sides converge in volume, these normal graphs
		have the prescribed orientation for all large \(k\). Their signed
		distance functions therefore converge uniformly.
	\end{proof}
	
	\begin{remark}
		For fixed \(j\), the initial spheres \(\Gamma_j(x)\) form a compact
		family in the smooth topology, including all boundary parameters.
		In particular,
		\[
		\sup_{x\in\Delta_K}\|\nabla^m A_{\Gamma_j(x)}\|_{L^\infty}
		\le C_{j,m}\qquad(m\ge0).
		\]
		Over any member of the family, the equation \(v_\tau=\mathcal Q(v)\)
		for a normal graph is uniformly parabolic when \(\|v\|_{C^1}\)
		is sufficiently small. The classical flow remains graphical on a
		short time interval. Along that solution, the linearization of
		\[
		v\longmapsto\bigl(v_\tau-\mathcal Q(v),v(\cdot,0)\bigr)
		\]
		is an isomorphism from \(C^{2+\alpha,1+\alpha/2}\)
		onto \(C^{\alpha,\alpha/2}\times C^{2,\alpha}\) by parabolic Schauder
		theory, for \(0<\alpha<1\). The implicit function theorem then
		gives smooth flows on the same interval for all sufficiently close
		initial spheres. Compactness yields a common smooth existence time
		\(T_j>0\). By Section~\ref{sec:weight}, the level set flows
		\[
		M^{j,x}_\tau=\mathcal F_\tau(\Gamma_j(x)),\qquad \tau\ge0,
		\]
		agree with the classical flows on \([0,T_j)\), are nonfattening,
		and have regular slices consisting of finitely many
		disjoint spheres, possibly none. Proposition~\ref{prop:labels}
		applies for each fixed \(j\).
	\end{remark}
	
	\subsection{Separation of the endpoint leaves and the count}
	For parameters on a boundary face, the initial area away from the
	limiting leaves tends to zero. We first show that at a short positive
	time the components near the end leaves can be separated from those
	that contribute to the limiting multiplicity of \(P\).
	
	\begin{lemma}\label{lem:split}
		Take any \(x_j\in\partial\Delta_K\) with \(x_j\to x\).
		Set \(I_*=\{i:x_i=1/2\}\), \(q=|I_*|\), and
		\(Z=\bigcup_i S(x_i)\). At regular times \(\tau_j\downarrow0\)
		after passing to a subsequence, the flow splits into groups \(F_j,G_j\)
		with the following properties.
		\begin{enumerate}
			\item \(F_j\) is contained in a shrinking neighborhood of \(P\),
			and is empty if \(q=0\). For some fixed \(d>0\), \(G_j\) and its
			entire future miss \(\overline U_d(P)\).
			\item With the horizontal fractions from \eqref{eq:raw} evaluated
			on the boundary,
			\[
			|F_j|\le A\sum_{i\in I_*} \theta_i+o(1).
			\]
			\item The terminal label is zero or \((P,m_P)\), and
			\(m_P A\le |F_j|\).
		\end{enumerate}
	\end{lemma}
	\begin{proof}
		Let \(M^j_\tau=M^{j,x_j}_\tau\), with Brakke measure \(\mu^j_\tau\).
		We take distances in the fixed isometric embedding and put
		\(d_j=\max_i d_{\mathcal H}(S(t_i),S(x_i))\). By
		\eqref{eq:retract}, \(d_j\to0\). Let \(b_j\) be the combined area
		of the joining cylinders and modified patches. By \eqref{eq:smallbridge}
		and the smoothing estimate in the proof of Lemma~\ref{lem:family},
		\(b_j\to0\). We set \(r_j=2d_j+b_j^{1/8}+1/j\). After passing to a
		subsequence, \(r_j\downarrow0\) and
		\[
		\mu^j_0(M\setminus N_{r_j}(Z))=o(r_j^4).
		\]
		Indeed, the unmodified leaf pieces are contained in \(N_{r_j}(Z)\),
		and \(b_j\le r_j^8\). The set \(\mathcal R_j\) of regular times has
		full measure, so we may choose
		\[
		\tau_j\in\mathcal R_j\cap[r_j^4,2r_j^4]
		\]
		and pass to a subsequence with \(\tau_j\downarrow0\).
		If some \(p_j\in M^j_{\tau_j}\) has extrinsic distance at least
		\(2r_j\) from \(Z\), the triangle inequality gives
		\[
		|\iota(y)-\iota(p_j)|\ge r_j\qquad(y\in N_{r_j}(Z)).
		\]
		At the regular point \((p_j,\tau_j)\), apply \eqref{eq:gauss-clear}
		with backward time \(\tau_j\). The preceding distance bound gives
		\[
		1\le
		\frac{e^{2Cr_j^4}}{4\pi r_j^4}
		\left(
		KA\,e^{-1/(8r_j^2)}
		+\mu^j_0\bigl(M\setminus N_{r_j}(Z)\bigr)
		\right)
		=o(1).
		\]
		This contradiction gives \(M^j_{\tau_j}\subset N_{2r_j}(Z)\)
		for all sufficiently large \(j\).
		The distinct leaves in \(Z\) are compact and disjoint. For large \(j\),
		their \(2r_j\)-neighborhoods are pairwise disjoint. Let \(F_j\) be
		the union of the components lying in the neighborhood of the central
		leaf, with \(F_j=\varnothing\) if \(q=0\), and let \(G_j\) be the
		union of the remaining components. If a noncentral leaf occurs,
		choose \(0<d<r_0\min_{i\notin I_*}|2x_i-1|\). Otherwise set \(d=r_0/2\).
		It follows that
		\[
		\max_{F_j}|z|=o(1)\ \text{when }F_j\ne\varnothing,\qquad
		G_j\cap\overline U_d(P)=\varnothing .
		\]
		The same avoidance holds for the future of \(G_j\) by
		\eqref{eq:barrier}.
		
		We choose a smooth function \(0\le\psi\le1\) equal to one near \(P\)
		and zero near every noncentral leaf of \(Z\). By integrated first
		variation and Cauchy--Schwarz, using \eqref{eq:flow-identity} and
		\(\mu_0^j(M)\le KA\),
		\[
		|F_j|\le\mu^j_{\tau_j}(\psi)
		\le\mu^j_0(\psi)+\|\nabla\psi\|_\infty KA\sqrt{\tau_j}
		\le\sum_{i\in I_*} \theta_i a(t_i)+o(1).
		\]
		Since \(a(t_i)\to A\) for \(i\in I_*\), this proves the second
		assertion. Every \(Q\in\mathcal P\) meets \(P\), so
		\(|Q\cap U_d(P)|>0\). Equations~\eqref{eq:barrier} and
		\eqref{eq:exclude} give \(m_Q(G_j)=0\). For \(F_j\),
		\eqref{eq:nocross} applies with the uniform area bound
		\(\Lambda=KA\). Thus \eqref{eq:add} gives, for all large \(j\),
		\[
		m_Q(\Gamma_j(x_j))=m_Q(F_j)=0\ (Q\in\mathcal P\setminus\{P\}),
		\quad m_P(\Gamma_j(x_j))A=m_P(F_j)A\le |F_j| .
		\]
	\end{proof}
	
	\begin{proposition}[Face data]\label{prop:faces}
		For large \(j\) put \(w=w(\ell(\Gamma_j))\) and
		\(\sigma=\sigma_D(\Gamma_j)\).
		The vertices of \(E_1\) have weight zero and opposite signs.
		For \(1\le r<K\), the two faces \(E_r\) and \(F_{2,r+1}\)
		of \(E_{r+1}\) have weight at most \(r\). Where the weight is \(r\),
		the sign on \(F_{\ell,m}\) for either of these two faces is
		\begin{equation}\label{eq:sign}
			2\big((K-m+r\beta_D)\bmod 2\big)-1 .
		\end{equation}
		Every other codimension-one face of \(E_{r+1}\) has weight at most
		\(r-1\).
	\end{proposition}
	\begin{proof}
		For a fixed face, let \(x_j\) be any sequence of points on that
		face. After passing to a subsequence we may assume \(x_j\to x\)
		and apply Lemma~\ref{lem:split}. By \eqref{eq:rank},
		\begin{equation}\label{eq:effective}
			w(x_j)=m_P(\Gamma_j(x_j))\le |F_j|/A
			\le\sum_{i\in I_*}\theta_i+o(1)\le q+o(1).
		\end{equation}
		On \(F_{\ell,m}\) at most the \(r=m-\ell+1\) free coordinates can
		converge to \(1/2\), so \(q\le r\). Since \(w\) takes integer values,
		\eqref{eq:effective} gives \(w(x_j)\le r\) eventually. If
		\(w(x_j)=r\) along a subsequence, then
		\[
		q=r,\quad x_i=1/2\ \ (\ell\le i\le m),\qquad
		0\le |F_j|-m_P(F_j) A=o(1).
		\]
		All noncentral limiting leaves are end leaves, on which \(|z|=r_0\).
		Since \(D\) is compact, lies strictly between the end leaves and
		is disjoint from \(P\), we may rechoose \(d\) and fix \(\rho\) so that
		\[
		0<\rho<\min_D|z|\le\max_D|z|<d<r_0 .
		\]
		At time \(\tau_j\), the components of \(G_j\) lie in shrinking
		neighborhoods of the end leaves. Hence \(G_j\) misses
		\(\overline U_d(P)\) for all large \(j\).
		We fix \(\epsilon\) as in Lemma~\ref{lem:escape} for \(\Lambda=KA\)
		and this \(\rho\). For all large \(j\),
		\[
		F_j\subset U_\epsilon(P),\qquad |F_j|\le KA,\qquad
		0\le |F_j|-m_P(F_j)A<A/2 .
		\]
		By \eqref{eq:barrier} and \eqref{eq:noleave}, respectively,
		\[
		\mathcal F_s(G_j)\cap\overline U_d(P)=\varnothing,\qquad
		\mathcal F_s(F_j)\subset U_\rho(P)
		\qquad(s\ge0).
		\]
		Since \(D\subset U_d(P)\setminus\overline U_\rho(P)\),
		\eqref{eq:finite-restart} gives
		\[
		M^j_{\tau_j+s}\cap D
		=\bigl(\mathcal F_s(F_j)\sqcup\mathcal F_s(G_j)\bigr)\cap D
		=\varnothing\qquad(s\ge0).
		\]
		The level set function is continuous and nonzero on
		\(D\times[\tau_j,\infty)\). This set is connected, so
		\(\mathbf1_{\Omega_j(\tau_j)}|_D=(1+\sigma(x_j))/2\).
		On \(D\), the indicators of the lower, central and upper balls
		\(B(t_i)\) eventually equal \(0,\beta_D,1\), respectively.
		Indeed \(D\) is compact and disjoint from the limiting boundary
		of each ball. Thus the first sum in \eqref{eq:filling} has
		constant value \(c_D=(K-m+r\beta_D)\bmod2\) on \(D\).
		By \eqref{eq:phasechange}, \eqref{eq:smallbridge}, and the volume
		bound for smoothing in Lemma~\ref{lem:family},
		\[
		\begin{aligned}
			\vol(D)\left|\frac{1+\sigma(x_j)}{2}-c_D\right|
			&\le\vol(\Omega_j(\tau_j)\triangle\Omega_j(0))
			+\|\mathbf1_{\Omega_j(0)}-c_D\|_{L^1(D)}\\
			&\le KA\sqrt{\tau_j}+C_I K/L_j+1/j\longrightarrow0 .
		\end{aligned}
		\]
		Since \(D\) has positive volume and both indicator values lie in
		\(\{0,1\}\), they agree for large \(j\), proving \eqref{eq:sign}.
		The two faces have the same \(r\) and their values of \(m\) differ
		by one, so the signs are opposite. At either vertex of \(E_1\),
		\(q=0\) and \(F_j=\varnothing\). The barrier \eqref{eq:barrier}
		keeps \(G_j\) disjoint from \(D\) after the restart. The same
		calculation gives the two values \((K-1)\bmod2\) and \(K\bmod2\)
		for the phase indicator.
		
		Finally, on a collision face of \(E_{r+1}\) two consecutive free
		coordinates, \(x_i\) and \(x_{i+1}\), agree. If their common limit
		differs from \(1/2\), then \(q\le r-1\). Otherwise, by \eqref{eq:caps}
		and \eqref{eq:retract},
		\[
		h_i=e^{-L_j\delta_j}\to1,\qquad
		v=\max(h_{i-1},h_{i+1}),\qquad u_i=\frac{9h_i}{10(1+v)} .
		\]
		Here \(i,i+1\in I_*\). In addition, \eqref{eq:caps} implies \(u_k\ge9h_k/20\) for each \(k\), so
		\(u_{i-1}+u_{i+1}\ge9v/20\), including at the end indices. Consequently,
		\[
		\begin{aligned}
			q-\sum_{k\in I_*}\theta_k
			&=\sum_{k\in I_*}(u_{k-1}+u_k)
			\ge 2u_i+u_{i-1}+u_{i+1}\\
			&\ge \frac{9}{5(1+v)}+\frac{9v}{20}-o(1)
			=\frac{27}{20}+\frac{9(1-v)^2}{20(1+v)}-o(1).
		\end{aligned}
		\]
		Since \(q\le r+1\), \eqref{eq:effective} gives
		\(w(x_j)\le r-7/20+o(1)\). Integrality therefore gives
		\(w(x_j)\le r-1\). If any assertion failed for arbitrarily large
		\(j\), a subsequence on one of the finitely many faces would
		contradict the corresponding estimate above.
	\end{proof}
	
	\begin{proof}[Proof of Theorem~\ref{thm:four} in the degenerate case]
		We fix \(j\) as in Proposition~\ref{prop:faces} and take simplicial
		chains with coefficients in \(\mathbb Z_2\). We prove by induction that
		for \(1\le r\le K\), every simplicial \(r\)-chain \(C\) in a
		subdivision of \(\Delta_K\) with \(\partial C=\partial[E_r]\)
		has a point \(x\in\spt C\) with \(w(x)\ge r\).
		
		For \(r=1\), the endpoints \(v_0,v_1\) of \(E_1\) are precisely
		the vertices of odd degree in \(C\). For each connected component
		\(Y\) of \(\spt C\),
		\[
		\#(Y\cap\{v_0,v_1\})\equiv
		\sum_{v\in Y}\deg_C(v)=2\#\{\text{edges of }C\text{ in }Y\}
		\equiv0\pmod 2 ,
		\]
		where the sum runs over vertices. Hence \(v_0\) and \(v_1\) belong
		to the same component \(Y\). If \(w\) vanished on \(Y\), then
		\eqref{eq:weight-usc} would make \(\sigma\) constant on \(Y\),
		contrary to the opposite endpoint signs in Proposition~\ref{prop:faces}.
		
		Suppose the claim holds for \(r<K\). If it fails for \(r+1\), there
		is an \((r+1)\)-chain \(C\) with \(\partial C=\partial[E_{r+1}]\)
		and \(w\le r\) on \(X=\spt C\). By upper semicontinuity,
		\(Y=X\cap\{w=r\}\) is compact. The function \(\sigma|_Y\) is
		locally constant by \eqref{eq:weight-usc}, so its two sign classes
		are compact. We denote the class with the sign prescribed on
		\(F_{2,r+1}\) by \(Y_f\), and the other by \(Y_b\). We set
		\[
		B_1=[E_r],\qquad B_2=\partial[E_{r+1}]+B_1 .
		\]
		Writing \(G_i=E_{r+1}\cap\{x_i=x_{i+1}\}\),
		\[
		B_2=[F_{2,r+1}]+\sum_{i=1}^r[G_i],
		\quad \partial B_2=\partial B_1=\partial[E_r].
		\]
		Thus \(\spt B_1\cap Y_f=\varnothing\) and
		\(\spt B_2\cap Y_b=\varnothing\) by Proposition~\ref{prop:faces}.
		If both classes are nonempty, choose a subdivision of mesh less
		than \(\dist(Y_f,Y_b)\). Then each closed simplex of \(X\) misses
		at least one class. The same conclusion holds without subdivision
		if one class is empty. Let \(X_f\) and \(X_b\) be the subcomplexes
		of \(X\) consisting of closed simplices disjoint from \(Y_f\)
		and \(Y_b\), respectively. We have
		\[
		X=X_f\cup X_b,\qquad
		\operatorname{spt}B_1\subset X_f,\quad
		\operatorname{spt}B_2\subset X_b,\quad
		X_f\cap X_b\cap Y=\varnothing .
		\]
		Indeed, the subdivision restricts to a subdivision of every face, and
		\(\spt B_i\subset\spt\partial C\subset X\) for \(i=1,2\). Assign
		each \((r+1)\)-simplex of \(C\) to one of the subcomplexes
		containing it, and write \(C=C_f+C_b\) accordingly. Since
		\(\partial C=B_1+B_2\), the \(r\)-chain
		\[
		Z=\partial C_f+B_1=\partial C_b+B_2
		\]
		has support in \(X_f\cap X_b\) and satisfies
		\(\partial Z=\partial B_1=\partial[E_r]\).
		By the induction hypothesis, \(Z\) contains a point with \(w\ge r\).
		But \(w\le r\) on \(X\), and \(X_f\cap X_b\) is disjoint from
		\(Y=\{x\in X:w(x)=r\}\). This contradiction proves the induction step.
		
		Taking \(r=K\) and \(C=[\Delta_K]\), we obtain
		\(\max_{\Delta_K}w\ge K\). This contradicts \(w\le K-1\), which
		follows from \eqref{eq:rank} and the area bound in Lemma~\ref{lem:family}.
		The assumption of at most three minimal spheres is therefore impossible.
	\end{proof}
	
	\clearpage
	\appendix
	\section{Multiplicity one at finite-time singularities}\label{app:finite}
	
	\begin{proposition}\label{prop:terminal}
		Let \(0<T<\infty\) and consider the Brakke flow on \(M=(S^3,g)\)
		constructed in Section~\ref{sec:levels}. Suppose that on \([0,T)\)
		its track is the level set track, regular points have one sheet,
		\eqref{eq:singular-size} holds, and each regular time slice is a finite
		union of embedded spheres. Then at each \(p\in M\) every nonzero
		backward tangent flow at \((p,T)\) has multiplicity one and is a
		plane, a shrinking round sphere or a shrinking round cylinder.
	\end{proposition}
	
	On each compact subinterval of \([0,T)\), Section~\ref{sec:levels}
	gives \eqref{eq:transport-q} and \eqref{eq:growth}, including in the
	presence of earlier singularities. We apply the local projection and
	cutoff estimates of Sections~\ref{sec:genus} and~\ref{sec:heat} on
	these intervals. After rescaling at \((p,T)\), we compare the sheet
	heights on a fixed bounded domain of the limiting shrinker by the
	method of Li and Wang~\cite{LWext,LW}. Rotating coordinates allow
	the limiting axis to vary with the rescaling sequence.
	
	\subsection{Rescaling and local curvature estimates}\label{subsec:terminal-rescaling}
	We translate the isometric embedding \(\iota:M\to\R^d\) of
	Section~\ref{sec:levels} so that \(\iota(p)=0\), and identify
	\(T_pM=\R^3\times\{0\}\). For \(t<T\) we set
	\[
	\begin{gathered}
		\sigma=-\log(T-t),\qquad a_\sigma=e^{\sigma/2},\qquad
		\widetilde M_\sigma=a_\sigma\iota(M_t),\\
		\widetilde\mu_\sigma=a_\sigma^2(a_\sigma\iota)_\#\mu_t,\qquad
		d\nu_\sigma=\rho\,d\widetilde\mu_\sigma,\qquad
		\rho(x)=e^{-|x|^2/4}.
	\end{gathered}
	\]
	For \(t\ge T/2\), \eqref{eq:growth} with fixed backward time \(T/4\)
	bounds the original area ratios. A ball meeting \(\widetilde M_\sigma\)
	lies in a ball of twice the radius centered on the surface. Thus
	\begin{equation}\label{eq:terminal-growth}
		\widetilde\mu_\sigma(B_r(x))\le\Lambda r^2
		\qquad(x\in\R^d,\ r>0).
	\end{equation}
	In particular, uniformly for large \(\sigma\),
	\[
	\nu_\sigma(\R^d\setminus B_N)
	\le \Lambda\sum_{k=N}^\infty(k+1)^2e^{-k^2/4}
	\longrightarrow0\qquad(N\to\infty).
	\]
	
	On each regular slice the Euclidean normal velocity is \(\Phi+f\), where
	\[
	\Phi=\HH^E+x^{\perp_E}/2,\qquad
	f=-\operatorname{tr}_{T\widetilde M_\sigma} A_{a_\sigma\iota(M)},
	\qquad |f|\le C a_\sigma^{-1}.
	\]
	For \(\varphi\in C_c^\infty(\R^d)\) or \(\varphi=1\),
	\eqref{eq:transport-q} with \(q=1\) and the rescaled test gives local
	absolute continuity of \(\nu_\sigma(\varphi)\). Since
	\((\nabla\log\rho)^{\perp_E}=-x^{\perp_E}/2\), first variation on
	the regular slices gives, for almost every \(\sigma\),
	\begin{equation}\label{eq:terminal-transport}
		\frac d{d\sigma}\nu_\sigma(\varphi)
		=\int(\nabla\varphi-\varphi\Phi)\cdot(\Phi+f)\,d\nu_\sigma .
	\end{equation}
	With \(F(\sigma)=\nu_\sigma(1)\) and
	\(\mathcal D(\sigma)=\int|\Phi|^2\,d\nu_\sigma\), we obtain
	\[
	F'=-\mathcal D-\int\Phi\cdot f\,d\nu_\sigma
	\le-\tfrac12\mathcal D+Ce^{-\sigma},\qquad
	(F+Ce^{-\sigma})'\le-\tfrac12\mathcal D.
	\]
	Thus \(F\to F_\infty\ge0\), and
	\[
	E(a):=\int_a^\infty\mathcal D(\sigma)\,d\sigma
	\le 2\big(F(a)+Ce^{-a}-F_\infty\big)\longrightarrow0 .
	\]
	We call \(\sigma\) good when its slice is globally regular and
	\(\mathcal D(\sigma)\le1\). Almost every slice is regular, so the
	set of remaining times in \([a,\infty)\) has measure at most \(E(a)\).
	On \([a,a+\ell]\) we have
	\(\int_a^{a+\ell}\int|\Phi+f|^2\,d\nu_\sigma\,d\sigma
	\le C(E(a)+e^{-a})\). By Cauchy--Schwarz in
	\eqref{eq:terminal-transport}, for \(\sigma,\sigma'\in[a,a+\ell]\),
	\begin{equation}\label{eq:terminal-freeze}
		|\nu_\sigma(\varphi)-\nu_{\sigma'}(\varphi)|
		\le C_\ell\|\varphi\|_{C^1}
		\big((E(a)+e^{-a})^{1/2}+E(a)+e^{-a}\big).
	\end{equation}
	
	The uniform Gaussian tail bound extends continuity from smooth compactly
	supported tests to bounded continuous tests and gives weak compactness
	of the orbit closure. Hence
	\[
	\mathcal W=\bigcap_{k\gg1}\overline{\{\nu_\sigma:\sigma\ge k\}}
	\]
	is a nested intersection of nonempty compact connected sets in the
	metrizable weak topology. If \(\sigma_i\to\infty\) and
	\(\nu_{\sigma_i}\rightharpoonup\nu\), then for each \(L<\infty\),
	\[
	\sup_{|s|\le L}|\nu_{\sigma_i+s}(\varphi)-\nu(\varphi)|\longrightarrow0,
	\qquad \spt\nu\subset T_pM.
	\]
	The first assertion follows from \eqref{eq:terminal-freeze} with
	\(a=\sigma_i-L\), and the second follows from the smooth local
	convergence \(a_{\sigma_i}\iota(M)\to T_pM\).
	
	Let \(D_c(x)=cx\). For \(v<0\), the logarithmic time corresponding to
	\(t=T+v a_{\sigma_i}^{-2}\) is \(\sigma_i-\log(-v)\). The ordinary
	rescaling therefore satisfies
	\[
	a_{\sigma_i}^2(a_{\sigma_i}\iota)_\#\mu_{T+va_{\sigma_i}^{-2}}
	=(-v)(D_{\sqrt{-v}})_\#\widetilde\mu_{\sigma_i-\log(-v)}
	\ \rightharpoonup\ \lambda_v:=(-v)(D_{\sqrt{-v}})_\#(\rho^{-1}\nu)
	\]
	locally, with the same limit if \(v_i\to v<0\) replaces \(v\) on the
	left. We use Brakke compactness \cite{Ilm94} as in Section~\ref{sec:levels}.
	Even if a tangent flow \(\mu^*_v\) is identified with
	\(\lambda_v\) only for almost every \(v\), its Brakke
	inequality gives, for \(a<b<0\) and \(\psi\in C_c^\infty(\R^d)\),
	\[
	\mu^*_b(\psi^2)-\mu^*_a(\psi^2)
	\le\int_a^b\!\int |\nabla\psi|^2\,d\mu^*_v\,dv\le C_\psi(b-a).
	\]
	At any \(v<0\) we use this bound on both \([a,v]\) and \([v,b]\),
	with \(a\uparrow v\), \(b\downarrow v\) chosen among the times of
	equality. Continuity of \(\lambda_v\) gives \(\mu^*_v=\lambda_v\).
	For a nonzero backward tangent, \(F_\infty=\nu(1)>0\), so every
	element of \(\mathcal W\) is nonzero.
	
	For \(S=\spt\nu\) and \(L,R<\infty\) we claim
	\begin{equation}\label{eq:terminal-confinement}
		\sup_{\substack{|s|\le L\\x\in\widetilde M_{\sigma_i+s}\cap B_R}}
		\dist(x,S)\longrightarrow0,
	\end{equation}
	where an empty supremum is zero. Otherwise some
	\(x_i\in\widetilde M_{\sigma_i+s_i}\cap B_R\), \(|s_i|\le L\), satisfy
	\(x_i\to x\notin S\). In the ordinary rescaling by \(a_{\sigma_i+s_i}\),
	\eqref{eq:gauss-clear} at \((x_i,-1)\) with backward time \(h>0\)
	has forcing factor \(e^{Ch/a_{\sigma_i+s_i}^2}\to1\). The preceding
	measure convergence and \eqref{eq:terminal-growth} therefore give
	\[
	1\le\frac1{4\pi h}\int e^{-|z-x|^2/(4h)}\,d\lambda_{-1-h}(z).
	\]
	For \(d=\dist(x,S)/2>0\) and all sufficiently small \(h\),
	\(\dist(x,\sqrt{1+h}\,S)\ge d\). Since
	\(\lambda_{-1-h}(B_r(x))\le\Lambda r^2\), the right-hand side is at
	most
	\[
	e^{-d^2/(8h)}\frac1{4\pi h}
	\int e^{-|z-x|^2/(8h)}\,d\lambda_{-1-h}(z)
	\le C\Lambda e^{-d^2/(8h)}\longrightarrow0 .
	\]
	This proves \eqref{eq:terminal-confinement}. Conversely, for \(x\in S\),
	each ball about \(x\) has positive \(\nu\)-mass, so weak convergence
	implies that the slices meet it for all sufficiently large \(i\).
	
	Near \(0\) we write \(\iota(M)=\{(y,b(y))\}\), with \(b(0)=Db(0)=0\).
	The rescaled chart and its metric are
	\[
	\Upsilon_\sigma(y)=(y,b_\sigma(y)),\qquad
	b_\sigma(y)=a_\sigma b(y/a_\sigma),\qquad
	g_\sigma=I+(Db_\sigma)^*Db_\sigma .
	\]
	Taylor's formula gives, for fixed \(R,k,j\) and large \(\sigma\),
	\[
	\|\partial_\sigma^j b_\sigma\|_{C^k(B_{2R})}\le C_{R,k,j}e^{-\sigma/2},
	\qquad
	\|\partial_\sigma^j(g_\sigma-I)\|_{C^k(B_{2R})}\le C_{R,k,j}e^{-\sigma}.
	\]
	Let \(P\) denote orthogonal projection onto \(T_pM\) and put
	\(\widehat M_\sigma=\Upsilon_\sigma^{-1}(\widetilde M_\sigma)\) in
	this chart. We write \(d\widehat\mu_\sigma,A^0,\HH^0,\widehat V\)
	for its Euclidean area, second fundamental form, mean curvature and
	normal velocity. For the parametrization induced by the original
	normal motion, \(P\circ\Upsilon_\sigma=\mathrm{id}\) gives
	\[
	\partial_\sigma y=y/2+\HH^{g_\sigma},\qquad
	\widehat V=(y/2+\HH^{g_\sigma})^{\perp_0},\qquad
	\widehat\Phi=\HH^0+y^{\perp_0}/2 .
	\]
	In a Euclidean geodesic frame on \(\widehat M_\sigma\), the inverse
	induced metrics differ by \(O_R(e^{-\sigma})\) and the Christoffel
	symbols of \(g_\sigma\) are \(O_R(e^{-\sigma})\). Consequently
	\[
	\begin{aligned}
		|\widehat V-\widehat\Phi|
		&=|(\HH^{g_\sigma})^{\perp_0}-\HH^0|
		\le C_R e^{-\sigma}(1+|A^0|),\\
		|\widehat V|
		&=|(P(\Phi+f))^{\perp_0}|\circ\Upsilon_\sigma
		\le|\Phi|\circ\Upsilon_\sigma+C e^{-\sigma/2},
	\end{aligned}
	\]
	since \(P\) takes tangent vectors to tangent vectors.
	
	On a regular slice let \(X(u)=\int_{B_u}|A^E|^2\,d\widetilde\mu_\sigma\).
	For a regular radius \(u\), the portion in \(B_u\) has genus zero.
	If it has \(b_u\) boundary circles, its Euler characteristic satisfies
	\(\chi\ge-b_u\). With \(k_g\) the signed geodesic curvature and
	\(\kappa^E\) the Euclidean curvature of the boundary, Gauss--Bonnet
	and Fenchel's inequality give
	\[
	\begin{aligned}
		X(u)&=\int_{B_u}|\HH^E|^2\,d\widetilde\mu_\sigma
		-4\pi\chi+2\int_{\partial B_u\cap\widetilde M_\sigma}k_g\,d\mathcal H^1\\
		&\le\int_{B_u}|\HH^E|^2\,d\widetilde\mu_\sigma+
		4\int_{\partial B_u\cap\widetilde M_\sigma}|\kappa^E|\,d\mathcal H^1 ,
	\end{aligned}
	\]
	where \(2\pi b_u\le\int|\kappa^E|\,d\mathcal H^1\).
	For \(r=|x|\) and a unit tangent \(e\) to a level curve,
	\[
	|k_g|\,|\nabla_{\widetilde M_\sigma}r|
	=|\nabla^2_{\widetilde M_\sigma}r(e,e)|\le r^{-1}+|A^E|,
	\qquad |\kappa^E|\le |k_g|+|A^E|.
	\]
	We set \(Y=\int_{B_{2R}}|\HH^E|^2\,d\widetilde\mu_\sigma\).
	For \(R\le a<b\le2R\), coarea, \eqref{eq:terminal-growth}, and
	Young's inequality yield
	\[
	\begin{aligned}
		X(a)&\le Y+\frac C{b-a}
		\int_{B_b\setminus B_a}(R^{-1}+|A^E|)\,d\widetilde\mu_\sigma\\
		&\le Y+\tfrac18 X(b)+C\Lambda R^2/(b-a)^2 .
	\end{aligned}
	\]
	With \(r_k=2R-2^{-k}R\), iteration gives
	\[
	X(R)\le \sum_{k=0}^{N-1}8^{-k}(Y+C\Lambda\,4^k)+8^{-N}X(2R).
	\]
	On the fixed smooth slice \(X(2R)<\infty\).
	Since \(|\HH^E|\le|\Phi|+R\) on \(B_{2R}\), we obtain the bound of
	\cite[Theorem~3]{Ilm95},
	\[
	X(R)\le C(Y+\Lambda)\le C_R(1+\mathcal D(\sigma)).
	\]
	
	On each fixed ball \(P\) is uniformly bi-Lipschitz on the tangent
	planes of the rescaled ambient chart. For tangent vectors \(v,w\) to
	\(\widetilde M_\sigma\) in the chart, linearity of \(P\) gives
	\[
	A^0(Pv,Pw)=(P A^E(v,w))^{\perp_0},\qquad
	|A^0|\le C_R|A^E|\circ\Upsilon_\sigma .
	\]
	The area formula gives
	\(d\widehat\mu_\sigma=(1+O_R(e^{-\sigma}))\,d(P_\#\widetilde\mu_\sigma)\)
	locally, with \(\widetilde\mu_\sigma\) restricted to the chart before projection.
	The area ratios thus remain bounded on compact sets. The preceding
	velocity bounds and the estimate for \(X(2R)\) give
	\begin{equation}\label{eq:terminal-curvature}
		\begin{aligned}
			\int_{B_R}(1+|A^0|^2)\,d\widehat\mu_\sigma
			&\le C_R(1+\mathcal D(\sigma)),\\
			\int_{B_R}(|\widehat V|^2+|\widehat\Phi|^2)\,d\widehat\mu_\sigma
			&\le C_R(\mathcal D(\sigma)+e^{-\sigma}).
		\end{aligned}
	\end{equation}
	
	\subsection{Classification of the limiting shrinkers and choice of coordinates}\label{app:shrinkers}
	We apply the slice argument of \cite[Section~4]{Ilm95} at regular times.
	Given \(\nu_{\sigma_i}\rightharpoonup\nu\), we choose regular times
	\(u_i\in[\sigma_i,\sigma_i+1]\) with \(\mathcal D(u_i)\le2E(\sigma_i)\).
	We set \(P_i=\widehat M_{u_i}\), \(d\lambda_i=d\widehat\mu_{u_i}\), and
	\(\lambda=\rho^{-1}\nu\). By \eqref{eq:terminal-freeze},
	\eqref{eq:terminal-confinement}, and \eqref{eq:terminal-curvature}, on
	each fixed ball \(B_R\) we have
	\[
	\lambda_i\rightharpoonup\lambda,\qquad
	\sup_i\int_{P_i\cap B_R}(1+|A^0|^2)\,d\lambda_i<\infty,\qquad
	\int_{P_i\cap B_R}|\HH^0+y^{\perp_0}/2|^2\,d\lambda_i\to0 .
	\]
	Here and below, weak convergence on an open ball is tested against
	continuous functions compactly supported in that ball. In particular,
	the masses of relatively compact sets converge
	whenever their boundaries have zero limiting measure.
	The supports converge locally to \(S=\spt\lambda\), and
	\(\partial P_i\cap B_R=\varnothing\) for large \(i\). By Allard compactness
	\cite{Allard}, a subsequence converges to an integral varifold \(V\) with
	\(\|V\|=\lambda\). For \(Y\in C_c^1(B_R;\R^3)\), first variation gives
	\[
	\int\rho\big(\diver_{P_i}Y-\tfrac12 y\cdot Y\big)\,d\lambda_i
	=-\int\rho\,(\HH^0+y^{\perp_0}/2)\cdot Y\,d\lambda_i\longrightarrow0 .
	\]
	Thus \(V\) is Gaussian stationary. The same calculation applies in an open
	ball to limits of pieces of \(P_i\) whose boundaries miss that ball.
	
	After passage to a subsequence we have
	\[
	|A^0|^2\,d\lambda_i\rightharpoonup\mu_A,\qquad
	Z_\varepsilon=\{x:\mu_A(\{x\})\ge\varepsilon^2\}.
	\]
	The set \(Z_\varepsilon\) is locally finite. For \(x\in S\setminus
	Z_\varepsilon\), we choose \(r>0\) with
	\(\mu_A(\overline B_{2r}(x))<\varepsilon^2\) and \(x_i\in P_i\) with
	\(x_i\to x\). For large \(i\), the area ratio bound gives
	\[
	\int_{B_r(x_i)} |A^0|^2\,d\lambda_i<\varepsilon^2,\qquad
	\frac1r\int_{B_r(x_i)}|A^0|\,d\lambda_i
	\le\frac{\lambda_i(B_r(x_i))^{1/2}}r\,\varepsilon\le C\varepsilon .
	\]
	The area ratio constant here can be fixed independently of \(x\).
	Indeed on any fixed ball the ambient chart is eventually
	\(2\)-Lipschitz, and orthogonal projection does not increase area.
	Thus \eqref{eq:terminal-growth} gives the bound \(4\Lambda\) for
	the projected area divided by the squared radius. We apply
	\cite[Lemma~2.1]{SimonGraph}, including its last assertion,
	with parameter \(C'\varepsilon\), \(C'>\max(C,1)\), truncating at a
	larger regular radius if necessary. Choose a transverse radius
	\(r_i\in(r/4,r/2)\) avoiding the exceptional patches \(Q_{ij}\).
	Such radii exist by the diameter estimate below and Sard's theorem.
	The lemma decomposes \(P_i\cap\overline B_{r_i}(x_i)\) into disjoint
	disks \(D_{ia}\). Their number is uniformly bounded. Outside the patches
	each disk is one graph of slope \(o_\varepsilon(1)\), and
	\[
	\sum_j\operatorname{diam}Q_{ij}=o_\varepsilon(r),\qquad
	\sum_j\lambda_i(Q_{ij})
	\le C\sum_j(\operatorname{diam}Q_{ij})^2=o_\varepsilon(r^2).
	\]
	Here the small factors tend to zero as \(\varepsilon\downarrow0\).
	The disk boundaries miss \(B_{r/8}(x)\). After passing to a common
	subsequence we may fix the number of disks and take their varifold
	limits \(V_a\) there. The local mass and first variation bounds
	apply to each disk, and \(V=\sum_a V_a\) in \(B_{r/8}(x)\).
	For \(z\in\spt V_a\cap B_{r/16}(x)\), the graph and patch bounds
	and the local first variation above give
	\[
	\frac{\|V_a\|(B_{r/16}(z))}{\pi(r/16)^2}\le1+o_\varepsilon(1),
	\qquad |\HH_{V_a}(y)|\le |y|/2 .
	\]
	We first choose \(\varepsilon\) small in terms of the area ratio bound
	and then \(r\) small in terms of \(x\). Allard regularity and the
	shrinker equation give a smooth graph of multiplicity one near \(z\).
	
	For two distinct disks in the cutting ball, let \(E_{ia},E_{ib}\) be
	the sides of the respective disks which do not contain the other disk.
	The disks are connected and separate the ball, so
	\(E_{ia}\cap E_{ib}=\varnothing\). Local perimeter compactness and
	\cite[Theorem~3.3]{WhiteMod} give, after extraction in \(B_{r/8}(x)\),
	\[
	\begin{gathered}
		\ind_{E_{ia}}\to\ind_{E_a},\qquad \ind_{E_{ib}}\to\ind_{E_b}
		\quad\text{in }L^1_{\rm loc},\qquad |E_a\cap E_b|=0,\\
		\partial[E_a]=[V_a],\qquad\partial[E_b]=[V_b]\quad(\bmod\,2).
	\end{gathered}
	\]
	Indeed the boundaries converge locally in flat norm by volume convergence,
	and the disk first variations are locally bounded by the curvature and
	area bounds. Near a common support point each limiting indicator has a
	jump across a single smooth graph and is constant on each side.
	The two occupied sides are disjoint up to a null set. The graphs
	are therefore ordered, and contact implies local coincidence by the
	strong maximum principle. This proves smooth embeddedness off
	\(Z_\varepsilon\).
	
	We fix \(q\in S\cap Z_\varepsilon\) and take \(\overline B_{2b}(q)\)
	disjoint from the remaining exceptional points. On the smooth punctured
	surface let \(\Pi\) denote tangent projection. Tangential first variation
	gives locally constant multiplicity. For each matrix entry,
	\[
	\int\langle\nabla_S\Pi^{ab},Y\rangle\,d\lambda
	=-\int\Pi^{ab}(\diver_S Y+\HH\cdot Y)\,d\lambda ,
	\qquad Y\in C_c^1(B_b(q)\setminus\{q\};\R^3).
	\]
	The same identity holds on \(P_i\). Its right side converges by varifold
	convergence and the \(L^2\) defect estimate. On its left side
	\(|\nabla_{P_i}\Pi_i|^2=2|A^0|^2\), so
	\[
	\left|\int\langle\nabla_S\Pi^{ab},Y\rangle\,d\lambda\right|
	\le \Big(2\sup_i\int_{B_{2b}(q)}|A^0|^2\,d\lambda_i\Big)^{1/2}
	\|Y\|_{L^2(\lambda)} .
	\]
	By duality and exhaustion, \(\int_{(S\cap B_b(q))\setminus\{q\}}
	|A_S|^2\,d\mu_S<\infty\), since \(d\mu_S\le d\lambda\) on the smooth part.
	
	Let \(\chi_r\) vanish on \(B_r(q)\), equal one outside \(B_{2r}(q)\)
	and satisfy \(|d\chi_r|\le C/r\). For the reduced surface,
	\[
	\int_{S\cap B_{2r}(q)}|d\chi_r|\,d\mu_S
	\le Cr^{-1}\lambda(B_{2r}(q))\le Cr .
	\]
	Consequently its Gaussian first variation vanishes across \(q\).
	Monotonicity gives positive density at \(q\) by comparison with balls
	centered at nearby regular points. Its tangent cones are stationary and
	integral. For \(S_r=(S-q)/r\) and \(0<a<b'<\infty\),
	\[
	\int_{S_r\cap(B_{b'}\setminus B_a)}|A_{S_r}|^2\,d\mu_{S_r}
	=\int_{S\cap(B_{rb'}(q)\setminus B_{ra}(q))}|A_S|^2\,d\mu_S
	\longrightarrow0,\qquad
	\HH_{S_r}(z)=-\tfrac r2(q+rz)^\perp .
	\]
	If the curvatures were unbounded on a compact subannulus, we could
	choose \(r_i\downarrow0\) and maximize \(|A_{S_{r_i}}|\) times the
	distance to the boundary of a slightly larger annulus. At a maximizer
	\(z_i\), we write \(k_i=|A_{S_{r_i}}(z_i)|\) and let \(d_i\) be that
	distance. Then \(k_i d_i\to\infty\), and on
	\(\Gamma_i=k_i(S_{r_i}-z_i)\) we have
	\[
	|A_{\Gamma_i}(0)|=1,\qquad
	\sup_{\Gamma_i\cap B_{k_id_i/2}}|A_{\Gamma_i}|\le2,\qquad
	\int_{\Gamma_i\cap B_1}|A_{\Gamma_i}|^2\,d\mu_{\Gamma_i}\to0 .
	\]
	The curvature bound permits a graph patch of fixed radius through the
	origin by lifting radial segments in its tangent plane. Interior
	elliptic estimates for the rescaled shrinker equation give smooth
	compactness of this patch, contradicting the last display. The resulting
	curvature bounds on compact subannuli, the graph estimates and the area
	bound give smooth subsequential convergence there, allowing several
	sheets. Each limiting sheet is flat.
	
	Every tangent cone of the reduced surface at \(q\) is supported on
	a plane with some positive integer weight. Indeed, the limiting
	sheets are flat, and distinct planes through the origin would
	intersect transversely away from the vertex, which is incompatible
	with smooth local convergence of embedded surfaces there.
	Put \(d(y)=|y-q|\). We have
	\[
	|\nabla_S d|\longrightarrow1\qquad(y\to q).
	\]
	Otherwise, rescaling by the distances to \(q\) of a violating
	sequence and extracting a smoothly converging subsequence on a
	fixed annulus would contradict the fact that the radial direction
	is tangent to the limiting plane. This does not require uniqueness
	of the plane. Choose \(\delta>0\) small enough that
	\(|\nabla_S d|\ge1/2\) for \(0<d<\delta\).
	The map \(d:S\cap\{0<d<\delta\}\to(0,\delta)\) is a proper
	submersion, since each closed subannulus is compact on the surface.
	The flow of \(\nabla_S d/|\nabla_S d|^2\) identifies this punctured
	surface with the product of any radial level and \((0,\delta)\).
	Each level is a compact one-manifold without boundary. Thus each
	connected component \(U\) of the punctured surface, which we call
	an end at \(q\), meets each such level in exactly one circle.
	
	Fix \(0<a<1\) and any sequence \(r_i\downarrow0\). Pass to a
	subsequence with smooth, possibly multi-sheeted convergence to a
	plane \(P\) on compact subannuli of \(a/4<|y|<4\). On the portion
	of \(S_{r_i}\) in \(a/3<|y|<3\) projecting orthogonally to
	\(\{z\in P:a/2<|z|<2\}\), this projection is a proper local
	diffeomorphism for large \(i\). Indeed, the slopes tend to zero
	and the radial boundary spheres project outside the base annulus.
	It is therefore a finite covering. Ordering the preimages by
	signed height over \(P\) gives global single-valued graphs.
	On each graph the distance to the origin increases strictly along
	each radial ray of the base, with radial derivative tending to one.
	Consequently each sheet cuts every sphere of radius in \([a,1]\)
	in one circle. The entire part of the rescaled surface in this radial range
	lies in the projected region by the uniform height bound. Thus
	each end contributes exactly one sheet there. The resulting area
	ratio limit is the same on every such subsequence. Hence
	\[
	\frac{\mu_U(B_r(q)\setminus B_{ar}(q))}{\pi r^2}\to1-a^2,\qquad
	\frac{\mu_U(B_{ar}(q))}{\pi r^2}\le Ca^2 .
	\]
	As \(a\downarrow0\) we obtain density one at \(q\) for each end.
	The cutoff estimate above applies to \(U\). Allard regularity extends
	each end smoothly across \(q\). Two distinct ends would then touch
	at \(q\) with one on one side of the other, since they are disjoint
	off \(q\). The strong maximum principle rules this out.
	Thus \(S\) is a smooth properly embedded shrinker.
	
	A closed curve in \(\R^3\) bounds a singular \(2\)-chain modulo two,
	so its mod-two intersection
	with \(S\) vanishes. In particular \(S\) is two-sided. The Frankel
	theorem \cite[Corollary~0.3]{CMfrankel} in arbitrarily large balls
	gives connectedness. To determine the genus, suppose two loops in \(S\)
	cross once. We apply the projection argument of Section~\ref{sec:genus}
	in a relatively compact connected smooth domain \(\Omega\subset S\)
	containing both annuli of parallel loops. We define the tube on a larger
	domain. For the graphical portion \(G_i\) and projected count \(N_i\)
	of that argument, coarea and the local curvature bound give
	\[
	\mathcal H^1(\partial G_i\cap\pi^{-1}(\Omega))=o(1),\qquad
	|DN_i|(\Omega)=o(1),\qquad
	\|N_i-m\|_{L^1(\Omega)}=o(1),
	\]
	where \(m\) is the weight of \(S\). The tangent-plane cutoff equals
	one near the tangent planes above \(\overline\Omega\), and tests for
	\(DN_i\) have compact support in \(\Omega\). The last bound follows
	from the area formula and the \(BV\) Poincar\'e inequality as in
	Section~\ref{sec:genus}. We choose parallel loops avoiding the
	projected boundary with \(N_i=m\) on each. Their top lifts meet
	transversely once. Under the inverse chart and rescaling they lie
	on the same component of the original regular slice, since they
	meet. This contradicts \(H_1(S^2;\Zp)=0\).
	Every pair of closed curves in \(S\) lies in a compact connected
	orientable subsurface. Positive genus of that subsurface would give
	two embedded curves crossing transversely once, which we just
	excluded. On a compact orientable surface of genus zero the
	mod-two intersection pairing is identically zero, since the
	boundary circles generate its first homology. This verifies the
	intersection hypothesis of \cite[Theorem~2]{Brendle}. Thus, up to
	rotation,
	\[
	S\in\{\R^2,\ \mathbb S^1(\sqrt2)\times\R,\ \mathbb S^2(2)\},
	\qquad \nu=m\rho\,d\mu_S,\qquad
	m\int_S\rho\,d\mu_S=\lim_{\sigma\to\infty}F(\sigma)>0 .
	\]
	The three positive Gaussian areas bound \(m\) uniformly. The rotation
	orbits of the finitely many weighted models are compact and pairwise
	disjoint. Since \(\mathcal W\) is connected, every limit has the same
	model type and multiplicity.
	
	\smallskip
	\noindent\emph{The minimal case used in Section~\ref{sec:genus}.}
	Here we take \(F_i\) to be the regular slices chosen in the proof
	of Lemma~\ref{lem:weightlimit}, or the nonempty comparison slices
	in the proof of Lemma~\ref{lem:unstabletrap}. For these sequences
	the estimates preceding the application of \cite[Theorem~2.8]{MS}
	give uniform quadratic area ratios and
	\[
	\sup_i\int_{F_i}(1+|A^M|^2)\,d\mu_g<\infty,\qquad
	\int_{F_i}|\HH^M|^2\,d\mu_g\to0 .
	\]
	In the fixed isometric embedding, Allard compactness gives a varifold
	limit. For \(Y\) tangent to \(M\),
	\[
	\left|\int_{F_i}\diver_{F_i}Y\,d\mu_g\right|
	\le\|\HH^M\|_{L^2(F_i)}\|Y\|_{L^2(F_i)}\to0,\qquad
	\HH^E_{F_i}=\HH^M_{F_i}+\operatorname{tr}_{TF_i} A_{\iota(M)} .
	\]
	The same assertions hold on pieces away from their boundaries. The
	ambient trace passes to the limit by varifold convergence and is
	bounded. In normal coordinates on \(B_{2r}\),
	\[
	g_{ab}=\delta_{ab}+O(r^2),\qquad \Gamma^c_{ab}=O(r),\qquad
	\int |A^0|^2\,d\mu^0\le C\int (|A^M|^2+r^2)\,d\mu_g .
	\]
	The disk decomposition thus applies away from finitely many
	concentration points. The change to the isometric embedding changes
	area and ball radii by factors \(1+O(r^2)\) in the local area bounds.
	Allard regularity, the disjoint sides of the disks, and the minimal
	surface equation give smooth embedded support there. In the projection
	identity for \(\Pi^{ab}\) we now use \(\HH^E_{F_i}\) from the preceding
	display. Its first term tends to zero in \(L^2\), and its second term
	passes to the limit. The same duality estimate gives finite total
	squared curvature on each reduced punctured neighborhood. The rescaled
	normal-coordinate metrics converge smoothly to the Euclidean metric
	on fixed balls, so the annular estimates and the density-one extension
	of each end apply as above. The support in \(M\) is therefore a compact
	smooth embedded minimal surface with finitely many disjoint components.
	
	\smallskip
	\noindent\emph{Rotating coordinates.}
	Let \(\Sigma\) represent the model determined by \(\mathcal W\).
	For \(R\in SO(3)\) we set
	\[
	\omega(R)=m\rho\,d\sigma_{R\Sigma},\qquad
	H=\{R\in SO(3):R\Sigma=\Sigma\}.
	\]
	We identify \(T_pM\) with \(\R^3\) as above. Let \(d\) induce weak
	convergence on the compact family of measures under consideration.
	For each sufficiently large integer \(n\), we choose \(\omega_n\in\mathcal W\)
	with \(d(\nu_n,\omega_n)=d(\nu_n,\mathcal W)\). By the definition
	of \(\mathcal W\) and \eqref{eq:terminal-freeze},
	\[
	d(\nu_n,\mathcal W)\to0,\qquad
	d(\omega_n,\omega_{n+1})
	\le d(\omega_n,\nu_n)+d(\nu_n,\nu_{n+1})+d(\nu_{n+1},\omega_{n+1})\to0.
	\]
	The map \(RH\mapsto\omega(R)\) is a homeomorphism onto its orbit.
	For a bi-invariant distance on \(SO(3)\), we may therefore choose
	successive lifts \(\omega(R_n)=\omega_n\) such that
	\[
	d_{SO(3)}(R_n,R_{n+1})=d_{SO(3)/H}(R_nH,R_{n+1}H)\to0.
	\]
	We set \(A_n=\log(R_n^{-1}R_{n+1})\) and choose a smooth
	\(\vartheta:[0,1]\to[0,1]\) equal to zero near zero and to one near one.
	Then \(A_n\to0\), and for \(n\le\sigma\le n+1\) we have
	\[
	R(\sigma)=R_n\exp\!\big(\vartheta(\sigma-n)A_n\big),\qquad
	K(\sigma)=-R(\sigma)^{-1}R'(\sigma)=-\vartheta'(\sigma-n)A_n\to0 .
	\]
	
	In the coordinates \(X=R(\sigma)^{-1}y\), we write \(M^\circ_\sigma\)
	for the rotated projected slice and \(G_\sigma=R(\sigma)^*g_\sigma\).
	Its velocity modulo tangent vectors is
	\[
	\partial_\sigma X
	=R(\sigma)^{-1}\partial_\sigma y+K(\sigma)X
	=\HH^{G_\sigma}+X/2+K(\sigma)X .
	\]
	Uniformly for \(\sigma\in[n,n+1]\), \eqref{eq:terminal-freeze} gives
	\(d(\nu_\sigma,\omega_n)=o(1)\), and \(R_n^{-1}R(\sigma)\to I\).
	After projection and rotation we obtain, for each fixed \(r>0\),
	\[
	(R(\sigma)^{-1})_\#d\widehat\mu_\sigma
	\rightharpoonup m\,d\sigma_\Sigma
	\quad\text{against }C_c(B_r),\qquad
	\sup_{X\in M^\circ_\sigma\cap B_r}\dist(X,\Sigma)\to0 .
	\]
	Here the projected area correction is \(1+O_r(e^{-\sigma})\) on the
	regular part, which has full slice measure even at exceptional times.
	The support assertion follows from \eqref{eq:terminal-confinement}
	along any subsequence on which the rotations converge.
	
	Let \(\mathcal T\) be the good times defined after
	\eqref{eq:terminal-transport}, and let \(\tau_j\in\mathcal T\) tend
	to infinity. We write
	\[
	M_{j,s}=M^\circ_{\tau_j+s},\qquad G_{j,s}=G_{\tau_j+s},\qquad
	K_{j,s}=K(\tau_j+s).
	\]
	For fixed \(r,\ell\), the additional normal speed is bounded by
	\(\sup_{B_r\times[0,\ell]}|K_{j,s}X|\le
	r\sup_{0\le s\le\ell}|K_{j,s}|=o(1)\).
	Thus \eqref{eq:terminal-curvature} gives the spacetime bounds below
	and the initial bounds follow from \(\mathcal D(\tau_j)\le1\).
	The coordinate changes are locally Lipschitz in parabolic distance
	on each fixed slab, so \eqref{eq:singular-size} holds there as well.
	
	\subsection{Separation of sheets and multiplicity one}
	
	Let \(I=[0,\ell]\) and let \(D\Subset D_0\Subset D_1\Subset D_2\)
	be connected smooth domains with compact closure in \(\Sigma\).
	If \(\Sigma\) is a sphere, we also allow all four domains to equal
	\(\Sigma\). For the induced metric \(g\) and \(\rho=e^{-|x|^2/4}\), we set
	\[
	d\gamma=\rho\,d\sigma_\Sigma,\qquad
	\diver_\gamma Y=\rho^{-1}\diver(\rho Y),\qquad
	L=\diver_\gamma\nabla+V,\qquad V=|A_\Sigma|^2+1/2 .
	\]
	Fix \(0<r_0<1/4\). In the closed Euclidean normal collar
	\(\Psi(x,z)=x+zn(x)\) over \(\overline D_2\), with
	\(|z|\le r_0\), let \(\pi(\Psi(x,z))=x\) and put
	\[
	W_j(x,s)=\operatorname{diam}\{z\in[-r_0,r_0]:\Psi(x,z)\in M_{j,s}\},
	\qquad \operatorname{diam}\varnothing=0 .
	\]
	The track is closed, its singular set has zero parabolic
	\(\mathcal H^2\)-measure, and the slices are regular at \(s=0\)
	and for almost every \(s\in I\). On the regular track the
	\(G_{j,s}\)-normal velocity is
	\(\HH^{G_{j,s}}+(X/2+K_{j,s}X)^{\perp_{G_{j,s}}}\).
	Uniformly in \(s\), \(G_{j,s}\to g_{\rm Eucl}\) smoothly in space
	on compact sets and \(K_{j,s}\to0\).
	Let \(V_j,A_j,\HH_j^0\) denote the Euclidean normal velocity,
	second fundamental form and mean curvature vector, and put
	\(\Phi_j^0=\HH_j^0+X^\perp/2\).
	On compact subcollars the heights converge uniformly to zero, and
	against each continuous test compactly supported in the open collar
	the Euclidean area measures \(d\mu_{j,s}\) converge to
	\(m\,d\sigma_\Sigma\), uniformly in \(s\). With \(d\lambda_j=d\mu_{j,s}\,ds\),
	\eqref{eq:terminal-curvature} gives the local estimates
	\[
	\iint (|V_j|^2+|\Phi_j^0|^2)\,d\lambda_j=o(1),\qquad
	\iint (1+|A_j|^2)\,d\lambda_j\le C_\ell,\qquad
	\int(1+|A_j|^2+|V_j|^2+|\Phi_j^0|^2)\,d\mu_{j,0}\le C .
	\]
	
	\begin{lemma}\label{lem:finitegraph}
		Suppose \(m\ge2\). After passing to a subsequence there are
		relatively open \(\mathcal U_j\subset Q_0=\overline D_0\times I\) and smooth
		\(0\le\xi_j\le1\) on \(Q_0\) with relative support compactly
		contained in \(\mathcal U_j\), satisfying
		\[
		(\xi_j)_s=\diver_\gamma J_j+E_j,\qquad
		\|1-\xi_j\|_1+\|\nabla\xi_j\|_2+\|J_j\|_2+\|E_j\|_1=o(1).
		\]
		On \(\mathcal U_j\) the difference \(w_j=h_j^+-h_j^-\) of two smooth
		selected heights satisfies \(0<w_j\le W_j\) and
		\[
		(w_j)_s=\diver_\gamma(a_j\,dw_j)
		+\langle\beta_j,\nabla w_j\rangle+c_jw_j,\qquad
		\|a_j-g^{-1}\|_\infty+\|\beta_j\|_2+\|c_j-V\|_2=o(1).
		\]
		Here \(a_j\) is symmetric and uniformly elliptic. The norms use
		\(d\gamma\,ds\) on \(Q_0\) for the cutoff and on \(\mathcal U_j\) for the
		coefficients. At \(s=0\), outside a subset of \(D_0\) of area
		\(o(1)\), we have \(\xi_j=1\) and \(w_j=W_j\).
	\end{lemma}
	
	\begin{proof}
		On \(\overline D_2\), the measures \(d\gamma\) and \(d\sigma_\Sigma\)
		are uniformly equivalent.
		
		\smallskip
		\noindent\emph{Tilt and angular energy.}
		On a regular slice \(M=M_{j,s}\), let \(\alpha\) be the angle between
		its normal line and \(n\). We choose a nonnegative cutoff \(\eta\)
		compactly supported in the collar and equal to one on \(M\) over
		\(\overline D_1\). Uniform confinement keeps the slices away from the
		two normal end faces. Since \(|\nabla_M z|=\sin\alpha\) and
		\(|\Delta_M z|\le C(1+|\Phi_j^0|)\) on the support, \eqref{eq:weaktilt} gives
		\[
		\int_M\eta\sin^2\alpha\,d\mu_{j,s}
		=-\int_M z\big(\langle\nabla_M\eta,\nabla_M z\rangle+
		\eta\Delta_M z\big)\,d\mu_{j,s}
		\le C\sup_{M\cap\spt\eta}|z|\int_{M\cap\spt\eta}(1+|\Phi_j^0|)\,d\mu_{j,s}.
		\]
		The right side tends to zero in \(L^1(I)\) and at \(s=0\).
		The same estimate holds on every compact subcollar.
		
		We fix \(0<\delta<1/4\) and use \(e_\delta,\gamma_\delta\) and the primitive
		\(\beta_\delta\) of Lemma~\ref{lem:angle-surface-energy}.
		On the oriented normal double cover let \(N\) be the normal in an adapted
		frame. Both \(\gamma_\delta\) and \(\beta_\delta\) vanish at the poles.
		The tilt estimate and the local mass bound imply
		\(\|\gamma_\delta(N)\|_{L^2(d\lambda_j)}+
		\||\beta_\delta|(N)\|_{L^2(d\lambda_j)}=o(1)\) on compact patches.
		For a nonnegative partition of unity on these patches, the Stokes identity
		and \eqref{eq:angle-frame-errors} therefore give, for each member \(\eta\),
		\[
		\left|\iint\eta\,\gamma_\delta(N)\det A_j\,d\lambda_j\right|
		\le C_\ell\bar\gamma_\delta+o(1),\qquad
		\bar\gamma_\delta=\frac1{4\pi}\int_{\mathbb S^2}\gamma_\delta\,d\omega.
		\]
		Indeed the terms involving \(d\eta\) and the frame derivatives are
		bounded by \(C\|1+|A_j|\|_2
		(\||\beta_\delta|(N)\|_2+\|\gamma_\delta(N)\|_2)\).
		The factor \(1/2\) accounts for the double cover. On the same patches,
		\[
		\iint\gamma_\delta(N)|\HH_j^0|^2\,d\lambda_j
		\le 2\|\gamma_\delta\|_\infty\iint|\Phi_j^0|^2\,d\lambda_j
		+C\iint\gamma_\delta(N)\,d\lambda_j=o(1).
		\]
		The identity \(|A_j|^2=|\HH_j^0|^2-2\det A_j\) and
		\eqref{eq:angle-sphere-energy} now yield
		\[
		\limsup_{j\to\infty}\iint_{\pi^{-1}(D_1)}
		|\nabla_M e_\delta|^2\,d\lambda_j
		\le C_\ell\bar\gamma_\delta\le C_\ell/|\log\delta|.
		\]
		
		\smallskip
		\noindent\emph{Selection and flux.}
		Let \(E\) be the projection by \((\pi,s)\) of the singular track in
		the closed collar over \(\overline D_1\). The map is parabolically
		Lipschitz, so \(E\) is compact, \(\mathcal H^2_{\rm p}(E)=0\), and
		\(E\cap\{s=0\}=\varnothing\). Off \(E\), compactness of the fibers
		and transversality on \(\{e_\delta>0\}\) give the smooth sums \(F,G\)
		of \eqref{eq:angle-moments}. The boundary of the collar over \(D_1\)
		has zero limiting area, since its normal end faces miss \(\Sigma\)
		and \(\partial D_1\) has zero surface area. Thus
		\(J_\pi=(1+O(|z|))\cos\alpha\), the area formula, weak convergence
		and the tilt bound give
		\[
		\left|\int_{D_1}(F-m)\,d\sigma_\Sigma\right|
		+\int_{D_1}G\,d\sigma_\Sigma\longrightarrow0
		\quad\text{in }L^1(I)\text{ and at }s=0 .
		\]
		For \(0<a<b<1/8\), the Poincar\'e inequality on \(D_1\) and
		\eqref{eq:angle-moment-gradients} give the local form of
		\eqref{eq:angle-base-cutoff},
		\[
		\limsup_j\int_I\!\int_{D_1}
		(1-\xi_{a,b}+|\nabla\xi_{a,b}|^2)\,d\sigma_\Sigma\,ds
		\le C_{\ell,a,b}/|\log\delta|.
		\]
		At \(s=0\), let \(P_j\) be the part of the slice over \(D_1\) with
		\(\alpha\ge\delta^2\). At fixed \(\delta\), the tilt and curvature
		bounds imply
		\[
		\begin{gathered}
			\mu_{j,0}(P_j)=o(1),\qquad |\pi(P_j)|\le C\mu_{j,0}(P_j),\\
			\|\nabla F(\cdot,0)\|_{L^1(D_1)}
			\le C_\delta\mu_{j,0}(P_j)^{1/2}
			\|1+|A_j|\|_{L^2(d\mu_{j,0})}=o(1).
		\end{gathered}
		\]
		Thus \(F(\cdot,0)\to m\) in \(L^1(D_1)\). Off \(\pi(P_j)\) each fiber
		point has weight one, so \(F\) counts all the points and \(G=0\).
		Outside a set of area \(o(1)\), every initial fiber therefore has
		exactly \(m\) points.
		
		On each contributing branch, \(|h_s|\cos\alpha=|V_j|\) and
		\(\cos\alpha\ge\cos\delta\). Thus, for \(W=F,G\) and fixed \(P>0\),
		\eqref{eq:angle-time-flux} gives on the base off \(E\)
		\[
		W_s=\diver J_W+R_W,\qquad
		\|J_W\|_{L^2(\{F\le P\})}+\|R_W\|_1
		\le C_{\delta,P}\|V_j\|_{L^2(d\lambda_j)}
		(1+\|1+|A_j|\|_{L^2(d\lambda_j)})=o(1).
		\]
		For \(0<r_1<\cdots<r_5<1/8\), we set \(\chi=\xi_{r_1,r_2}(F,G)\).
		By \eqref{eq:fluxxi}, \(\chi_s=\diver J_\chi+E_\chi\) with
		\(\|J_\chi\|_2+\|E_\chi\|_1=o(1)\) at fixed \(\delta\).
		The proof of Lemma~\ref{lem:weak-capacity} is local near \(E\).
		In the noncompact models we choose the covering radii so small
		that the doubled spatial balls centered in \(\overline D_1\) lie
		in \(D_2\), where the required area bounds and a positive lower
		bound for the injectivity radius are uniform. The same construction
		therefore gives \(B_j=0\) near \(E\), \(B_j=1\) near \(s=0\), and
		\(\|1-B_j\|_1+\|\nabla B_j\|_2+\|\partial_sB_j\|_1=o(1)\).
		With \(D_r,\theta,\theta_{\rm out}\) as in Section~\ref{sec:graph}, we set
		\[
		\mathcal U_j=Q_0\cap D_{r_3}\cap\{B_j>1/2\},\qquad
		\xi_j=\theta(B_j)\chi,\qquad
		\zeta=\theta_{\rm out}(B_j)\xi_{r_4,r_5}.
		\]
		Here \(\zeta\) is defined on \(D_1\times I\) and extended by zero near \(E\).
		The threshold margins imply \(\spt_{Q_0}\xi_j\Subset\mathcal U_j\)
		and \(\zeta=1\) near \(\overline{\mathcal U_j}\) in \(Q_0\).
		On \(D_{r_5}\) off \(E\), the \(m\) branches with \(e_\delta^2>1/2\)
		are smoothly ordered by height, so \(0<h^+-h^-\le W_j\).
		On the initial fibers with \(F=m\), \(G=0\) and all weights one,
		\(\xi_j=1\) and \(h^+-h^-=W_j\).
		The zero extension of \(\xi_j\) satisfies
		\[
		\begin{aligned}
			(\xi_j)_s&=\diver_\gamma J_j+E_j,\qquad J_j=\theta(B_j)J_\chi,\\
			E_j&=\theta(B_j)E_\chi-\langle\nabla\log\rho,J_j\rangle\\
			&\quad+\theta'(B_j)
			\big(\chi\,\partial_sB_j-\langle\nabla B_j,J_\chi\rangle\big).
		\end{aligned}
		\]
		Cauchy--Schwarz gives \(\|E_j\|_1+\|J_j\|_2=o(1)\) at fixed \(\delta\).
		For either cutoff \(\xi_j,\zeta\), the bound for \(\xi_{a,b}\) and
		the estimates for \(B_j\) give the same \(C_\ell/|\log\delta|\)
		bound on the limsup of the integral of its deficit and squared gradient.
		
		\smallskip
		\noindent\emph{The graph operator.}
		For a selected height \(h\), let \(p=dh\), \(T_a=\partial_a+p_a\partial_z\),
		\(\omega=dz-p_a\,dx^a\), and \(Y=(d\Psi)^{-1}(X/2+K_{j,s}X)\) at
		\(X=\Psi(x,h)\). We write \(a^{ab}\) for the inverse of
		\((\Psi^*G_{j,s})(T_a,T_b)\) and \(\overline\Gamma\) for the Christoffel
		symbols of \(\Psi^*G_{j,s}\). Since \(\omega(T_a)=0\) and
		\(\omega(\partial_z)=1\), the velocity equation becomes
		\[
		h_s=a^{ab}\nabla_{ab}h+b,\qquad
		b=a^{ab}\big(\Gamma(g)^c_{ab}p_c+
		\omega_\lambda\overline\Gamma^\lambda_{\mu\nu}
		T_a^\mu T_b^\nu\big)+\omega(Y).
		\]
		In the Euclidean limit \(a_\infty=(g_z+p\otimes p)^{-1}\), and
		the drift contributes
		\(\frac12\langle x+zn,n-p^\sharp_{g_z}\rangle\), with
		\(p^\sharp_{g_z}\) tangent to the parallel surface. The shrinker
		equation and \eqref{eq:graphop} give at \(z=p=0\)
		\[
		a_\infty=g^{-1},\qquad b_\infty=0,\qquad
		(b_\infty)_p=-x^\top/2,\qquad (b_\infty)_z=|A_\Sigma|^2+1/2=V .
		\]
		Let \(\epsilon_j=o(1)\) bound the heights and the differences of the
		coefficients and their required derivatives from their Euclidean limits
		on the compact set of graph parameters. As \((a_\infty)_p(x,0,0)=0\)
		and \(|dh|\le C\delta\), the graph equation implies
		\[
		|\Delta h|\le C(|V_j|+\epsilon_j+\delta)
		+C(\epsilon_j+\delta^2)|\nabla^2h|.
		\]
		We choose \(\eta_0\in C^\infty_c(D_1)\) equal to one near
		\(\overline D_0\) (or \(\eta_0=1\) if \(D_1=\Sigma\)).
		For \(X_h=\iint(\eta_0\zeta)^2|\nabla^2h|^2\,d\sigma_\Sigma\,ds\),
		\eqref{eq:hess} yields
		\[
		X_h\le C_\ell\big(\|V_j\|_{L^2(d\lambda_j)}^2+\epsilon_j^2+
		\delta^2(1+\|\nabla\zeta\|_2^2)\big)
		+C(\epsilon_j+\delta^2)^2 X_h .
		\]
		For small fixed \(\delta\) and large \(j\) the last coefficient is at most
		\(1/2\). Since \(\eta_0\zeta=1\) on \(\mathcal U_j\), we obtain
		\[
		\lim_{\delta\downarrow0}\limsup_{j\to\infty}
		\iint_{\mathcal U_j}(|\nabla^2 h^-|^2+|\nabla^2 h^+|^2)\,d\gamma\,ds=0 .
		\]
		
		As in \eqref{eq:sep}, we first subtract the graph equations. We write
		\(w_j=h^+-h^-\), \(h_t=h^-+tw_j\) for \(0\le t\le1\),
		and evaluate the following integrands at \((x,s,h_t,dh_t)\).
		Then
		\[
		\begin{aligned}
			a_j^{ab}&=\int_0^1 a^{ab}\,dt,\qquad
			c_j=\int_0^1\big(a_z^{ab}\nabla_{ab}h_t+b_z\big)\,dt,\\
			\beta_j^k&=\int_0^1\big(a_{p_k}^{ab}\nabla_{ab}h_t+b_{p_k}\big)\,dt
			-\nabla_a a_j^{ak}-a_j^{ak}\nabla_a\log\rho .
		\end{aligned}
		\]
		These coefficients give the stated weighted divergence equation.
		The principal tensor is uniformly elliptic, and \(d\log\rho=-d|x|^2/4\).
		Thus the limiting drift \(-x^\top/2\) cancels \(g^{-1}d\log\rho\).
		The chain rule, as in \eqref{eq:coeff}, gives
		\[
		|a_j-g^{-1}|\le C(\epsilon_j+\delta^2),\qquad
		|\beta_j|+|c_j-V|\le
		C\big(\epsilon_j+\delta+|\nabla^2h^-|+|\nabla^2h^+|\big).
		\]
		The Hessian bound and all the preceding estimates have the same order
		of limits. We choose \(\delta_k\downarrow0\) and then \(j_k\uparrow\infty\)
		so that the coefficient and cutoff errors and the area of the exceptional
		initial fibers tend to zero along \((j_k,\delta_k)\).
	\end{proof}
	
	\begin{proof}[Completion of the proof of Proposition~\ref{prop:terminal}]
		It remains to rule out multiplicity greater than one.
		
		\smallskip
		\noindent\emph{Growth of the separation.}
		Suppose \(m\ge2\). We use the domains
		\[
		D=\Sigma\cap B_8,\quad D_0=\Sigma\cap B_9,\quad
		D_1=\Sigma\cap B_{10},\quad D_2=\Sigma\cap B_{11},\qquad
		K_*=\Sigma\cap\overline B_4,\quad S_*=\gamma(K_*)>0 .
		\]
		With the same \(r_0\) as above, write the full fiber diameter as
		\[
		W(x,\sigma)=\operatorname{diam}
		\{z\in[-r_0,r_0]:\Psi(x,z)\in M^\circ_\sigma\},\qquad
		W_j(x,s)=W(x,\tau_j+s),
		\]
		with \(\operatorname{diam}\varnothing=0\).
		For each \(b>0\), the set \(\{W\ge b\}\) is closed because the track
		is closed and the two heights range over a compact interval.
		By \eqref{eq:terminal-confinement},
		\(\sup_{x\in K_*}W(x,\sigma)\to0\).
		
		For \(\sigma\in\mathcal T\) let
		\[
		b(\sigma)=\sup\{b\ge0:\gamma\{x\in K_*:W(x,\sigma)\ge b\}\ge S_*/2\}.
		\]
		Continuity of measure from above gives
		\(\gamma\{W(\cdot,\sigma)\ge b(\sigma)\}\ge S_*/2\), with all
		fiber sets in the sequel restricted to \(K_*\).
		If \(b(\sigma_j)=0\) at good times \(\sigma_j\to\infty\), then
		\[
		\gamma\{W(\cdot,\sigma_j)>0\}
		=\lim_{k\to\infty}\gamma\{W(\cdot,\sigma_j)\ge1/k\}\le S_*/2.
		\]
		Lemma~\ref{lem:finitegraph} with \(\ell=1\) gives
		\(W_j(\cdot,0)=w_j(\cdot,0)>0\) on a set of measure \(S_*-o(1)\)
		along a subsequence starting at \(\sigma_j\), a contradiction.
		We may therefore choose \(\tau_j\in\mathcal T\), \(\tau_j\ge j\), with
		\[
		0<b_j:=b(\tau_j),\qquad
		2b_j>\sup_{\sigma\in\mathcal T,\,\sigma\ge j} b(\sigma).
		\]
		For every \(\sigma\in\mathcal T\) with \(\sigma\ge\tau_j\), it follows that
		\begin{equation}\label{eq:terminal-median}
			\gamma\{W(\cdot,\tau_j)\ge b_j\}\ge S_*/2,\qquad
			\gamma\{W(\cdot,\sigma)>2b_j\}\le S_*/2 .
		\end{equation}
		
		\smallskip
		\noindent\emph{A fixed interval of growth.}
		Let \(L_D\) be the realization of \(L\) on \(D\) with zero Dirichlet
		data if \(\partial D\ne\varnothing\). We set
		\(\psi=1-|x|^2/64\) and \(\kappa=1/2-4/64\). The shrinker identity
		\(\diver_\gamma\nabla|x|^2=4-|x|^2\) gives
		\[
		(L-\kappa)\psi=|A_\Sigma|^2\psi+
		(1-4/64)|x|^2/64\ge0 .
		\]
		Since \(D\) is connected, the largest eigenvalue \(\lambda_1\) is
		simple. Let \(\phi_1>0\) denote its \(L^2(D,d\gamma)\)-normalized
		eigenfunction. The boundary values of \(\psi\) and \(\phi_1\) give
		\[
		(\lambda_1-\kappa)\int_D\psi\phi_1\,d\gamma
		=\int_D\phi_1(L-\kappa)\psi\,d\gamma\ge0,\qquad
		c_1:=\min_{K_*}\phi_1>0 .
		\]
		In particular \(\lambda_1\ge\kappa>0\). Let \(\lambda_2<\lambda_1\)
		be the next eigenvalue. The spectral gap and
		\(\sup_{x\in K_*}\|K_{L_D}(1,x,\cdot)\|_2<\infty\), applied to
		\(e^{L_D}e^{(s-2)L_D}e^{L_D}\), imply for \(s>2\) that
		\[
		\sup_{x,y\in K_*}\big|
		e^{-\lambda_1s}K_{L_D}(s,x,y)-\phi_1(x)\phi_1(y)\big|
		\le C e^{-(\lambda_1-\lambda_2)(s-2)} .
		\]
		We fix \(s_*>2\) so large that the right-hand side is less than
		\(c_1^2/2\) for \(s\ge s_*\) and \(e^{\lambda_1s_*}c_1^2 S_*/16>3\).
		For \(v\ge0\) with \(\int_{K_*}v\,d\gamma\ge S_*/8\), positivity of
		the heat kernel gives
		\begin{equation}\label{eq:terminal-growth-heat}
			(e^{sL_D}v)(x)\ge
			\tfrac12 e^{\lambda_1s}c_1^2\int_{K_*}v\,d\gamma>3,
			\qquad x\in K_*,\quad s\ge s_* .
		\end{equation}
		
		\smallskip
		\noindent\emph{Local comparison.}
		We apply Lemma~\ref{lem:finitegraph} on \(I=[0,\ell]\),
		\(\ell=s_*+1\), along the good times \(\tau_j\) chosen above.
		For \(C_0=1+\|V\|_{L^\infty(D_0)}\) and \(B=e^{C_0s}\) set
		\[
		r_j=w_j/b_j,\qquad u_j=\frac{B r_j}{B+r_j},\qquad
		U_j=\xi_j^2u_j,\qquad p_j(s)=e^{sL_D}\big(U_j(\cdot,0)|_D\big),
		\]
		where \(U_j\) is extended by zero. We claim that
		\begin{equation}\label{eq:terminal-comparison}
			\int_0^\ell\!\int_D(p_j-U_j)_+\,d\gamma\,ds=o(1).
		\end{equation}
		Let \(\varepsilon_j\to0\) denote the sum of the coefficient and cutoff
		errors in Lemma~\ref{lem:finitegraph}. We suppress \(j\) in the functions.
		The product rule
		\(\diver_\gamma(fY)=f\diver_\gamma Y+\langle\nabla f,Y\rangle\)
		and \eqref{eq:adjoint-error} give
		\[
		(\partial_s-L)U\ge\diver_\gamma Z+R+c_*\xi^2|\nabla u|^2,\qquad
		c_*=2\lambda e^{-C_0\ell},
		\]
		where \(\lambda>0\) is the ellipticity bound and \(Z,R\) are as in
		\eqref{eq:adjoint-error}. We choose a smooth \(0\le\eta\le1\), equal to
		one near \(\overline D\) and compactly supported in \(D_0\), with
		\(\eta=1\) in the closed case. As in Lemma~\ref{lem:cs-heat},
		\[
		X_0:=\|\eta\xi\nabla u\|_2,\qquad
		\|\eta Z\|_2+\|\eta^2 R\|_1
		\le C_\ell\big(\varepsilon_j(1+X_0)+\varepsilon_j^2\big).
		\]
		We test the differential inequality with \(\eta^2\). Here and in
		the adjoint test below we first insert time cutoffs as in the proof
		of Lemma~\ref{lem:cs-heat}, keeping the time derivative on \(U\)
		until the cutoffs are removed for fixed \(j\). Since
		\(0\le U\le e^{C_0\ell}\), integration by parts gives
		\[
		\begin{aligned}
			c_* X_0^2
			&\le \left[\int_{D_0}\eta^2 U\,d\gamma\right]_0^\ell
			-\int_I\!\int_{D_0}U L(\eta^2)\,d\gamma\,ds
			+2\|\eta Z\|_2\|\nabla\eta\|_2+\|\eta^2 R\|_1\\
			&\le C_\ell(1+\varepsilon_j X_0).
		\end{aligned}
		\]
		Consequently \(X_0\le C_\ell\) and
		\(\|Z\|_{L^2(D\times I)}+\|R\|_{L^1(D\times I)}=o(1)\).
		
		For \(f\in C_c^\infty(D\times(0,\ell))\), \(0\le f\le1\), let
		\(-\varphi_s-L\varphi=f\), with zero terminal and boundary data.
		The maximum principle and energy identity give
		\[
		0\le\varphi\le C_\ell,\qquad
		\tfrac12\|\varphi(0)\|_2^2+
		\int_I\!\!\int_D|\nabla\varphi|^2\,d\gamma\,ds
		=\int_I\!\!\int_D(f\varphi+V\varphi^2)\,d\gamma\,ds\le C_\ell .
		\]
		On \(\partial D\) the outward conormal derivative satisfies
		\(\partial_{\mathbf n}\varphi\le0\), so the boundary term
		\(\int_I\!\int_{\partial D}U\partial_{\mathbf n}\varphi\,\rho\,
		d\mathcal H^1 ds\) is nonpositive. The zero trace of \(\varphi\)
		gives \(\langle\diver_\gamma Z,\varphi\rangle
		=-\int_I\!\int_D\langle Z,\nabla\varphi\rangle\,d\gamma\,ds\)
		by approximation with uniformly bounded tests supported away from the
		spatial boundary. The tests converge in \(L^2(I;H^1_0(D))\) and,
		along a subsequence, almost everywhere, so the \(L^1\) remainder also
		passes to the limit.
		By self-adjointness of the heat semigroup,
		\(\int_I\int_D pf\,d\gamma\,ds=\int_D U(0)\varphi(0)\,d\gamma\).
		This identity only uses the initial data in \(L^2(D,d\gamma)\),
		so no compatibility of \(U(0)\) with the Dirichlet boundary values
		is required. In particular, integration by parts gives
		\[
		\int_I\!\int_D\varphi(\partial_s-L)U\,d\gamma\,ds
		=\int_I\!\int_D(U-p)f\,d\gamma\,ds
		+\int_I\!\int_{\partial D} U\partial_{\mathbf n}\varphi\,\rho\,
		d\mathcal H^1 ds .
		\]
		Dropping the nonpositive boundary term and the nonnegative
		gradient contribution on the opposite side, we obtain
		\[
		\int_I\!\int_D(p-U)f\,d\gamma\,ds
		\le\|\nabla\varphi\|_2\|Z\|_2+\|\varphi\|_\infty\|R\|_1=o(1)
		\]
		uniformly in \(f\). The supremum over \(f\) proves
		\eqref{eq:terminal-comparison}.
		
		\smallskip
		\noindent\emph{Contradiction.}
		At \(s=0\), Lemma~\ref{lem:finitegraph} gives \(\xi_j=1\) and
		\(w_j=W_j\) outside a set of measure \(o(1)\). On the remaining
		fibers with \(W_j\ge b_j\), \(U_j=r_j/(1+r_j)\ge1/2\). Hence
		\[
		\int_{K_*}U_j(\cdot,0)\,d\gamma\ge S_*/4-o(1),\qquad
		p_j>3\quad\text{on }K_*\times[s_*,s_*+1]
		\]
		by \eqref{eq:terminal-median} and \eqref{eq:terminal-growth-heat}.
		We set \(I_j=\{s\in[s_*,s_*+1]:\tau_j+s\in\mathcal T\}\).
		The estimate after \eqref{eq:terminal-transport} gives
		\(|I_j|\ge1-E(\tau_j)\to1\). For \(s\in I_j\), we have
		\(U_j\le W_j/b_j\), so \eqref{eq:terminal-median} implies
		\(\gamma\{x\in K_*:U_j(x,s)\le2\}\ge S_*/2\). It follows that
		\[
		\int_0^\ell\!\int_D(p_j-U_j)_+\,d\gamma\,ds
		\ge\int_{I_j}\gamma\{x\in K_*:U_j(x,s)\le2\}\,ds
		\ge |I_j|S_*/2\longrightarrow S_*/2>0 .
		\]
		This contradicts \eqref{eq:terminal-comparison}. Thus \(m=1\).
	\end{proof}
	
	\clearpage
	
	\phantomsection

	\bigskip
	\noindent Yongheng Han, Institute of Mathematics, Academy of Mathematics
	and Systems Science, Chinese Academy of Sciences, Beijing 100190, China\\
	\textit{E-mail address:} \href{mailto:hyh98@amss.ac.cn}{hyh98@amss.ac.cn}
	
\end{document}